\documentclass{article}
\usepackage{geometry}
\usepackage{hyperref}

\usepackage{amssymb}
\usepackage{amsmath,amsthm}

\usepackage{graphicx}
\usepackage{subcaption}
\usepackage{placeins}
\usepackage{xspace}

\usepackage{bm,bbm}
\usepackage{centernot}
\usepackage[numbers]{natbib}
\usepackage{bibentry}

\usepackage{enumerate,array}

\usepackage{xcolor}
\usepackage{dsfont}
\usepackage{enumitem}

\usepackage{multirow}
\usepackage{diagbox}
\usepackage{lineno}

\usepackage{soul}

\usepackage{fullpage}
\usepackage{algorithm}
\usepackage{algpseudocode}

\usepackage{mydef}

\usepackage{comment}

\begin{document}
\newcommand\footnotemarkfromtitle[1]{%
\renewcommand{\thefootnote}{\fnsymbol{footnote}}%
\footnotemark[#1]%
\renewcommand{\thefootnote}{\arabic{footnote}}}

\title{A nodally bound-preserving and mass-conservative high-order method for semilinear parabolic problems}

\author{Jie Shen\footnotemark[1]\, and Zuodong Wang\footnotemark[1]}%

\date{}

\maketitle

\renewcommand{\thefootnote}{\fnsymbol{footnote}}

\footnotetext[1]{School of Mathematical Sciences; Eastern Institute of Technology, Ningbo, Zhejiang, 315200, China. This work is supported in part by National Natural Science Foundation of China grants 12371409 and 12531015.}%

\renewcommand{\thefootnote}{\arabic{footnote}}
\begin{abstract}

For semilinear parabolic problems of the form $\partial_t u - \Delta u + \nabla \cdot  f(u) + g(u) - \frac{1}{|\Omega|} \int_{\Omega} g(u) =0$, we develop a high-order space-time, nodally bound-preserving and mass-conservative method based on the prediction-correction technique. The method combines backward differentiation formulas of orders one to five in time with a discontinuous Galerkin discretization. At each time step, an implicit-explicit predictor treats the nonlinear terms by extrapolation, and an efficient constrained $L^2$ projection corrects the predicted solution to preserve nodal bounds and total mass.

We establish well-posedness and stability in the $L^\infty(L^2)$-norm and a weighted $L^2(H^1)$-seminorm, with linear dependence on the final time. In the absence of transport, a stability bound in a weighted $L^\infty(H^1)$-seminorm is established, with a growth factor $\exp(CT(h^2+\dt))$ for prediction-correction type methods. Under suitable solution assumptions, for sufficiently small mesh size and time step, we derive error estimates of order $O(h^p+\dt^k)$ in the standard $L^\infty(L^2)$-norm and a weighted $L^2(H^1)$-seminorm, without imposing any coupling between mesh size and time step. The key ingredient of our analysis is a weighted reformulation of the numerical scheme, which allows us to apply the optimality condition of the correction step directly.

Numerical experiments illustrate the method’s accuracy and efficiency on challenging tests involving a general Lipschitz domain, a Flory--Huggins logarithmic free energy and a nonconvex transport flux.



\end{abstract}

\section{Introduction}

Bound-preservation, mass-conservation and energy stability are important structural properties in the numerical simulation of semilinear parabolic problems.
For example, the mass-conserving nonlocal Allen--Cahn equation \cite{Rubinstein_Sternberg_1992} describes phase separation in confined oil--water emulsions \cite{Moerman_Hohenberg_VandenEijnden_Brujic_2018}.
Phase-field models of binary mixtures in porous media likewise require physically admissible phase fractions and a correct mass balance \cite{Shimizu_Tanaka_2017}.
The Poisson--Nernst--Planck system \cite{Tong_Cai_2024} couples the ionic fluxes of Nernst and Planck to the electrostatic potential through Poisson's equation \cite{Bothe_Fischer_Pierre_Rolland_2014}.
In the absence of reactions and with no flux through the boundary, the ionic concentrations remain nonnegative and the mass of each species is conserved.
The Keller--Segel model of chemotaxis \cite{Keller_Segel_1970} imposes analogous requirements on the cell density in the absence of cell growth and boundary fluxes.
Thin-film equations require nonnegative film thickness and conservation of fluid volume \cite{Bertozzi_Pugh_1996}.
The efficient, physically meaningful and accurate simulation of the above model problems naturally requires space-time high-order methods that preserve physical bounds and total mass while satisfying suitable energy estimates.

In this work, we consider a connected and bounded polyhedral Lipschitz domain $\Dom\subset \Real^d$, $d=2,3$, the final time $T>0$, and the following abstract semilinear parabolic problem: find $u\in H^1((0,T];L^2(\Dom))\cap L^\infty((0,T];H^1(\Dom;[a,b]))$ such that
\begin{equation}\label{eq_model_pb}
\begin{cases}
    \partial_t u + \calL u + \DIV \bbf(u) + g(u) -\overline{g(u)} =0 &\text{ in } \Dom\\
    u(\cdot,0) = u_0(\cdot) \in H^1(\Dom;[a,b]) &\text{ in } \Dom\\
    (\nabla u - \bbf(u) )\cdot \bn =0 &\text{ on } (0,T]\times \partial \Dom,
\end{cases}
\end{equation}
where $-\infty < a < b < \infty$, $\calL\eqq -\Delta$, $\bbf\in \boldsymbol{\calC}^1([a,b];\Real^d)$, $g\in \calC^1([a,b];\Real)$, $\Bar{v}=\frac{1}{|\Dom|}\int_{\Dom} v$ for all $v\in L^1(\Dom)$ and $H^1(\Dom; [a,b])\eqq \{ v\in H^1(\Dom) \ : \ a\leq v \leq  b \text{ a.e. in } \Dom \}$. The solution $u$ is assumed to satisfy the bound-preservation and mass-conservation
\begin{equation}\label{eq_BPMC}
    a\leq u \leq b \text{ a.e. in } (0,T]\times \Dom, \qquad \frac{1}{|\Dom|}\int_\Dom u(\cdot,t) = \frac{1}{|\Dom|}\int_\Dom u_0 \eqq m \in (a,b) \text{ a.e. in }(0,T].
\end{equation}
The model problem \eqref{eq_model_pb} can be reformulated as finding $u\in H^1((0,T];L^2(\Dom)) \cap L^\infty((0,T];H^1(\Dom;[a,b]))$ such that for almost all $t\in(0,T]$,
\begin{equation}\label{eq_model_pb_weak}
    ( \partial_t u , v ) + (\nabla u -\bbf(u), \nabla v) + ( g(u) -\overline{g(u)} ,v) = 0 \quad \forall v\in H^1(\Dom),
\end{equation}
with the initial condition $u_0$.

Testing the equation by $u$, using the boundary and initial conditions, we have the energy stability
\begin{equation}\label{eq_energy_stability}
    \sup_{t\in (0,T] }\norm{u(t)}^2 + \int_0^T \norm{\nabla u}^2 \leq C (T+\norm{u_0}^2).
\end{equation}
In addition, for the case $\bbf=\boldsymbol{0}$, we formally test the model problem by $\partial_t u$ to find the energy dissipation property
\begin{equation}\label{eq_energy_decay}
    \calE(u(t))\leq \calE(u(s)) \quad \forall \  0\leq s < t \leq T.
\end{equation}
where $\calE(v)=\frac{1}{2}\norm{\nabla v}^2 + \int_\Dom G(v)$ for all $v\in H^1(\Dom;[a,b])$ and $G'=g$. For the finite element type schemes, it is practical to replace the pointwise bound-preservation by the nodal bound-preservation, hence in the rest of this work, the term \emph{bound-preservation} will hereafter refer to nodal bound-preservation.

Bound-preserving schemes on general Lipschitz domains, especially for high-order finite element type schemes are known as a challenging topic \cite{Barrenechea_John_Knobloch_2024}. In recent years, variational inequality based high-order schemes are proposed to overcome this problem for fundamental second-order elliptic problems \cite{Kirby_Shapero_2024,Barrenechea_Georgoulis_Pryer_Veeser_2024}, and the idea is extended to time-dependent problems and dG discretization \cite{Amiri_Barrenechea_Pryer_2025,Barrenechea_Pryer_Trenam_2025}. Moreover, some modified schemes additionally satisfy the mass-conservation property \cite{Barrenechea_Lederer_Rupp_2026,Shen_Wang_2026}. However, to the best of the authors' knowledge, the analysis of variational inequality based schemes focuses mainly on space discretization and low-order time discretization, though the numerical experiments exhibit high-order accuracy in space and time \cite{Shen_Wang_2026,Kirby_Stephens_2026}.

On the other hand, BDF and IMEX techniques are widely used in the literature of parabolic problems to ensure the efficiency and accuracy of practical simulation, and various works are devoted to the related stability and error analysis. We refer to  \cite{Akrivis_Katsoprinakis_2016} and references therein for details. The main idea is to test the scheme by $u^{n+1}-\eta u^n$ with $0\leq \eta \leq 1$, and use Dahlquist's $G$-stability \cite{Nevanlinna_Odeh_1981} to get stability and error estimates in a modified energy norm. Recently, the analysis has been further extended to higher-order BDF-IMEX schemes \cite{Quan_Wang_Wang_Xu_2026}, by considering more general test functions. 
For nonlinear terms defined only on a bounded interval, such as the derivative of the logarithmic Flory--Huggins free energy \cite{Flory_1942,Huggins_1942}, an additional difficulty is to guarantee that the numerical solution remains in the admissible interval, and this difficulty is not covered in the above works.

Bound-preservation and mass-conservation are also widely investigated for BDF-IMEX type schemes in the prediction-correction framework. In \cite{Cheng_Shen_2022}, a Lagrange multiplier method is applied to numerically achieve high-order accuracy with bound-preservation and mass-conservation. Projection methods have also been used to enforce constraints for time-dependent problems \cite{Hairer_Lubich_Wanner_2006}. In particular, $L^2$ projections can enforce both bounds and mass conservation \cite{Tong_Cai_2024,Kirby_Stephens_2026} and are computationally cheap. It has recently been shown that these two methods are close to the variational inequality based spatial discretization in \cite[Remark~2.1 and Section~6.4]{Shen_Wang_2026_1} and \cite{Kirby_Stephens_2026}. 
The stability and error analysis of high-order prediction-correction schemes remains challenging, especially when the correction step is active \cite{Cheng_Shen_2022,Cheng_Fang_Shen_2026}.
For ordinary differential equations with smooth equality constraints, \cite{Eich_1993} established optimal convergence of projected BDF methods by invoking certain orthogonality properties on the constrained manifold. Similarly, geometrical orthogonality of the constrained manifold is considered in \cite{Bai_Gui_Li_2025}, for the optimal error estimate in harmonic map heat flows and general smooth surfaces. 
For our model problem, recently, \cite{Cheng_Fang_Shen_2026} established high-order error estimates for BDF-IMEX prediction-correction schemes of orders up to five under a uniform separation assumption on the exact solution and a CFL-like restriction on the time step.
These assumptions guarantee that the correction step is not active, thereby allowing the application of the standard BDF-IMEX error analysis.
To the best of our knowledge, the error analysis of bound-preserving and mass-conservative BDF-IMEX schemes of orders three to five allowing active $L^2$-corrections remains open.

In this work, we propose and analyze a prediction-correction scheme for the model problem \eqref{eq_model_pb}.
The prediction step \eqref{eq_scheme_prediction} combines the spatial dG discretization with the temporal BDF-IMEX technique, whereas the correction step \eqref{eq_scheme_correction} projects the predicted solution onto a structure-preserving admissible set in the $L^2$-metric.
The main idea of our analysis is to introduce a weighted reformulation \eqref{eq_scheme_weighted} of the numerical scheme, which allows us to exploit the optimality condition of the correction step directly in the stability and error analysis.

The main contributions of this work are summarized as follows:
\begin{itemize}
    \item \textbf{An efficient high-order bound-preserving and mass-conservative scheme.} At each time step, owing to the IMEX technique, the prediction step \eqref{eq_scheme_prediction} only requires solving a linear system with a fixed matrix, whereas the block-diagonal mass matrix allows us to solve the correction step with linear complexity in each iteration. The bound-preservation and mass-conservation are guaranteed by the correction step.
    \item \textbf{Weighted energy stabilities.} Energy stabilities are established in  $L^\infty(L^2)$-norm, weighted $L^2(H^1)$-seminorm and weighted $L^\infty(H^1)$-seminorm in Lemmas \ref{lemmma_L2_stability} and \ref{lemmma_H1_stability}, under suitable assumptions. The key remedies are the weighted $L^2$-norm and weighted $H^1$-seminorm with the help of \eqref{eq_rescaling_operator}, which avoid measuring the difference between predicted and corrected solutions in the stability estimates.
    \item \textbf{High-order error analysis allowing contact with the bounds.}
    For sufficiently small mesh size and time step, error estimates of order $O(h^p+\dt^k)$ are established in the standard $L^\infty(L^2)$-norm and a weighted $L^2(H^1)$-seminorm in Theorem \ref{thm_error_estimate}, without imposing any coupling between mesh size and time step.
    A key ingredient is the construction of a structure-preserving comparison function compatible with the BDF multiplier technique under Assumption \ref{assumption_relative_gap}, referred to as the relative-gap assumption in this work.
    Moreover, convergence without the relative-gap assumption is established in Remark \ref{rmk_convergence_without_relative_gap}.
    \item \textbf{Numerical validation.} In the numerical section \S\ref{sec:num_test}, we simulate various challenging model problems arising from physics, biology and engineering, including ones with nonconvex flux $\bbf$, Flory--Huggins logarithmic free energy, and porous medium domain.
\end{itemize}

The paper is organized as follows. \S\ref{sec:scheme} presents the discrete setting, the prediction-correction scheme, practical solver, and its generalization to inhomogeneous data and parallel computing. In \S\ref{sec:fundamental_properties}, we prove the well-posedness of the proposed scheme, its bound-preservation, mass-conservation and two modified energy stabilities in weighted norms. \S\ref{sec:error_analysis} is devoted to the error analysis in the standard $L^\infty(L^2)$-norm and a weighted $L^2(H^1)$-seminorm. Numerical validation of the proposed scheme and challenging simulations are given in \S\ref{sec:num_test}, followed by concluding remarks in \S\ref{sec:conclusion}.

Throughout the paper, we use standard notation for Sobolev and Bochner spaces. The $L^2(S)$ inner product is written as $(\cdot,\cdot)_S$ with associated norm $\norm{\cdot}_S$ for any $S\subset \Dom$, and $S$ is dropped when $S=\Dom$. Generic constants $C>0$ may change from line to line but are always independent of the mesh size, time step and the final time $T$, but may depend on mesh shape regularity, domain $\Dom$, spatial polynomial and BDF degree,  dG stabilization parameter, $\bbf$, $g$ and $u$.

\section{Numerical scheme}\label{sec:scheme}
In this section, we present the discrete setting, the numerical scheme and its practical implementation details.

\subsection{Discrete setting}
The temporal discretization is defined on time nodes $\{t^n\}_{n=0}^N$ with $t^0=0$ and $t^N=T$. Let $\dt^n = t^{n+1}-t^n$ for $n\in\calN\eqq\intset{0}{N-1}$, and denote $\calN_k\eqq \intset{k-1}{N-1}$ for $k\in\{1,...,5\}$. For simplicity, we assume a uniform time step $\dt$, and consider the abbreviation $u^n\eqq u(t^{n})$, for all $n\in\intset{0}{N}$.

For the spatial discretization, we consider a simplicial conforming mesh $\{\calT_h\}_{h>0}$ of $\Dom$.  A generic mesh cell is denoted by $K\in \calT_h$.  We define the mesh size parameter $h\eqq \max_{K\in\calT_h}h_K $ and $ h_K\eqq \text{diam}(K)$. The set of mesh faces is defined by $\calF_h\eqq \calF_h^\partial \cup\calF_h^\circ$, with $\calF_h^\partial$ and $\calF_h^\circ$ representing the sets of boundary and interior faces, respectively. For each $F\in\calF_h$, we define $h_F\eqq \text{diam}(F)$ as the face diameter. For each face $F\in\calF_h$, we define $\bn_F$ as the globally fixed unit normal vector on $F$. For $F\in\calF_h^\circ$, it points from $K_+$ to $K_-$, for some $K_\pm\in\calT_h$ with $|\partial K_\pm \cap F| >0$, and for $F\in\calF_h^\partial$, it is the outward unit normal vector of the domain. We assume only that the mesh is shape-regular and quasi-uniform, rather than the \emph{acute angle} assumption which guarantees the discrete maximum principle for the lowest-order finite element method (see for example \cite{Barrenechea_John_Knobloch_2024}).

We consider the dG space with a Lagrange basis of polynomial degree $p\geq 1$. The global shape functions are
denoted by $\{\varphi_i\}_{i \in \calV}$, with associated Lagrange nodes $\{\xcoord_i\}_{i\in\calV}$. The corresponding dG space is denoted by 
\begin{equation}
    V_h^p\eqq\text{span}\{\varphi_i\}_{i \in \calV}= \left\{ v\in L^\infty(\Omega)\ : \  v|_T \in \mathbb{P}_p(T)\ \forall T\in\calT_h \right\},
\end{equation}
where $\mathbb{P}_p(T)$ denotes the local Lagrange finite element space of degree $p$ over $T$.

In this work, we consider a bound-preserving and mass-conservative set $X_h\subset V_h^p$ given by
\begin{equation}\label{eq_Xh}
    X_h\eqq \left\{ v_h=\sum_{i\in\calV} V_i\varphi_i \ : \ V_i\in[a,b] \quad \forall i\in\calV, \quad \frac{1}{|\Dom|}\int_\Dom v_h=m \right\}.
\end{equation}

We denote the broken Sobolev spaces by 
\begin{equation}
    W^{k,q}(\calT_h) \eqq \left\{  v\in L^q(\Dom) \ : \ v|_T \in W^{k,q}(T)\ \forall T\in\calT_h  \right\},\quad H^{s}(\calT_h) \eqq W^{s,2}(\calT_h).
\end{equation}
$\nabla_h$ is the cellwise gradient, \ie $\nabla_h|_T=\nabla$ for all $T\in\calT_h$.

\subsection{Numerical scheme}
In this part, we introduce the prediction-correction scheme \eqref{eq_scheme_prediction}-\eqref{eq_scheme_correction} based on the BDF method of order $k\in\{1,...,5\}$ in time and the dG discretization of polynomial degree $p\geq 1$ in space. We start by introducing discrete versions of each operator in the model problem \eqref{eq_model_pb}, and give the definition of the prediction step, then project it onto structure-preserving subset $X_h$ through a correction step. Additional topics including initialization, parallelization and inhomogeneous data will be discussed at the end.

\paragraph*{Spatial discretization of the diffusion term.} For each $F\in \calF_h^\circ$ and $v\in H^1(\calT_h)$, we define $v^\pm \eqq v|_{T^\pm}$. Then, the jump and average operators are given by $\jump{v} \eqq v^+-v^-$ and $\avg{v}\eqq \frac{1}{2} (v^+ + v^-)$, respectively. We discretize the diffusion operator by the symmetric interior penalty form as
\begin{align}
    a_h(v_h,w_h) &\eqq \sum_{K\in\calT_h} (\nabla v_h, \nabla w_h)_K - \sum_{F\in\calF_h^\circ} ( \avg{\nabla v_h} \cdot \bn_F , \jump{w_h} )_F - \sum_{F\in\calF_h^\circ} ( \avg{\nabla w_h} \cdot \bn_F , \jump{v_h} )_F  \nonumber\\
    &\quad  + \sum_{F\in\calF_h^\circ} \frac{\sigma_F}{h_F}( \jump{v_h} , \jump{w_h} )_F \qquad \qquad \qquad \forall v_h,w_h\in V_h^p, \label{eq_ah}
\end{align}
with $\sigma_F = C_\sigma p(p+1)$, $C_\sigma>0$ a user-defined constant. We assume that $C_{\sigma}$ is sufficiently large such that $a_h$ is coercive in the mean-free subspace of $V_h^p$.

The dG seminorm is defined as 
\begin{equation}\label{eq_seminorm_dG}
    \dgnorm{v_h}^2 \eqq \sum_{K\in\calT_h} \norm{\nabla v_h}_K^2 + \sum_{F\in\calF_h^\circ} \frac{\sigma_F}{h_F} \norm{\jump{v_h}}_F^2 \quad \forall v_h\in V_h^p,
\end{equation}
It satisfies the seminorm equivalence \cite[Chapter~4]{DiPietro_Ern_2012}
\begin{equation}\label{eq_ah_coercive}
    \dgnorm{v_h}^2 \leq C a_h(v_h,v_h), \quad a_h(v_h,w_h) \leq C \dgnorm{v_h}\dgnorm{w_h} \quad \forall v_h , w_h \in V_h^p.
\end{equation}

We also introduce a discrete diffusion operator $\calL_h: V_h^p \to V_h^p$, defined by
\begin{equation}\label{eq_dis_diffusion}
    (\calL_h v_h , w_h) = a_h(v_h,w_h) \quad \forall v_h,w_h \in V_h^p,
\end{equation}
which will be used later in the analysis of weighted norms.

\paragraph*{Spatial discretization of the transport and reaction terms.} We note that $\bbf$ and $g$ are only defined in $[a,b]$, hence for $p\geq 2$, standard dG discretization with quadrature evaluation may involve values outside $[a,b]$. To fix this issue, we interpolate $\bbf$ and $g$ using the Lagrange basis, as considered in \cite{Guermond_Popov_Tomas_2019}, which only requires the evaluation of $\bbf$ and $g$ at degrees of freedom. The discretization of the transport term (with extension $\bbf(v)=\bbf(a)$ and $\bbf(v)=\bbf(b)$ for $v<a$ and $v>b$, respectively, for further analysis) is therefore given by 
\begin{equation}\label{eq_dis_transport}
    (\calC_h(v_h),w_h) \eqq -\sum_{K\in\calT_h} (\bbf_h(v_h),\nabla w_h)_K + \sum_{F\in\calF_h^\circ} ( \avg{\bbf_h(v_h)} \cdot \bn_F , \jump{w_h} )_F \quad \forall v_h,w_h\in V_h^p,
\end{equation}
with $\bbf_h(v_h)=\sum_{i\in\calV} \bbf(v_h(\xcoord_i))\varphi_i\eqq \calI_h \bbf(v_h)$, as the Lagrange interpolation of $\bbf(v_h)$, and $\calI_h$ is the Lagrange interpolator.

Similar to the transport term, in order to avoid the evaluation at quadrature points, we replace $g(v_h)$ by its Lagrange interpolation 
\begin{equation}\label{eq_dis_reaction}
    g_h(v_h) \eqq \sum_{i\in\calV} g(v_h(\xcoord_i))\varphi_i,
\end{equation}
and we extend $g$ by $g(s)=g(a)$ and $g(s)=g(b)$ for $s<a$ and $s>b$, respectively, for further analysis.

\paragraph{Time derivative discretization.} In this work, we consider the BDF$k$, $k=1,...,5$ method for temporal discretization (see, for example, \cite{Nevanlinna_Odeh_1981}). More precisely, For a sufficiently regular function $v$, we define $k$th-order approximation of $\partial_t v$ at time $t^{n+1}$ by 
\begin{equation}\label{eq_BDF}
    D_{\dt}^k v^{n+1} = \frac{\alpha_k v^{n+1} - A_k(v^n)}{\dt},  
\end{equation}
with coefficients
\begin{equation}
\begin{aligned}
    &\alpha_1=1, \quad \alpha_2=\frac{3}{2},\quad \alpha_3=\frac{11}{6},\quad \alpha_4=\frac{25}{12},\quad \alpha_5=\frac{137}{60},\\
    &A_1(v^n)=v^n,\quad  A_2(v^n)=2v^n-\frac{1}{2}v^{n-1},\quad A_3(v^n)=3v^n-\frac{3}{2}v^{n-1}+\frac{1}{3}v^{n-2},\\
    &A_4(v^n)=4v^n-3v^{n-1}+\frac{4}{3}v^{n-2}-\frac{1}{4}v^{n-3},\quad A_5(v^n)=5v^n-5v^{n-1}+\frac{10}{3}v^{n-2}-\frac{5}{4}v^{n-3}+\frac{1}{5}v^{n-4}.
\end{aligned}
\end{equation}

\paragraph*{Prediction step.} 
In order to make the computation efficient, we consider the IMEX technique for linear and nonlinear terms in the model problem, \ie we implicitly discretize the diffusion term, and explicitly discretize the transport and reaction terms by extrapolation. For any given sufficiently regular function $v$, its value at $t^{n+1}$ is approximated by an order $k$ function $B^k(v^{n+1})$, defined as 
\begin{equation}\label{eq_Bk}
\begin{aligned}
    &B^1(v^{n+1})=v^n,\quad B^2(v^{n+1})=2v^n-v^{n-1},\quad B^3(v^{n+1})=3v^n-3v^{n-1}+v^{n-2},\\
    &B^4(v^{n+1})=4v^n-6v^{n-1}+4v^{n-2}-v^{n-3},\quad B^5(v^{n+1})=5v^n-10v^{n-1}+10v^{n-2}-5v^{n-3}+v^{n-4}.
\end{aligned}
\end{equation}

For all $n\in\calN_k$, we recall the definition of operators $D_{\dt}^k$, $a_h$, $\calC_h$, $g_h$ and $B^k$ in \eqref{eq_BDF}, \eqref{eq_ah}, \eqref{eq_dis_transport}, \eqref{eq_dis_reaction} and \eqref{eq_Bk}, respectively. Then, the prediction step is given as finding $\Tilde{u}_h^{n+1}\in V_h^p$ such that
\begin{equation}\label{eq_scheme_prediction}
    (D_{\dt}^k \Tilde{u}_h^{n+1} , v_h) + a_h(\Tilde{u}_h^{n+1},v_h) + (B^k( \calC_h(u_h^{n+1}) ) , v_h  ) + ( B^k( g_h(u_h^{n+1}) -\overline{g_h(u_h^{n+1})} ) ,v_h ) = 0 \quad \forall v_h\in V_h^p,
\end{equation}
with $D_{\dt}^k \Tilde{u}_h^{n+1} \eqq \frac{\alpha_k \Tilde{u}_h^{n+1}-A_k(u_h^n)}{\dt}$. 

\paragraph*{Correction step.} Although the prediction step \eqref{eq_scheme_prediction} is a mass-conservative approximation of the model problem \eqref{eq_model_pb}, it is in general not bound-preserving, \ie $\Tilde{u}_h^{n+1}$ is not guaranteed to belong to $X_h$, which may make the nonlinear terms in the next time step undefined. Therefore, we use a $L^2$-minimization problem to correct $\Tilde{u}_h^{n+1}$ through
\begin{equation}\label{eq_scheme_correction}
    u_h^{n+1} \eqq \text{argmin}_{v_h\in X_h} \frac{1}{2}\norm{v_h-\Tilde{u}_h^{n+1}}^2.
\end{equation}
We notice that the mass matrix of dG discretization is block-diagonal, hence the linear system associated to this minimization problem can be solved efficiently. Here, we use the primal-dual active set method \cite{Hintermuller_Ito_Kunisch_2002} to solve it. Details are given in Algorithm \ref{alg_BPMC}.

\begin{algorithm}[!htbp]
\caption{Bound-preserving and mass-conservative primal-dual active set algorithm}\label{alg_BPMC}
\begin{algorithmic}

\Require Mass matrix $M\in\Real^{|\calV|\times |\calV|}$, prediction solution $\Tilde{U}\in\Real^{|\calV|}$, lumped mass vector $M_L=(\int_\Dom \varphi_1,...,\int_\Dom \varphi_{|\calV|})\eqq (m_1,...,m_{|\calV|})\in\Real^{|\calV|}$, maximal iteration number $k_{\max}$.
\Ensure Corrected solution $U$.

\State Set the target mass $M_0 \eqq |\Dom| m$, local mass $m_S=(m_i)_{i\in S}$ for any $S\subset \{1,...,|\calV|\}$, initialize $U^0\eqq \Tilde{U}$, $\ell^0\eqq 0$, and choose
\[
\mathcal A_a^0 \eqq  \{i:\Tilde{U}_i\le a\},\qquad
\mathcal A_b^0 \eqq  \{i:\Tilde{U}_i\ge b\},\qquad \mathcal F^0 \eqq  \{1,...,|\calV|\}\setminus
(\mathcal A_a^0\cup\mathcal A_b^0)
\]

\For{$k=0,1,2,..., k_{\max}-1$}
\State Define the active part $U_A^k$ by $(U_A^k)_i =
\begin{cases}
a, & i\in \mathcal A_a^k,\\
b, & i\in \mathcal A_b^k,\\
0, & i\in \mathcal F^k
\end{cases}$

\State Compute $M_A^k \eqq  \sum_{i\in\mathcal A_a^k}m_i a + \sum_{i\in\mathcal A_b^k}m_i b, \qquad d_F^k \eqq  M_0-M_A^k$

\If{$m_{\mathcal F^k}=0$}
    \If{$d_F^k=0$}
        \State Set $U^{k+1}\eqq U_A^k$ and
        $\ell^{k+1}\eqq\ell^k$

        \If{$\mathcal F^k\neq\emptyset$}
            \State Let
            $\mathcal A^k\eqq
            \mathcal A_a^k\cup\mathcal A_b^k$
            \State Solve $M_{\mathcal F^k\mathcal F^k}
                U_{\mathcal F^k}^{k+1}
                =
                (M\Tilde{U})_{\mathcal F^k}
                -
                M_{\mathcal F^k\mathcal A^k}
                (U_A^k)_{\mathcal A^k}$
        \EndIf
    \Else
        \State Choose
        $j\in\mathcal A_a^k$ with $d_F^k m_j>0$,
        or $j\in\mathcal A_b^k$ with $d_F^k m_j<0$

        \State Set
        $\mathcal A_a^k\gets\mathcal A_a^k\setminus\{j\}$,
        $\mathcal A_b^k\gets\mathcal A_b^k\setminus\{j\}$,
        and
        $\mathcal F^k\gets\mathcal F^k\cup\{j\}$

        \State \textbf{restart} the current iteration
        from the construction of $U_A^k$
    \EndIf
\Else
    \State Let $\mathcal A^k\eqq \mathcal A_a^k\cup\mathcal A_b^k$, solve $M_{\mathcal F^k\mathcal F^k} Z_{\mathcal F^k}
    =
    (M\Tilde{U})_{\mathcal F^k}
    -
    M_{\mathcal F^k\mathcal A^k}(U_A^k)_{\mathcal A^k}$ and $M_{\mathcal F^k\mathcal F^k} W_{\mathcal F^k}
    =
    m_{\mathcal F^k}$

    \State Compute $\ell^{k+1}
    =
    \frac{
    m_{\mathcal F^k}^T Z_{\mathcal F^k}-d_F^k
    }{
    m_{\mathcal F^k}^T W_{\mathcal F^k}
    }$
    \State update $ U_{\mathcal F^k}^{k+1}
    =
    Z_{\mathcal F^k}-\ell^{k+1}W_{\mathcal F^k}$, $U_i^{k+1}=a,\ i\in\mathcal A_a^k$, $U_i^{k+1}=b,\ i\in\mathcal A_b^k$
\EndIf

\State Compute the KKT gradient $Y^{k+1}\eqq M(U^{k+1}-\Tilde{U})+\ell^{k+1}M_L$

\State Update 
$
\mathcal A_a^{k+1}
\eqq 
\left\{
i:\ U_i^{k+1}-\frac{1}{|M_{ii}|}Y_i^{k+1}\le a
\right\}$,
$
\mathcal A_b^{k+1}
\eqq 
\left\{
i:\ U_i^{k+1}-\frac{1}{|M_{ii}|}Y_i^{k+1}\ge b
\right\} $,
and
$
\mathcal F^{k+1}
\eqq 
\{1,...,|\calV|\}\setminus
(\mathcal A_a^{k+1}\cup\mathcal A_b^{k+1})$

\If{$\mathcal A_a^{k+1}=\mathcal A_a^k$ and $\mathcal A_b^{k+1}=\mathcal A_b^k$}
    \State \textbf{return} $U\eqq U^{k+1}$
\EndIf
\EndFor

\State \textbf{report} failure of convergence
\State \textbf{terminate}

\end{algorithmic}
\end{algorithm}

\paragraph*{Initialization, parallelization and inhomogeneous data.} It remains to determine the solutions at time step $n=0,...,k-1$. For the initial step $n=0$, we define $u_h^0$ by a standard $L^2$ projection followed by the correction step \eqref{eq_scheme_correction}. For $n=1,...,k-1$, we use the diagonally implicit-explicit Runge-Kutta method of order $k$, with the correction \eqref{eq_scheme_correction} applied at each stage.

Now, we briefly comment on the efficient implementation of the proposed scheme \eqref{eq_scheme_prediction}-\eqref{eq_scheme_correction}. Since the mechanism of the prediction and correction steps is different, we implement them using different techniques. 

For the prediction step, we notice that the mesh and time step are fixed, and nonlinear terms are treated explicitly. This motivates us to assemble a symmetric positive definite system matrix only once at the beginning of the simulation, and use the preconditioned conjugate gradient method with the initial guess $B^k (u_h^{n+1})$ to solve the linear system at each time step, which only involves the matrix-vector multiplication, hence can be efficiently parallelized with existing packages like \texttt{deal.II} \cite{deallii_2025}.

For the correction step, as solved by Algorithm \ref{alg_BPMC}, there are three main operations in each iteration: dofwise update, matrix-vector multiplication and solving the block-wise linear system. Each of them has linear complexity and can be easily parallelized.

For the sake of brevity, we have assumed that mass is conserved during the evolution, by forcing zero volumetric load and $(\nabla u - \bbf(u))\cdot \bn =0$. These constraints can be relaxed, as in the following remark:
\begin{remark}[Inhomogeneous data]
    Assume that we have volumetric load $f_{load}\in \calC^0([0,T];L^2(\Dom))$ on the right hand side of the first equation in \eqref{eq_model_pb} and a compatible boundary condition $(\nabla u - \bbf(u))\cdot \bn = g_N\in \calC^0([0,T]; L^2(\partial \Dom))$. In this case, the scheme should be modified to match these loads. More precisely, for the prediction step \eqref{eq_scheme_prediction}, we replace the right hand side by $(f_{load}^{n+1},v_h)+ \int_{\partial \Dom} g_N^{n+1} v_h$; whereas for the correction step, the admissible set $X_h$ uses a different mean value $\overline{\Tilde{u}_h^{n+1}}$.
\end{remark}

Then, we close this section with some remarks on existing bound-preserving and mass-conservative methods in the literature.
\begin{remark}[Bound-preserving and mass-conservative methods]
    There is a long history of projecting the predicted numerical solution onto a structure-preserving manifold \cite{Hairer_Lubich_Wanner_2006}. For earlier cut-off and projection methods for parabolic PDEs, we refer to \cite{Li_Yang_Zhou_2020,Tong_Cai_2024} and the references therein. The $L^2$-correction idea is applied on spatial discretizations with a diagonal mass matrix, such as Fourier spectral and finite difference methods in \cite{Cheng_Shen_2022,Tong_Cai_2024}, which leads to an efficient iterative solver based on the Lagrange multiplier technique. Such minimization idea is also considered in $H^{-1}$-$H^1$, $L^2$-$H^1$ and $H^1$ norms in \cite{Shen_Wang_2026,Cheng_Fang_Shen_2026,Shen_Wang_2026_1}. Such intrinsic norms lead to a reformulation of prediction-correction scheme as a variational inequality which facilitates the analysis. Since the linear system in these intrinsic norm pairs are no longer block diagonal, the complexity for solving such systems is at least as high as solving the prediction step.
\end{remark}

\section{Fundamental properties}\label{sec:fundamental_properties}
In this section, we establish the fundamental properties of the proposed prediction-correction scheme \eqref{eq_scheme_prediction}-\eqref{eq_scheme_correction}, including its well-posedness, bound-preservation, mass-conservation and energy stability.

We start with the well-posedness, which is a direct consequence of the coercivity of the bilinear form $a_h$ and the solvability of the $L^2$-minimization problem.

\begin{lemma}[Well-posedness of the prediction-correction scheme]
    The numerical scheme \eqref{eq_scheme_prediction}-\eqref{eq_scheme_correction} has a unique solution.
\end{lemma}

\begin{proof}
    The well-posedness of the prediction step \eqref{eq_scheme_prediction} can be found in \cite[Chapter~4]{DiPietro_Ern_2012}, following the standard Lax-Milgram theorem. 

    For the correction step, since $\norm{\cdot}^2$ is symmetric and coercive, the quadratic functional in \eqref{eq_scheme_correction} is strictly convex, hence the optimization problem has a unique solution if its admissible set $X_h$ is nonempty, compact and convex. For $X_h$, since $m\in [a,b]$ is an admissible element in $X_h$, the admissible set is nonempty. The compactness of $X_h$ follows from the fact that $V_h^p$ has finite dimension and $X_h$ is closed and bounded in $V_h^p$; for any $v_h\eqq\sum_{i\in\calV} V_i\varphi_i  , w_h\eqq\sum_{i\in\calV} W_i\varphi_i \in X_h$ and $\theta\in[0,1]$, we have $\theta V_i + (1-\theta) W_i \in [a,b]$ and $\int_\Dom \theta v_h + (1-\theta)w_h = |\Dom| m$ for $\int_\Dom v_h =\int_\Dom w_h=|\Dom| m$, which leads to the convexity of $X_h$. This completes the proof.
\end{proof}

Since we have the well-posedness of $u_h^{n+1}\in X_h$, a direct consequence is its bound-preservation and mass-conservation:
\begin{lemma}[Bound-preservation and mass-conservation of the numerical solution]
    The numerical solution from \eqref{eq_scheme_prediction}-\eqref{eq_scheme_correction} is bound-preserving and mass-conservative.
\end{lemma}

Before stating our stability results, we briefly recall the commonly used energy argument in the BDF literature. To concretely illustrate the key idea, we consider the scheme $D_{\dt}^k u^{n+1} -\Delta u^{n+1}=0$, \ie the temporal semi-discretization of the heat equation with homogeneous Neumann boundary condition, as an example. For the $L^\infty(L^2)$- and $L^2(H^1)$-stabilities, it follows from Dahlquist's $G$-stability theory and the Nevanlinna--Odeh multiplier technique \cite{Nevanlinna_Odeh_1981} that there is a constant $0 \leq \eta^k < 1$, a constant vector $(\delta_i)_{i=0}^k$ and a symmetric positive definite matrix $(g_{ij}^k)_{i,j=0}^{k-1}$ such that 
\begin{subequations}\label{eq_G_stability_L2_heat}
\small 
\begin{align}
    (\alpha_k u^{n+1} - A_k(u^n) , u^{n+1}-\eta^k u^n) = \sum_{i,j=0}^{k-1} g_{ij}^k (u^{n+1-i} , u^{n+1-j}) - \sum_{i,j=0}^{k-1} g_{ij}^k (u^{n-i} , u^{n-j}) +  \norm{ \sum_{i=0}^k \delta_i u^{n+1-i} }^2,\\
    (\nabla u^{n+1},\nabla (u^{n+1} - \eta^k u^n )) = \frac{\eta^k}{2} \Big( \norm{\nabla u^{n+1}}^2 - \norm{\nabla u^n}^2 \Big) + (1-\eta^k) \norm{\nabla u^{n+1}}^2 + \frac{\eta^k}{2} \norm{\nabla(u^{n+1}-u^n)}^2. 
\end{align}
\end{subequations}
Therefore, summing over $n\in\calN_k$ and using $\norm{u^{n+1}}^2 \leq C \sum_{i,j=0}^{k-1} g_{ij}^k (u^{n+1-i} , u^{n+1-j})$, we obtain the $L^\infty(L^2)$- and $L^2(H^1)$- stability. For the $L^\infty(H^1)$-stability, we test the scheme with $u^{n+1}-u^n$ \cite{Liao_Kang_2024} to find a symmetric positive semidefinite matrix $(Q_{ij}^k)_{i,j=0}^{k-1}$ and a constant $c_k>0$ such that
\begin{subequations}\label{eq_G_stability_H1_heat}
\begin{align}
    (\nabla u^{n+1},\nabla (u^{n+1} - u^n )) &= \frac{1}{2} \Big( \norm{\nabla u^{n+1}}^2 - \norm{\nabla u^n}^2 + \norm{\nabla(u^{n+1}-u^n)}^2 \Big),\\
    (\alpha_k u^{n+1} - A_k(u^n) , u^{n+1} - u^n ) &\geq \sum_{i,j=0}^{k-1} Q_{ij}^k (d^{n+1-i} , d^{n+1-j}) - \sum_{i,j=0}^{k-1} Q_{ij}^k (d^{n-i} , d^{n-j}) +  c_k \norm{  d^{n+1} }^2,
\end{align}
\end{subequations}
with $d^{n+1}\eqq u^{n+1}-u^n$ and $d^0\eqq 0$. Without loss of generality, we take $c_k<\alpha_k/4$ to simplify the subsequent analysis.  This telescoping structure implies the expected $L^\infty(H^1)$-stability.

Inspired by the above argument, we introduce the correction residual $\xi_h^{n+1}\eqq \Tilde{u}_h^{n+1}-u_h^{n+1}$, and reformulate the numerical scheme in the strong form
\begin{equation}\label{eq_reformulation_strong}
    D_{\dt}^k u_h^{n+1} + \calL_h u_h^{n+1} +B^k ( \calC_h(u_h^{n+1}) + g_h(u_h^{n+1}) -\overline{g_h(u_h^{n+1})} ) + (\frac{\alpha_k}{\dt}I + \calL_h )\xi_h^{n+1} =0 \quad \forall n\in\calN_k.
\end{equation}
Although $(\frac{\alpha_k}{\dt}I + \calL_h )\xi_h^{n+1}$ has no sign a priori, we have
\begin{equation}\label{eq_VI_L2}
    (\xi_h^{n+1},u_h^{n+1}-v_h)\geq 0 \quad \forall v_h\in X_h,
\end{equation}
known as the variational inequality or the first-order optimality condition of the $L^2$-minimization problem \eqref{eq_scheme_correction}. This motivates the self-adjoint operators acting on functions in $V_h^p$ with fixed $k$:
\begin{equation}\label{eq_rescaling_operator}
    \calR_{dis}\eqq (I+\frac{\dt}{\alpha_k}\calL_h)^{-1}, \quad \calL_{dis}=\calR_{dis}\calL_h = \frac{\alpha_k}{\dt} (I-\calR_{dis}).
\end{equation}

For the later error analysis, we extend these operators to $L^2(\Dom)$ by
\begin{equation}\label{eq_extended_weighted_operators}
    \calR_{dis}v \eqq (I-P_h)v + \calR_{dis} P_hv,
    \qquad
    \calL_{dis}v \eqq \calL_{dis} P_hv,
    \qquad v\in L^2(\Dom),
\end{equation}
with $P_h$ the standard $L^2$-projector. We notice that these extended operators are self-adjoint, nonnegative and
\begin{equation}\label{eq_extended_weighted_norms}
    \norm{v}_{\calR_{dis}}^2
    =\norm{(I-P_h)v}^2+\norm{P_hv}_{\calR_{dis}}^2,
    \qquad
    \norm{v}_{\calL_{dis}}^2
    =\norm{P_h v}_{\calL_{dis}}^2, \qquad \forall v\in L^2(\Dom).
\end{equation}

We have the following contraction properties:
\begin{lemma}[$L^2$-Contraction property of $\calR_{dis}$]
    For $\calR_{dis}$ defined in \eqref{eq_rescaling_operator}, we have
    \begin{equation}
        \norm{\calR_{dis}v_h} \leq \norm{v_h}, \qquad  \norm{(I-\calR_{dis})v_h} \leq \norm{v_h} \quad \forall v_h\in V_h^p.\label{eq_contraction_R_dis}
    \end{equation}
\end{lemma}

\begin{proof}
    Let $y_h=\calR_{dis} v_h$, the definition of $\calL_{dis}$ in \eqref{eq_rescaling_operator} and the commuting property
    \begin{equation}\label{eq_commute_opertaors}
    \frac{\dt}{\alpha_k} \calR_{dis} \calL_h = I - \calR_{dis} =  \calL_h \frac{\dt}{\alpha_k} \calR_{dis}
    \end{equation}
    gives 
    \begin{equation*}
        \norm{y_h}^2 \leq (y_h,y_h) + \frac{\dt}{\alpha_k}(\calL_h y_h,y_h)= ( (\calR_{dis}+ \frac{\dt}{\alpha_k}\calL_{dis}) y_h,v_h) = (v_h,y_h) \leq \norm{v_h}\norm{y_h},
    \end{equation*}
    which implies the first inequality in \eqref{eq_contraction_R_dis}.
    
    The second inequality in \eqref{eq_contraction_R_dis} can be proved with the same spirit. Indeed, we have
    \begin{align*}
        ((I-\calR_{dis}) v_h , v_h ) = (\frac{\dt}{\alpha_k} \calL_h y_h, y_h + \frac{\dt}{\alpha_k} \calL_h y_h ) = \frac{\dt}{\alpha_k} a_h(y_h,y_h) + \norm{(I-\calR_{dis}) v_h}^2 \geq \norm{(I-\calR_{dis}) v_h}^2.
    \end{align*}
    Then, the Cauchy-Schwarz inequality concludes the proof.
\end{proof}

Applying the elliptic solution operator $\calR_{dis}$ in the reformulated equation \eqref{eq_reformulation_strong}, we arrive at a weighted reformulation:
\begin{equation}\label{eq_scheme_weighted}
    \calR_{dis} D_{\dt}^k u_h^{n+1} + \calL_{dis} u_h^{n+1} + \calR_{dis} B^k ( \calC_h(u_h^{n+1}) + g_h(u_h^{n+1}) -\overline{g_h(u_h^{n+1})} ) + \frac{\alpha_k}{\dt}\xi_h^{n+1} =0,
\end{equation}

We notice that such weighted reformulation is essential in our analysis, as it allows us to eliminate $\xi_h^{n+1}$ by using \eqref{eq_VI_L2}:
\begin{remark}[Role of the weighted reformulation]
    As stated in \cite{Cheng_Fang_Shen_2026}, the contraction feature of the $L^2$-projection is not sufficient to derive the energy estimates.
    In particular, one difficulty is how to control $\xi_h^{n+1}$.
    For stationary problems, this residual can be estimated by combining the error estimate of the prediction step and the approximation properties of a structure-preserving candidate, as in \cite[Theorem 5.1]{Shen_Wang_2026_1}.
    However, the extension of this argument to time-dependent problems is nontrivial, owing to the fact that the prediction step depends on the corrected solutions at previous time levels.

    Similar difficulties have also been encountered in the analysis of high-order BDF projection methods for nonlinear ODE systems with algebraic constraints \cite{Eich_1993} and harmonic map heat flows \cite{Bai_Gui_Li_2025}.
    In both works, the geometry of smooth constraint manifolds provides additional orthogonality properties to control the correction-related terms.
    However, such orthogonality properties do not hold in our case, hence the extension of their argument to our case is nontrivial.

    For the inequality constraints considered in this work, this difficulty can be naturally overcome by performing the correction in the $\norm{\cdot}^2+\frac{\dt}{\alpha_k}a_h(\cdot,\cdot)$-metric.
    Indeed, such a choice leads to a variational inequality formulation of the prediction-correction scheme, which facilitates the application of the standard BDF stability analysis \cite{Cheng_Fang_Shen_2026}.
    The practical price of this remedy is to solve a large linear system at each iteration of the correction step.

    With the weighted reformulation \eqref{eq_scheme_weighted}, we retain the computationally efficient $L^2$-correction and are able to apply the optimality condition \eqref{eq_VI_L2} directly by choosing suitable test functions, without explicitly estimating $\xi_h^{n+1}$.
\end{remark}

The first application of the weighted formulation \eqref{eq_scheme_weighted} with \eqref{eq_VI_L2} is $L^\infty(L^2)$- and weighted $L^2(H^1)$-stability estimates:
\begin{lemma}[$L^\infty(L^2)$- and weighted $L^2(H^1)$-stabilities]\label{lemmma_L2_stability}
    The numerical solution produced by the scheme \eqref{eq_scheme_prediction}-\eqref{eq_scheme_correction} satisfies
    \begin{equation}\label{eq_L2_stability}
        \max_{n\in\calN_k} \norm{u_h^{n+1}}^2+ \max_{n\in\calN_k} \norm{u_h^{n+1}}_{\calR_{dis}}^2 + \sum_{n\in\calN_k} \dt \norm{u_h^{n+1}}_{\calL_{dis}}^2 \leq C (1+T),
    \end{equation}
    where 
    \begin{equation}\label{eq_weighted_norm}
        \norm{v_h}_{\calR_{dis}}^2 \eqq (\calR_{dis} v_h , v_h ), \quad \norm{v_h}_{\calL_{dis}}^2 \eqq (\calL_{dis} v_h , v_h ) \quad \forall v_h\in V_h^p.
    \end{equation}
\end{lemma}

\begin{proof}
    Inspired by \cite{Cheng_Fang_Shen_2026}, we define $w_h^{n+1}=u_h^{n+1}-m$ and the test function $v_h= w_h^{n+1}-\eta^k w_h^n = u_h^{n+1} - [ \eta^k u_h^n + (1-\eta^k) m]$ with $\eta^k u_h^n + (1-\eta^k) m \in X_h$. Since $\calR_{dis} 1 = 1$ and $\calL_{dis} 1 = 0$, we can rewrite \eqref{eq_scheme_weighted} as
    \begin{equation*}
         D_{\dt}^k (\calR_{dis}w_h^{n+1}) + \calL_{dis} w_h^{n+1} + \calR_{dis} B^k ( \calC_h(u_h^{n+1}) + g_h(u_h^{n+1}) -\overline{g_h(u_h^{n+1})} ) + \frac{\alpha_k}{\dt}\xi_h^{n+1} =0.
    \end{equation*}
    Testing this equation with $v_h = w_h^{n+1}-\eta^k w_h^n$, using the optimality condition \eqref{eq_VI_L2}, and introducing the abbreviation $\calC_h^{n+1}=B^k (\calC_h(u_h^{n+1}) )$ and $\calN_h^{n+1} = B^k( g_h(u_h^{n+1}) -\overline{g_h(u_h^{n+1})} )$, we arrive at
    \begin{align*}
         (D_{\dt}^k\calR_{dis}w_h^{n+1},w_h^{n+1}-\eta^k w_h^n) + (\calL_{dis} w_h^{n+1} , w_h^{n+1}-\eta^k w_h^n ) + (\calR_{dis} (\calC_h^{n+1} + \calN_h^{n+1}) , w_h^{n+1}-\eta^k w_h^n ) \leq 0.
    \end{align*}
    Now we estimate the above terms one by one. Since $\calR_{dis}$ and $\calL_{dis}$ are self-adjoint, following the same argument in \eqref{eq_G_stability_L2_heat}, we have, with $\calG_{\calR}^n = \sum_{i,j=0}^{k-1} g_{ij}^k (\calR_{dis} w_h^{n-i},w_h^{n-j})$,
    \begin{align*}
        &\quad (D_{\dt}^k\calR_{dis}w_h^{n+1},w_h^{n+1}-\eta^k w_h^n) + (\calL_{dis} w_h^{n+1} , w_h^{n+1}-\eta^k w_h^n ) \\
        &\geq \frac{1}{\dt}(\calG_{\calR}^{n+1} -  \calG_{\calR}^n) +  \frac{\eta^k}{2} ( \norm{ w_h^{n+1} }_{\calL_{dis}}^2 - \norm{ w_h^n }_{\calL_{dis}}^2 ) + (1-\eta^k) \norm{ w_h^{n+1} }_{\calL_{dis}}^2 + \frac{\eta^k}{2} \norm{ w_h^{n+1}-w_h^n }_{\calL_{dis}}^2.
    \end{align*}
    For the reaction term, we use the fact that the numerical solution $u_h^n$ is uniformly bounded, $g\in \calC^1([a,b])$ and the contraction property of $\calR_{dis}$ \eqref{eq_contraction_R_dis} to infer
    \begin{equation*}
        \left| (\calR_{dis} \calN_h^{n+1} , w_h^{n+1}-\eta^k w_h^n ) \right| \leq C.
    \end{equation*}
    For the transport term, we invoke the discrete trace and inverse inequalities
    \begin{equation}\label{eq_dis_trace_inverse}
        \norm{v_h}_{\partial K} \leq C h_K^{-1/2} \norm{v_h}_K, \quad \norm{\nabla v_h}_K \leq C h_K^{-1} \norm{v_h}_K \quad \forall v_h\in V_h^p, \quad \forall K\in \calT_h,
    \end{equation}
    the transport discretization \eqref{eq_dis_transport}, the boundedness of functions in $X_h$, Lipschitz continuity of $\bbf$, and the seminorm equivalence \eqref{eq_ah_coercive}, to find
    \begin{equation*}
        | (\calC_h(v_h),z_h) | \leq \Big( \sum_{K\in\calT_h} \norm{\bbf_h(v_h)}_K\norm{\nabla z_h}_K + \sum_{F\in\calF_h^\circ} \norm{\avg{\bbf_h(v_h)}}_F \norm{\jump{z_h}}_F \Big) \leq C a_h(z_h,z_h)^{\frac{1}{2}},
    \end{equation*}
    for all $v_h\in X_h$ and $z_h\in V_h^p$. Young's inequality then leads to
    \begin{align*}
        | (\calR_{dis} \calC_h^{n+1},w_h^{n+1} - \eta^k w_h^n) | &= | ( \calC_h^{n+1},\calR_{dis} (w_h^{n+1} - \eta^k w_h^n) ) | \\
        &\leq C \epsilon^{-1} + \epsilon a_h(\calR_{dis} (w_h^{n+1} - \eta^k w_h^n),\calR_{dis} (w_h^{n+1} - \eta^k w_h^n)),
    \end{align*}
    with $\epsilon$ determined later. Now we estimate the last term in above estimate. Setting $y_h=\calR_{dis} (w_h^{n+1} - \eta^k w_h^n)$, we have $\calL_{dis}(w_h^{n+1} - \eta^k w_h^n) = \calL_h y_h$, which leads to
    \begin{equation*}
        a_h(y_h,y_h) \leq a_h(y_h,y_h) + \frac{\dt}{\alpha_k} \norm{\calL_h y_h}^2 = (\calL_h y_h, y_h + \frac{\dt}{\alpha_k} \calL_h y_h) = \norm{w_h^{n+1} - \eta^k w_h^n}_{\calL_{dis}}^2.
    \end{equation*}
    Therefore, we pick $\epsilon=\frac{1}{4}$ and notice that $0\leq (\eta^k)^2 \leq \eta^k < 1$, to find
    \begin{equation*}
        | (\calR_{dis} \calC_h^{n+1},w_h^{n+1} - \eta^k w_h^n) | \leq C + \frac{\eta^k}{2}\norm{w_h^{n+1}-w_h^n}_{\calL_{dis}}^2 + \frac{1-\eta^k}{2}\norm{w_h^{n+1}}_{\calL_{dis}}^2.
    \end{equation*}

    For the given data $u_h^n\in X_h$, $n=0,...,k-1$, \eqref{eq_rescaling_operator} implies that
    \begin{equation*}
        \norm{u_h^n}_{\calR_{dis}}^2 + \frac{\dt}{\alpha_k} \norm{u_h^n}_{\calL_{dis}}^2 = \norm{u_h^n}^2 \leq C,
    \end{equation*}
    hence we collect all estimates above and sum over $n\in\calN_k$ to conclude the proof for the weighted $L^\infty(L^2)$- and $L^2(H^1)$- (semi)norms. The relation $\norm{u_h^n}_{\calR_{dis}}^2 + \frac{\dt}{\alpha_k} \norm{u_h^n}_{\calL_{dis}}^2 = \norm{u_h^n}^2$ with the stability in the weighted norms further implies the stability in the standard $L^\infty(L^2)$-norm.

\end{proof}

For the weighted $L^\infty(H^1)$-stability, we introduce further a seminorm equivalence :
\begin{lemma}[Seminorm equivalence in parabolic scaling]
    Let $v_h\in V_h^p$. We have
    \begin{equation}\label{eq_seminorm_equiv_parabolic_scaling}
        \norm{v_h}_{\calL_{dis}}^2 \leq \norm{v_h}_{\calL_h}^2 \leq C(1+\frac{\dt}{h^2})\norm{v_h}_{\calL_{dis}}^2, \quad \norm{v_h}_{\calL_{dis}}^2 = \norm{\calR_{dis} v_h}_{\calL_h}^2 + \frac{\alpha_k}{\dt} \norm{(I-\calR_{dis})v_h}^2,
    \end{equation}
    with $\norm{v_h}_{\calL_h}^2 \eqq (\calL_h v_h , v_h )$.
\end{lemma}

\begin{proof}
    Let $y_h=\calR_{dis} v_h$. We start by proving $\norm{v_h}_{\calL_{dis}}^2 \leq \norm{v_h}_{\calL_h}^2 \leq C(1+\frac{\dt}{h^2})\norm{v_h}_{\calL_{dis}}^2$. We have the identity
    \begin{equation*}
        \norm{v_h}_{\calL_h}^2 = a_h(y_h+\frac{\dt}{\alpha_k}\calL_h y_h,y_h+\frac{\dt}{\alpha_k}\calL_h y_h) = \norm{y_h}_{\calL_h}^2 + 2\frac{\dt}{\alpha_k}\norm{\calL_h y_h}^2 + \frac{\dt^2}{\alpha_k^2}\norm{\calL_h y_h}_{\calL_h}^2.
    \end{equation*}
    Now the inequality $ 2\frac{\dt}{\alpha_k}\norm{\calL_h y_h}^2 + \frac{\dt^2}{\alpha_k^2}\norm{\calL_h y_h}_{\calL_h}^2\geq  \frac{\dt}{\alpha_k}\norm{\calL_h y_h}^2$ and the definition of $y_h$ implies the lower bound. For the upper bound, the inverse estimate \eqref{eq_dis_trace_inverse} implies $\norm{\calL_h y_h}_{\calL_h}^2 \leq C h^{-2}\norm{\calL_h y_h}^2$, which leads to
    \begin{equation*}
        \norm{v_h}_{\calL_h}^2 \leq \norm{y_h}_{\calL_h}^2 + 2\frac{\dt}{\alpha_k}\norm{\calL_h y_h}^2 + C\frac{\dt^2}{\alpha_k^2h^2}\norm{\calL_h y_h}^2\leq C (1+ \frac{\dt}{h^2}) (\norm{y_h}_{\calL_h}^2 + \frac{\dt}{\alpha_k}\norm{\calL_h y_h}^2).
    \end{equation*}
    Therefore, the relation $(\calL_{dis} v_h, v_h) = (\calL_h y_h, y_h + \dt/\alpha_k \calL_h y_h) = \norm{y_h}_{\calL_h}^2 + \dt/\alpha_k \norm{\calL_h y_h}^2$ implies the expected upper bound.
    
    For the last identity in \eqref{eq_seminorm_equiv_parabolic_scaling}, we recall $\frac{\alpha_k}{\dt} (I-\calR_{dis})v_h = \calL_h \calR_{dis} v_h$ to infer
    \begin{align*}
        \norm{v_h}_{\calL_{dis}}^2 &= \frac{\alpha_k}{\dt}( (I-\calR_{dis})v_h , (I-\calR_{dis})v_h + \calR_{dis}v_h ) = (\calL_h \calR_{dis}v_h, \calR_{dis}v_h ) + \frac{\alpha_k}{\dt}\norm{(I-\calR_{dis})v_h}^2\\
        & = \norm{\calR_{dis} v_h}_{\calL_h}^2 + \frac{\alpha_k}{\dt} \norm{(I-\calR_{dis})v_h}^2,
    \end{align*}
    which concludes the proof.
\end{proof}

Then, we derive a weighted $L^\infty(H^1)$-stability.
\begin{lemma}[Weighted $L^\infty(H^1)$-stability]\label{lemmma_H1_stability}
    Assume that $\bbf=\boldsymbol{0}$. Then there is a constant $\dt_*$ such that for all $\dt \leq \dt_*$, the numerical solution produced by the scheme \eqref{eq_scheme_prediction}-\eqref{eq_scheme_correction} satisfies
    \begin{equation}\label{eq_H1_stability}
        \max_{n\in\calN_k} \calE_h^{n+1}  \leq \exp(CT(h^2+\dt)) \calE_h^{k-1},
    \end{equation}
    where 
    \begin{align}
        \calE_h^{n+1} &\eqq \frac{1}{2} \norm{u_h^{n+1}}_{\calL_{dis}}^2 + \int_\Dom G_h(u_h^{n+1}) \nonumber\\
        &\quad + \frac{1}{\dt} \sum_{i,j=0}^{k-1}Q_{ij}^k (\calR_{dis} d_h^{n+1-i} , d_h^{n+1-j} ) + C_1 \sum_{i=0}^{k-2}|\gamma_i|\sum_{j=0}^i \norm{d_h^{n+1-j} }^2 + C_2,
    \end{align}
    $d_h^n\eqq u_h^n-u_h^{n-1}$ for $n\geq1$ and $d_h^0\eqq0$,  
    $G_h(u_h^{n+1})\eqq \calI_h ( G(u_h^{n+1}) ) = \sum_{i\in\calV} G(u_h^{n+1}(\xcoord_i))\varphi_i$, $(\gamma_i)_{i=0}^{k-2}$, $C_1$ and $C_2$ are fixed  constants, and  $\sum_{i=0}^{-1}$ is understood as zero.
\end{lemma}

\begin{proof}
    We recall that $\calN_h^{n+1} = B^k( g_h(u_h^{n+1}) -\overline{g_h(u_h^{n+1})} )$. Testing the equation \eqref{eq_scheme_weighted} by $d_h^{n+1}$ and using the optimality condition \eqref{eq_VI_L2}, we obtain
    \begin{equation*}
        (D_{\dt}^k (\calR_{dis} u_h^{n+1}) , d_h^{n+1} ) + (\calL_{dis}u_h^{n+1}, d_h^{n+1}) + (\calN_h^{n+1},d_h^{n+1}) - ( (I-\calR_{dis})\calN_h^{n+1}, d_h^{n+1} ) \leq 0.
    \end{equation*}
     Each term in the above inequality will be estimated one by one. 

    \paragraph*{Time difference and diffusion terms.}
    For the first two terms, we use the fact that $\calR_{dis}$ and $\calL_{dis}$ are self-adjoint, and apply \eqref{eq_G_stability_H1_heat} to find
    \begin{align*}
        &(D_{\dt}^k (\calR_{dis} u_h^{n+1}) , d_h^{n+1} ) + (\calL_{dis}u_h^{n+1}, d_h^{n+1}) \geq \frac{1}{2} \Big( \norm{u_h^{n+1}}_{\calL_{dis}}^2 - \norm{u_h^n}_{\calL_{dis}}^2 + \norm{d_h^{n+1}}_{\calL_{dis}}^2  \Big)\\
        &\quad +\frac{1}{\dt} \Big( \sum_{i,j=0}^{k-1} Q_{ij}^k (\calR_{dis} d_h^{n+1-i}, d_h^{n+1-j}) - \sum_{i,j=0}^{k-1} Q_{ij}^k (\calR_{dis} d_h^{n-i}, d_h^{n-j}) + c_k \norm{d_h^{n+1}}_{\calR_{dis}}^2 \Big). 
    \end{align*}

    \paragraph{Unweighted reaction term.}
    For the third term, we first use the mean-free condition $\int_\Dom d_h^{n+1} =0$ to find
    \begin{equation*}
        (\calN_h^{n+1},d_h^{n+1}) = ( B^k (g_h(u_h^{n+1}) ) , d_h^{n+1}  ) = (g_h(u_h^n) + \sum_{i=0}^{k-2} \gamma_i (g_h(u_h^{n-i})-g_h(u_h^{n-i-1})) , d_h^{n+1} ),
    \end{equation*}
    with constant vector $(\gamma_i)_{i=0}^{k-2}$ given by $(1)$, $(2,-1)$, $(3,-3,1)$ and $(4,-6,4,-1)$ for $k=2,3,4,5$, respectively. Since $g$ is Lipschitz continuous, the norm equivalence in finite dimensional space \cite{Ern_Guermond_2021} implies that for $i=0,...,k-2$,
    \begin{equation*}
        \norm{g_h(u_h^{n-i})-g_h(u_h^{n-i-1})} \leq C \norm{d_h^{n-i}}.
    \end{equation*}
    Therefore, setting $M_k \eqq \sum_{l=0}^{k-2} |\gamma_l|$, we have 
    \begin{equation*}
        (\sum_{i=0}^{k-2} \gamma_i (g_h(u_h^{n-i})-g_h(u_h^{n-i-1})) , d_h^{n+1} ) \geq - C \norm{d_h^{n+1}}^2 - C \sum_{i=0}^{k-2}|\gamma_i|\norm{d_h^{n-i}}^2.
    \end{equation*}
    Now we set $\calP^n \eqq \sum_{i=0}^{k-2} |\gamma_i| \sum_{j=0}^i \norm{d_h^{n-j}}^2$ to find
    \begin{equation*}
        \calP^{n+1}-\calP^{n} = M_k \norm{d_h^{n+1}}^2 - \sum_{i=0}^{k-2}|\gamma_i|\norm{d_h^{n-i}}^2,
    \end{equation*}
    which implies
    \begin{equation*}
        (\sum_{i=0}^{k-2} \gamma_i (g_h(u_h^{n-i})-g_h(u_h^{n-i-1})) , d_h^{n+1} ) \geq - (C + M_k) \norm{d_h^{n+1}}^2 + \Tilde{C}_1 (\calP^{n+1}-\calP^{n}),
    \end{equation*}
    with some constant $\Tilde{C}_1>0$. 
    
    Then, we measure $(g_h(u_h^n),d_h^{n+1})$. A direct error splitting gives
    \begin{align*}
        (g_h(u_h^n),d_h^{n+1}) &= \int_\Dom \Big( G_h(u_h^{n+1}) - G_h(u_h^n) \Big) + 
        \int_\Dom \Big(  g_h(u_h^n)d_h^{n+1}  - \calI_h(g_h(u_h^n) d_h^{n+1} )  \Big) \\
        &\quad - \int_\Dom \calI_h \Big( G(u_h^{n+1}) - G(u_h^n) -g(u_h^n)d_h^{n+1}   \Big) \eqq I_1+I_2+I_3,
    \end{align*}
    with the obvious notation. $I_1$ is the expected term, whereas the other two terms need further elaboration. Since $d_h^{n+1}$ is a polynomial of order $p$ in each cell $K\in\calT_h$, we have $\int_K (c_K d_h^{n+1} - \calI_h(c_K d_h^{n+1}))=0$ with $c_K= \frac{1}{|K|}\int_K g_h(u_h^n)$. Therefore, we apply the approximation properties of Lagrange interpolation, the Poincar\'e inequality, discrete inverse inequality \eqref{eq_dis_trace_inverse} and seminorm equivalence \eqref{eq_seminorm_equiv_parabolic_scaling} to find
    \begin{align*}
        |I_2| &= \Big| \sum_{K\in\calT_h} \int_K \Big(  (g_h(u_h^n)-c_K)d_h^{n+1}  - \calI_h((g_h(u_h^n)-c_K) d_h^{n+1} )  \Big) \Big| \\
        &\leq C h\norm{\nabla_h u_h^n}\norm{d_h^{n+1}} \leq C \dt ( h^2 + \dt ) \norm{u_h^n}_{\calL_{dis}}^2 + \frac{c_k}{4\dt} \norm{d_h^{n+1}}^2.
    \end{align*}
    For $I_3$, the cellwise stability of the Lagrange interpolation and $G'=g$ imply
    \begin{equation*}
        |I_3| =  \Big| \sum_{K\in\calT_h} \int_K \calI_h \Big( d_h^{n+1} \int_0^1 [g(u_h^n+s d_h^{n+1})-g(u_h^n)] \mathrm{d}s \Big) \Big| \leq C \norm{d_h^{n+1}}^2.
    \end{equation*}

    \paragraph*{Weighted reaction term.}
    It remains to control $-( (I-\calR_{dis})\calN_h^{n+1}, d_h^{n+1} )$. Similar to the estimate of $( \calN_h^{n+1}, d_h^{n+1} )$, we use the mean-free feature of $d_h^{n+1}$ and definition of $(\gamma_i)_{i=0}^{k-2}$ to obtain
    \begin{equation*}
        -( (I-\calR_{dis})\calN_h^{n+1}, d_h^{n+1} ) = -( (I-\calR_{dis})g_h(u_h^n) + \sum_{i=0}^{k-2} \gamma_i (I-\calR_{dis})(g_h(u_h^{n-i})-g_h(u_h^{n-i-1})) , d_h^{n+1}  ).
    \end{equation*}
    Since $I-\calR_{dis}=\frac{\dt}{\alpha_k}\calL_{dis}$ and that $g$ is Lipschitz continuous, we have 
    \begin{align*}
        \Big| ( (I-\calR_{dis})g_h(u_h^n) , d_h^{n+1}  ) \Big|  &= \Big| ( \frac{\dt}{\alpha_k}\calL_{dis}g_h(u_h^n) , d_h^{n+1}  ) \Big| \leq \frac{\dt}{\alpha_k}\norm{g_h(u_h^n)}_{\calL_{dis}}\norm{d_h^{n+1}}_{\calL_{dis}}\\
        &\leq \frac{1}{4}\norm{d_h^{n+1}}_{\calL_{dis}}^2 + C \dt^2 \norm{g_h(u_h^n)}_{\calL_{dis}}^2,
    \end{align*}
    where $\norm{g_h(u_h^n)}_{\calL_{dis}}^2$ needs a further control. Indeed, a direct application of norm equivalence \eqref{eq_seminorm_equiv_parabolic_scaling} leads to a rough bound $\norm{g_h(u_h^n)}_{\calL_{dis}}^2\leq C(1+\dt/h^2)\norm{u_h^n}_{\calL_{dis}}^2$, which contains unexpected parabolic scaling $\dt/h^2$. Then, for all $v_h \in V_h^p$, the Lipschitz continuity of $g$, the stability of cellwise Lagrange interpolation, and the discrete inverse inequality \eqref{eq_dis_trace_inverse} give that
    \begin{align*}
        \norm{g_h(v_h)}_{ \calL_h }^2 &= a_h(g_h(v_h),g_h(v_h)) \leq C \Big(  \sum_{K\in\calT_h}  \norm{\nabla (g_h(v_h) - g_h(c_K) )}_K^2 + \sum_{F\in\calF_h^\circ} \frac{\sigma_F}{h_F} \norm{\jump{g_h(v_h)}}_F^2 \Big) \leq C \norm{v_h}_{\calL_h}^2,
    \end{align*}
    with $c_K=\frac{1}{|K|}\int_K v_h$. 
    Next, the triangle inequality, $L^2$-contraction property \eqref{eq_contraction_R_dis}, Lipschitz continuity of $g$ and \eqref{eq_seminorm_equiv_parabolic_scaling} imply
    \begin{align*}
        \norm{g_h(u_h^n)}_{\calL_{dis}} &\leq \norm{g_h(\calR_{dis} u_h^n)}_{\calL_{dis}} + \norm{g_h(\calR_{dis} u_h^n)-g_h(u_h^n)}_{\calL_{dis}} \\
        &\leq \norm{g_h(\calR_{dis} u_h^n)}_{\calL_h } + \Big(\frac{\alpha_k}{\dt}\Big)^{\frac{1}{2}} \norm{g_h(\calR_{dis} u_h^n)-g_h(u_h^n)}\\
        &\leq  C \norm{\calR_{dis} u_h^n}_{\calL_h} + C \dt^{-1/2} \norm{(I-\calR_{dis})u_h^n} \leq C \norm{u_h^n}_{\calL_{dis}}.
    \end{align*}
    
    For the remaining temporal increment terms, we proceed as in $(\sum_{i=0}^{k-2} \gamma_i (g_h(u_h^{n-i})-g_h(u_h^{n-i-1})) , d_h^{n+1} )$, and use the $L^2$-contraction property \eqref{eq_contraction_R_dis} to find
    \begin{equation*}
        -(\sum_{i=0}^{k-2} \gamma_i (I-\calR_{dis})(g_h(u_h^{n-i})-g_h(u_h^{n-i-1})) , d_h^{n+1} ) \geq -(C+M_k) \norm{d_h^{n+1}}^2 + \Tilde{C}_1 (\calP^{n+1} - \calP^n).
    \end{equation*}

    \paragraph*{Combining the estimates.}
    Now, setting $C_1= 2\Tilde{C}_1$, collecting all estimates above, adding a sufficiently large constant $C_2>0$ to make $\int_\Dom G_h(v_h) + C_2\geq 0 $ for all $v_h\in X_h$, and recalling  the identity $\norm{d_h^{n+1}}^2=\norm{d_h^{n+1}}_{\calR_{dis}}^2 + \frac{\dt}{\alpha_k}\norm{d_h^{n+1}}_{\calL_{dis}}^2$ and $c_k<\frac{\alpha_k}{4}$, we have
    \begin{equation}\label{eq_dis_energy_decay_one_step}
        \calE_h^{n+1} +\left(
    \frac{3c_k}{4\dt}-C
    \right)\norm{d_h^{n+1}}^2 \leq \calE_h^n +  C \dt (\dt+h^2) \norm{u_h^n}_{\calL_{dis}}^2 \leq \Big( 1+C \dt (\dt+h^2) \Big) \calE_h^n.
    \end{equation}
    Therefore, for sufficiently small $\dt$, we can drop the term containing $\norm{d_h^{n+1}}^2$. Then, we iterate on $n\in\calN_k$ to complete the proof.
    
\end{proof}

We close this section with a remark concerning the constants in the above lemma.

\begin{remark}[Constants in the weighted $L^\infty(H^1)$-stability]\label{rmk_constants_energy_decay}
    The constants $C$ in \eqref{eq_dis_energy_decay_one_step} and $\dt_*$ may depend on the fixed BDF order, the Lipschitz constant of $g$, the mesh shape-regularity, etc. We do not track their explicit dependence because such dependence is not numerically sharp, based on our numerical observation in \S\ref{sec:num_test} and the observation in \cite{Quan_Wang_Wang_Xu_2026}. 
\end{remark}

\section{Error analysis}\label{sec:error_analysis}
In this section, we derive the error estimate in the $L^\infty(L^2)$-norm and weighted $L^2(H^1)$-seminorm.
This section is organized as follows: in the first part, we recall the standard argument used in the error analysis of BDF-type schemes, point out the difficulty of the standard argument in the bound-preserving case, and motivate the properties to overcome this difficulty at the continuous level; in the second part, we construct a suitable test function in $X_h$ for our error analysis; in the last part, we derive the error estimate, with optimal convergence rate in a weighted $L^2(H^1)$-seminorm.

\subsection{Standard BDF argument and PDE relative gaps}
In this part, we give a short review about the difficulties of error analysis in the standard argument. Recall that in Lemma \ref{lemmma_L2_stability}, we establish the stability by testing with $w_h^{n+1}-\eta^k w_h^n$ with $\eta^k>0$ for $k\geq 3$. Its analogue in the error analysis is $(u_h^{n+1}-\Pi_h^m u^{n+1} ) - \eta^k (u_h^n-\Pi_h^m u^n ) = u_h^{n+1} - ( \Pi_h^m u^{n+1} + \eta^k (u_h^n - \Pi_h^m u^n) )$, with the projector $\Pi_h^m$ to be determined later. We notice that if $\Pi_h^m u^{n+1} + \eta^k (u_h^n - \Pi_h^m u^n) \in X_h$, we can use the optimality condition \eqref{eq_VI_L2} to eliminate $\xi_h^{n+1}$ in the error equation.

In this work, we focus on the challenging case that $a$ and $b$ can be attained by the exact solution $u$. Therefore, a sufficient condition for $\Pi_h^m u^{n+1} + \eta^k (u_h^n - \Pi_h^m u^n) \in X_h$ is that for all $i\in\calV$,
\begin{align*}
    [(\Pi_h^m u^{n+1}(\xcoord_i) - a)  - \eta^k (\Pi_h^m u^n(\xcoord_i) - a)]  + [\eta^k (u_h^n(\xcoord_i)-a)] \geq 0,\\
    [b-(\Pi_h^m u^{n+1}(\xcoord_i))  - \eta^k (b-\Pi_h^m u^n(\xcoord_i) )]  + [\eta^k (b-u_h^n(\xcoord_i))] \geq 0.
\end{align*}
Since $u_h^n(\xcoord_i)-a \geq 0$ and $b - u_h^n(\xcoord_i) \geq 0$ by definition, once $\Pi_h^m u^{n+1}(\xcoord_i) - a  \geq \eta^k (\Pi_h^m u^n(\xcoord_i) - a)$ and $b-\Pi_h^m u^{n+1}(\xcoord_i)   \geq \eta^k (b-\Pi_h^m u^n(\xcoord_i))$, we have $\Pi_h^m u^{n+1} + \eta^k (u_h^n - \Pi_h^m u^n) \in X_h$. This naturally motivates the following assumption:
\begin{assumption}[Relative gaps]\label{assumption_relative_gap}
Assume that there exists $\dt_0>0$ such that, for all $\xcoord\in\bar{\Dom}$ and $0\leq s<t\leq T$ with $t-s\leq\dt_0$, the exact solution satisfies
\begin{equation}\label{eq_relative_gap}
    u(\xcoord,t)-a\geq\eta^k(u(\xcoord,s)-a),\qquad
    b-u(\xcoord,t)\geq\eta^k(b-u(\xcoord,s)).
\end{equation}
\end{assumption}

The following lemma gives a class of sufficient conditions for the relative gaps \eqref{eq_relative_gap}.
\begin{lemma}[Relative gaps of the exact solution]\label{lemma_relative_gap}
Let $u\in\calC^0([0,T];\calC^2(\bar{\Dom}))$ be a classical solution of \eqref{eq_model_pb} satisfying \eqref{eq_BPMC}.
Assume that
\begin{equation}\label{eq_constraint_g}
    g(a)<g(s)<g(b)\qquad\forall s\in(a,b),
\end{equation}
and for all $(\xcoord,t)\in\partial\Dom\times[0,T]$,
\begin{equation}\label{eq_assumption_flat_boundary}
    \nabla u=\boldsymbol{0},\quad\calL u\leq0\quad\text{if }u=a,
    \qquad
    \nabla u=\boldsymbol{0},\quad\calL u\geq0\quad\text{if }u=b.
\end{equation}
Then Assumption~\ref{assumption_relative_gap} holds true.
\end{lemma}

\begin{proof}
Since $a<m<b$, mass-conservation and \eqref{eq_constraint_g} imply $g(a)<\overline{g(u(t))}<g(b)$ for every $t\in[0,T]$.
In the level set $\{u=a\}$, we have $\nabla u=\boldsymbol{0}$ and $\calL u\leq0$ by minimality in the interior and by \eqref{eq_assumption_flat_boundary} on the boundary.
Hence we have
\begin{equation*}
    \partial_t u=-\calL u-\bbf'(u)\cdot\nabla u+\overline{g(u)}-g(u)
    \geq\overline{g(u)}-g(a)>0.
\end{equation*}
This implies $\partial_t (u-a)>0$ in $\{u=a\}$.
Then, by continuity and compactness, there exists $\delta>0$ such that $\partial_t (u-a) \geq 0$ where $0\leq u-a \leq \delta$.
On the other hand, if $u-a>\delta$, we have $\partial_t (u-a)\geq-\delta^{-1}\norm{\partial_t (u-a)}_{L^\infty(\Dom\times(0,T))} (u-a)$.
It follows that $\partial_t (u-a)\geq -C (u-a)$ in $\bar{\Dom}\times[0,T]$. Similar argument on $b-u$ leads to  $\partial_t (b-u)\geq -C (b-u)$ in $\bar{\Dom}\times[0,T]$.
These inequalities lead to, with $0\leq s\leq t\leq T$, 
\begin{equation}\label{eq_relative_gap_sharp}
    u(\xcoord,t)-a\geq \exp(-C(t-s))(u(\xcoord,s)-a), \quad b-u(\xcoord,t)\geq \exp(-C(t-s))(b-u(\xcoord,s))
    \qquad\forall\,\xcoord\in\bar{\Dom}.
\end{equation}
Then, sufficiently small $t-s$ implies the expected bounds.
\end{proof}

We notice that the main ingredients in our latter error analysis are the weighted formulation \eqref{eq_scheme_weighted} and the relative gaps \eqref{eq_relative_gap}. The former one can be naturally extended for the prediction-correction schemes in other model problems, whereas the latter one is more like an essential PDE-level property.
Therefore, we discuss the generality of relative gaps \eqref{eq_relative_gap} for other PDEs in the following remark:

\begin{remark}[Relative gaps for other PDEs]\label{rmk_relative_gap}
The argument of Lemma~\ref{lemma_relative_gap} also applies to a broader class of parabolic problems.
To illustrate this, consider a smooth nonnegative periodic solution of
\begin{equation}\label{eq_auxiliary_parabolic}
    \partial_t w-D_0\Delta w+\bb\cdot\nabla w\geq cw,\qquad D_0>0,
\end{equation}
with continuous bounded coefficients $\bb$ and $c$, and the initial condition $w_0\not\equiv0$.
The strong maximum principle implies that $w(\cdot,t)>0$ for all $t>0$.
Assume further that $\Delta w_0>0$ on $\{w_0=0\}$.
On this set, since $\nabla w_0=\boldsymbol{0}$, \eqref{eq_auxiliary_parabolic} gives $\partial_t w(\cdot,0)\geq D_0\Delta w_0>0$.
The same compactness argument as in Lemma~\ref{lemma_relative_gap} yields $\partial_t w\geq-Cw$.
Consequently, for any $c_0\in(0,1)$ and sufficiently small $\dt$, we have
\begin{equation}\label{eq_relative_gap_auxiliary}
    w(\cdot,t+\dt)\geq c_0w(\cdot,t)
    \qquad\forall t\in[0,T-\dt].
\end{equation}
Under the above regularity and initial-data assumptions, we briefly illustrate the applicability of this argument to two model problems with sufficiently smooth solutions, as examples.

\textbf{Allen--Cahn equation.}
Consider the Allen--Cahn equation \cite{Allen_Cahn_1979}
\begin{equation*}
    \partial_t u-\epsilon^2\Delta u+g(u)=0,
    \qquad g(a)=g(b)=0,
\end{equation*}
with $a\leq u\leq b$ and $g\in\calC^1([a,b])$.
Setting $w=u-a$ and $w=b-u$, respectively, we recover \eqref{eq_auxiliary_parabolic} with $D_0=\epsilon^2$, $\boldsymbol{b}=\boldsymbol{0}$ and
\begin{equation*}
    c=-\int_0^1 g'(a+s(u-a))\,\mathrm{d}s,
    \qquad
    c=-\int_0^1 g'(b+s(u-b))\,\mathrm{d}s,
\end{equation*}
respectively.
Hence \eqref{eq_relative_gap_auxiliary} gives the relative gaps with respect to both bounds.

\textbf{Poisson--Nernst--Planck system.}
Consider the reaction-free Poisson--Nernst--Planck system \cite{Bothe_Fischer_Pierre_Rolland_2014}
\begin{equation*}
    \partial_t u_i
    =D_i\DIV(\nabla u_i+z_i u_i\nabla\psi),
    \qquad
    -\epsilon^2\Delta\psi=\sum_{i=1}^N z_i u_i, \qquad \sum_{i=1}^N z_i\int_\Dom u_i^0=0,
\end{equation*}
where $u_i$ denotes the concentration of the $i$th ionic species, $D_i>0$ its diffusion coefficient, $z_i$ its valence, and $\psi$ the electric potential.
Expanding the first equation gives
\begin{equation*}
    \partial_t u_i-D_i\Delta u_i
    -D_i z_i\nabla\psi\cdot\nabla u_i
    =D_i z_i(\Delta\psi)u_i.
\end{equation*}
Therefore, \eqref{eq_relative_gap_auxiliary} holds for each concentration by taking $w=u_i$, $D_0=D_i$, $\boldsymbol{b}=-D_i z_i\nabla\psi$ and $c=D_i z_i\Delta\psi$.
\end{remark}

\begin{remark}[Scope of the relative-gap argument]\label{rmk_relative_gap_scope}
For $k=1,2$, we have $\eta^k=0$, in which case \eqref{eq_relative_gap} follows immediately from the bound-preservation of the exact solution.
For $\eta^k>0$, the relative gaps \eqref{eq_relative_gap} imply that the contact sets $\{\xcoord\in\bar{\Dom}:u(\xcoord,t)=a\}$ and $\{\xcoord\in\bar{\Dom}:u(\xcoord,t)=b\}$ are nonexpanding in time.
Indeed, suppose that $u(\xcoord,s)>a$ for some $\xcoord\in\bar{\Dom}$ and that $t_*>s$ is the first subsequent time at which $u(\xcoord,t_*)=a$.
Then, for sufficiently small $\epsilon>0$, \eqref{eq_relative_gap} gives
\begin{equation*}
    0=u(\xcoord,t_*)-a\geq\eta^k(u(\xcoord,t_*-\epsilon)-a)>0,
\end{equation*}
as a contradiction.
The same argument applies to the upper bound.
Nevertheless, the accuracy test in \S\ref{sec:num_test} exhibits convergence rates of order $p+1$ in the standard $L^2$-norm and order $p$ in the dG-seminorm, even for an exact solution with moving contact sets that violates \eqref{eq_relative_gap} for $\eta^k>0$. In addition, the convergence without this relative-gap assumption is discussed in Remark \ref{rmk_convergence_without_relative_gap}.
\end{remark}

\subsection{A structure-preserving candidate}
We recall that $\Pi_h^m u^{n+1} + \eta^k (u_h^n - \Pi_h^m u^n) \in X_h$, if
\begin{equation}\label{eq_dis_relative_gap}
    (\Pi_h^m u^{n+1}(\xcoord_i) - a) \geq \eta^k (\Pi_h^m u^n(\xcoord_i) - a), \quad b-(\Pi_h^m u^{n+1}(\xcoord_i))  \geq \eta^k (b-\Pi_h^m u^n(\xcoord_i) ) \quad \forall i\in\calV.
\end{equation}

Then, we construct a candidate in $X_h$ satisfying the above discrete relative gaps, and derive its approximation properties:
\begin{lemma}[A structure-preserving candidate with relative gaps]\label{lemma_opt_candidate}
    Let Assumption \ref{assumption_relative_gap} hold true, with $\dt\leq \dt_0$. We suppose in addition that $u\in \calC^0([0,T];H^{p+1}(\Dom)\cap W^{p,\infty}(\Dom))$. Then, there is a constant $h_0(u)>0$ such that for all $h\leq h_0(u)$, we have a function $\Pi_h^m u\in X_h$, satisfying the discrete relative gaps \eqref{eq_dis_relative_gap} and the convergence properties
    \begin{equation}\label{eq_approximation_Pih}
        \norm{u(t)-\Pi_h^m u(t)} + \norm{u(t)-\Pi_h^m u(t)}_{L^\infty(\Dom)} + \dgnorm{u(t)-\Pi_h^m u(t)}_* \leq C h^p \quad \forall t\in [0,T],
    \end{equation}
    where $\dgnorm{v}_*^2 \eqq \dgnorm{v}^2 + \sum_{F\in\calF_h^\circ} h_F \norm{\avg{\nabla v}\cdot \bn_F}_F^2$ for all $v\in V_h^p + H^2(\Dom)$.
    
    In addition, $\Pi_h^m$ commutes with $D_{\dt}^k$ in the sense that
    \begin{equation}\label{eq_commute_BDF_Pih}
    D_{\dt}^k\Pi_h^m u^{n+1}
    =(1-\theta)P_hD_{\dt}^k u^{n+1}
    \qquad\forall n\in\calN_k,
\end{equation}
where $\theta=O(h^p)$ is a time-independent relaxation parameter determined in the proof.
\end{lemma}

\begin{proof}
    Let $t\in[0,T]$ be arbitrary. This candidate is constructed as follows: first, we construct the $L^2$-projection $P_h u(t)$ in the dG space $V_h^p$; second, a space-time global constant shift is introduced to make it belong to $X_h$ and satisfy the commuting property \eqref{eq_commute_BDF_Pih}; finally, we show that it inherits the approximation properties and satisfies the discrete relative gaps \eqref{eq_dis_relative_gap}. 

    \paragraph*{$L^2$-projection.} We recall the standard $L^2$-projection $P_h u(t)\in V_h^p$ is defined by
    \begin{equation*}
        (P_h u(t) - u(t),v_h) =0 \quad \forall v_h\in V_h^p.
    \end{equation*}
    $P_h u(t)$ satisfies the standard approximation estimates in spatial $L^\infty$-, $L^2$- and $H^1$-(semi)norms, and it satisfies the local mass conservation $\int_K P_h u(t)-u(t)=0$ for all $K\in\calT_h$. This projection is, however, not bound-preserving in general.

    \paragraph*{A global shift.} We introduce
    \begin{equation*}
        \rho \eqq \min \{ m-a , b- m \} >0, \quad \epsilon_h\eqq \sup_{t\in[0,T]} \max_{i\in\calV} |(I-P_h) u(\xcoord_i,t)|.
    \end{equation*}
    The regularity assumption of $u$ implies that there is a constant $C_3>0$ uniform in $t$ such that $\epsilon_h\leq C_3 h^p$.
    Next, we define a time-independent relaxation parameter
    \begin{equation*}
        \theta \eqq \frac{2(1+\eta^k)}{(1-\eta^k)\rho}C_3h^p, 
    \end{equation*}
    which takes value in $[0,1)$ for sufficiently small $h$. We assume in the rest of this proof that $h$ is small enough to have $\theta<1$. 
    Then, we construct
    \begin{equation*}
        \Pi_h^m u (t) \eqq (1-\theta) P_h u(t) + \theta m.
    \end{equation*}
    Since $\theta\in[0,1)$, we have the global mass-conservation $\int_\Dom \Pi_h^m u(t) = (1-\theta)\int_\Dom P_h u(t) + \theta |\Dom|m =|\Dom|m$. For the bound-preservation, our choice of $\theta$ implies that
    \begin{equation*}
        \rho\theta> \frac{(1+\eta^k)C_3h^p}{(1-\eta^k)}\geq \frac{(1+\eta^k)}{(1-\eta^k)}\epsilon_h\geq \frac{(1+\eta^k)}{(1-\eta^k)}(1-\theta)\epsilon_h.
    \end{equation*}
    On the other hand, the definition of $\epsilon_h$ gives that for all $i\in\calV$,
    \begin{equation*}
        (P_h u(t))(\xcoord_i)-a \geq [(P_h u(t))(\xcoord_i)-u(\xcoord_i,t)]+ [u(\xcoord_i,t)-a] \geq -\epsilon_h, \quad (P_h u(t))(\xcoord_i)-b \leq \epsilon_h.
    \end{equation*}
    Combining this estimate and the above $\theta$ bound, we arrive at
    \begin{align*}
        (\Pi_h^m u(t))(\xcoord_i) - a &= (1-\theta) (P_h u(t)-u(t))(\xcoord_i) + (1-\theta)(u(\xcoord_i,t)-a) + \theta (m-a)\\
        &\geq - (1-\theta)\epsilon_h + \theta (m-a) \geq 0,
    \end{align*}
    and $b - (\Pi_h^m u(t))(\xcoord_i)  \geq - (1-\theta)\epsilon_h + \theta (b-m) \geq 0$ for all $i\in\calV$. This implies $\Pi_h^m u(t)\in X_h$.

    Then, the commuting property \eqref{eq_commute_BDF_Pih} is a direct consequence of the fact that $P_h$, $\theta$ and $m$ are independent of $t$.

    \paragraph*{Approximation properties and relative gaps}
    We notice that the standard $L^2$-projection has the expected convergence properties, and $\theta=O(h^p)$. Hence the triangle inequality implies \eqref{eq_approximation_Pih}.

    For the discrete relative gaps \eqref{eq_dis_relative_gap}, we recall $|(I-P_h)u(\xcoord_i,t)|\leq \epsilon_h$ for all $t\in[0,T]$ and $i\in\calV$. The continuous relative gaps \eqref{eq_relative_gap} imply that for sufficiently small $\dt$,
    \begin{align*}
        (P_h u^{n+1}(\xcoord_i) -a) - \eta^k (P_h u^n(\xcoord_i) -a) \geq ( u^{n+1}(\xcoord_i) -a) - \eta^k ( u^n(\xcoord_i) -a) -(1+\eta^k)\epsilon_h\geq -(1+\eta^k)\epsilon_h,
    \end{align*}
    which leads to
    \begin{align*}
        (\Pi_h^m u^{n+1}(\xcoord_i) -a) - \eta^k (\Pi_h^m u^n(\xcoord_i) -a) \geq (1-\eta^k)\theta (m-a) - (1-\theta)(1+\eta^k)\epsilon_h\geq 0.
    \end{align*}
    Similar argument implies the second inequality in \eqref{eq_dis_relative_gap}. This concludes the proof.
    
\end{proof}

\subsection{Error estimate}

In this part, we derive an error estimate in the 
$L^\infty(L^2)$- and weighted $L^2(H^1)$-(semi)norms for the numerical scheme
\eqref{eq_scheme_prediction}--\eqref{eq_scheme_correction}.

\begin{theorem}[Error estimate]\label{thm_error_estimate}
    Let $k\in\{1,...,5\}$ and $p\geq1$. Suppose that the assumptions in 
    Lemma \ref{lemma_opt_candidate} hold true. In addition, assume that
    \begin{equation}\label{eq_assum_regularity_error}
    \begin{aligned}
        u&\in W^{k+1,\infty}((0,T];L^2(\Dom)),\\
        \bbf(u)&\in W^{k,\infty}((0,T];H^1(\Dom))
            \cap L^\infty((0,T];H^{p+1}(\Dom)),\\
        g(u)&\in W^{k,\infty}((0,T];L^2(\Dom))
            \cap L^\infty((0,T];H^{p+1}(\Dom)).
    \end{aligned}
    \end{equation}
    Suppose that the starting values $u_h^j\in X_h$, $j=0,...,k-1$, satisfy
    \begin{equation}\label{eq_error_starting_values}
        \sum_{j=0}^{k-1}\norm{u_h^j-u(t^j)}^2 \leq C(h^{2p}+\dt^{2k}).
    \end{equation}

    Let $h_0$ be the mesh threshold in Lemma \ref{lemma_opt_candidate} and let $\dt_0$ be the time step threshold in Assumption \ref{assumption_relative_gap}. Then, for
    $h\leq h_0$ and $\dt\leq\dt_0$, the solution of
    \eqref{eq_scheme_prediction}--\eqref{eq_scheme_correction}
    satisfies
    \begin{equation}\label{eq_error_estimate}
        \max_{n\in\calN_k}
        \norm{u(t^{n+1})-u_h^{n+1}}^2 + 
        \max_{n\in\calN_k}
        \norm{u(t^{n+1})-u_h^{n+1}}_{\calR_{dis}}^2
        +\sum_{n\in\calN_k}\dt
        \norm{u(t^{n+1})-u_h^{n+1}}_{\calL_{dis}}^2
        \leq C_T (h^{2p}+\dt^{2k}),
    \end{equation}
    with $C_T>0$ a generic constant depending on $T$.
\end{theorem}

\begin{remark}[Error estimate in standard Sobolev norms]\label{rmk_norm_equivalence}
    Let $v_h\in V_h^p$. Following the argument in \eqref{eq_seminorm_equiv_parabolic_scaling}, we have
    \begin{equation*}
        \norm{v_h}^2 \leq  C\Big( 1+ \frac{\dt}{h^2} \Big) \norm{v_h}_{\calR_{dis}}^2,\quad  \norm{v_h}_{\calL_h}^2 \leq C\Big( 1+ \frac{\dt}{h^2} \Big) \norm{v_h}_{\calL_{dis}}^2 .
    \end{equation*}
    Therefore, the error estimate in the unweighted $L^2(H^1)$-seminorm can be obtained under the parabolic scaling $\dt=O(h^2)$. 
    We believe that the restriction $\dt=O(h^2)$ is unnecessary in practice, as explored in \S\ref{sec:num_test}. In addition, we consider a sharp and detailed derivation of $\norm{v_h}^2\leq C (1 + \dt/h^2)  \norm{v_h}_{\calR_{dis}}^2$ to illustrate the possible overestimate of factor $\dt/h^2$. Let $\{ (\lambda_i,\phi_i) \}_{i=1}^{|\calV|}$ be the eigenpairs with $L^2$-orthonormal eigenvector of $\calL_h$ in $V_h^p$. We decompose $v_h=\sum_{i\in\calV}V_i \phi_i$ and $y_h=\calR_{dis} v_h = \sum_{i\in\calV}Y_i\phi_i$. The $L^2$-orthogonality of basis implies $(1+\lambda_i\dt/\alpha_k)Y_i = V_i$. Therefore, we have $\norm{v_h}^2 = \sum_{i=1}^{|\calV|} V_i^2$ and $\norm{v_h}_{\calR_{dis}}^2 = \sum_{i=1}^{|\calV|} \frac{V_i^2}{1 + \lambda_i \dt/\alpha_k}$, which leads to the expected $L^2$-bound, by taking $\lambda_i\leq C h^{-2}$. Although the factor $1+\dt/h^2$ is sharp for general discrete functions, it may considerably overestimate the difference between the standard and weighted (semi)norms for functions whose high-frequency components are sufficiently small.
    This behavior is tested numerically in \S\ref{sec:num_test} for several representative functions under the scalings $\dt=h$ and $\dt=h^2$.
    Moreover, the numerical experiments in \S\ref{sec:num_test} exhibit optimal convergence rates under the scaling $\dt=Ch$ for some smooth solutions.
\end{remark}

\begin{proof}
    The proof is divided into three parts. We establish the consistency error control in the first part; in the second part, we follow the argument in stability estimate \eqref{eq_L2_stability} to control the error involving $u_h^{n+1}- \Pi_h^m u(t^{n+1})$; finally, we combine the results from these two parts to conclude the proof for the weighted norms. The estimate in the standard $L^2$-norm is also derived at this step.
    
    For the sake of brevity, we set
    \begin{equation}
        z_h^n\eqq\Pi_h^m u^n,\quad
        e_h^n\eqq u_h^n-z_h^n,\quad
        \epsilon_{h,\dt}\eqq h^p+\dt^k,\quad \calN(u)\eqq g(u)-\overline{g(u)},\quad \calN_h(v_h)\eqq
    g_h(v_h)-\overline{g_h(v_h)}.
    \end{equation}
    Since $\int_\Dom u_h^n=\int_\Dom z_h^n = |\Dom| m$,
    $e_h^n$ is mean-free.

    \paragraph*{Step 1: consistency error control.}
    For the exact solution, we define the discrete transport
    functional with the exact flux by
    \begin{equation}\label{eq_exact_flux_functional}
        (\calC_h^{\rm ex}(u),v_h)
        \eqq-\sum_{K\in\calT_h}(\bbf(u),\nabla v_h)_K
        +\sum_{F\in\calF_h^\circ}
        (\avg{\bbf(u)}\cdot\bn_F,\jump{v_h})_F
        \qquad\forall v_h\in V_h^p.
    \end{equation}
    Cellwise integration by parts in the diffusion and
    transport terms leads to
    \begin{equation}\label{eq_exact_discrete_weak_form}
        (\partial_tu,v_h)+a_h(u,v_h)
        +(\calC_h^{\rm ex}(u),v_h)
        +(\calN(u),v_h)=0
        \qquad\forall v_h\in V_h^p.
    \end{equation}

    Now, we set
    $r^{n+1}\eqq D_{\dt}^ku^{n+1}
    -\partial_tu^{n+1}$. The regularity of $u$ gives
    $\norm{r^{n+1}}\leq C\dt^k$ \cite{Akrivis_Lubich_2015}. Hence we replace $\partial_t$ by $D_{\dt}^k$ in \eqref{eq_exact_discrete_weak_form} to find
    \begin{equation}\label{eq_exact_bdf_weak_form}
        (D_{\dt}^kP_hu^{n+1},v_h)
        +a_h(u^{n+1},v_h)
        +(\calC_h^{\rm ex}(u^{n+1}),v_h)
        +(\calN(u^{n+1}),v_h) =(r^{n+1},v_h)
        \qquad\forall v_h\in V_h^p.
    \end{equation}

    We recall from \eqref{eq_seminorm_equiv_parabolic_scaling} that, for all $\varphi_h\in V_h^p$, $ a_h(\calR_{dis}\varphi_h,\calR_{dis}\varphi_h) \leq \norm{\varphi_h}_{\calL_{dis}}^2$.
    We assume further that $\int_\Dom \varphi_h = 0$, which implies
    $\int_\Dom \calR_{dis}\varphi_h = 0$. Thus the
    broken Poincar\'e inequality  $\norm{\varphi_h}^2 \leq C \Big( \norm{\nabla_h \varphi_h}^2 + \sum_{F\in\calF_h^\circ} h_F^{-1} \norm{\jump{\varphi_h}}_F^2 \Big)$ (see, for example \cite[Theorem~4.1]{Buffa_Ortner_2009}) gives
    \begin{equation}\label{eq_error_L2_dual}
        |(v_h,\calR_{dis}\varphi_h)|
        \leq C \norm{v_h} \dgnorm{\calR_{dis}\varphi_h} \leq C \norm{v_h}
                    \norm{\varphi_h}_{\calL_{dis}}
        \qquad\forall v_h\in V_h^p.
    \end{equation}
    We then test \eqref{eq_exact_bdf_weak_form} with
    $\calR_{dis}\varphi_h$ and subtract it from 
    \eqref{eq_scheme_weighted} to obtain
    \begin{equation}\label{eq_error_equation_weighted}
    \begin{aligned}
        &(\calR_{dis}D_{\dt}^ke_h^{n+1},\varphi_h)
         +(\calL_{dis}e_h^{n+1},\varphi_h)
         +\frac{\alpha_k}{\dt}
                    (\xi_h^{n+1},\varphi_h)\\
        &\quad=
        (D_{\dt}^k(P_h u^{n+1} - z_h^{n+1}),
                    \calR_{dis}\varphi_h)
        +a_h(u^{n+1}-z_h^{n+1},
                    \calR_{dis}\varphi_h)\\
        &\qquad+
        \bigl( P_h\calN(u^{n+1}) - B^k\calN_h(u_h^{n+1}), \calR_{dis}\varphi_h\bigr)\\
        &\qquad+
        \bigl( \calC_h^{\rm ex}(u^{n+1}) -B^k\calC_h(u_h^{n+1}), \calR_{dis} \varphi_h\bigr) - (P_hr^{n+1},\calR_{dis}\varphi_h)\eqq \sum_{i=1}^5 E_i^{n+1},
    \end{aligned}
    \end{equation}
    with the obvious notation. We estimate the five terms on the right-hand side one by one.
    By the construction of $z_h^n$,
    $P_h u^n-z_h^n=\theta(P_h u^n - m)$, where
    $\theta=O(h^p)$ is independent of time. Thus
    \begin{equation}
        D_{\dt}^k ( P_h u^{n+1} - z_h^{n+1} )
        =\theta P_hD_{\dt}^ku^{n+1}.
    \end{equation}
    Since the BDF difference satisfies
    $\norm{D_{\dt}^ku^{n+1}}\leq
    C\norm{u_t}_{L^\infty(0,T;L^2(\Dom))}$, \eqref{eq_error_L2_dual} implies
    \begin{equation*}
        E_1^{n+1} \leq Ch^p\norm{\varphi_h}_{\calL_{dis}}.
    \end{equation*}
    
    Using the continuity of $a_h$ with respect to the augmented dG seminorm, \eqref{eq_approximation_Pih} and \eqref{eq_seminorm_equiv_parabolic_scaling}, we obtain
    \begin{align*}
        E_2^{n+1}
        \leq C\dgnorm{u^{n+1}-z_h^{n+1}}_{*} \dgnorm{\calR_{dis}\varphi_h} \leq Ch^p\norm{\varphi_h}_{\calL_{dis}}.
    \end{align*}
    
    Next, for the BDF residual term $E_5^{n+1}$, \eqref{eq_error_L2_dual} and
    $\norm{r^{n+1}}\leq C\dt^k$ imply
    \begin{equation*}
        E_5^{n+1} \leq C\dt^k\norm{\varphi_h}_{\calL_{dis}}.
    \end{equation*}

    For the reaction term $E_3^{n+1}$, the assumed $L^\infty(0,T;H^{p+1}(\Dom))$
    regularity of $g(u)$ gives $\norm{\calN(u^j)-\calN_h(u^j)} \leq C h^p$. By the Lipschitz continuity of $g$ and the norm equivalence in finite dimension, we have
    \begin{align*}
        \norm{g_h(z_h^j)-\calI_hg(u^j)} \leq C\norm{z_h^j-\calI_hu^j}\leq C\left(\norm{z_h^j-u^j}+\norm{u^j-\calI_hu^j}\right) \leq Ch^p.
    \end{align*}
    Combining this estimate with the approximation properties of $\calI_h$ and $P_h$, we obtain $\norm{\calN_h(z_h^j)-P_h\calN(u^j)}\leq Ch^p$. Next, the norm equivalence in finite dimension and the Lipschitz continuity of $g$ imply $\norm{\calN_h(u_h^j)-\calN_h(z_h^j)} \leq C\norm{e_h^j}$. 
    Then, the order-$k$ extrapolation estimate for
    $\calN(u)$ and \eqref{eq_error_L2_dual} therefore give
    \begin{equation*}
        E_3^{n+1} \leq C\norm{P_h\calN(u^{n+1}) - B^k\calN_h(u_h^{n+1})} \norm{\varphi_h}_{\calL_{dis}} \leq C\left(\epsilon_{h,\dt} +\sum_{j=1}^k \norm{e_h^{n+1-j}}\right)\norm{\varphi_h}_{\calL_{dis}}.
    \end{equation*}

    For the transport term $E_4^{n+1}$, the regularity assumption on $\bbf(u)$ implies 
    \begin{equation*}
        \norm{\bbf(u^j)-\calI_h \bbf(u^j) } + h\norm{\nabla_h(\bbf(u^j)-\calI_h \bbf(u^j))}+
         \left(\sum_{K\in\calT_h}
                    h_K\norm{ \bbf(u^j) -\calI_h \bbf(u^j)}_{\partial K}^2\right)^{1/2}
        \leq Ch^{p+1}.
    \end{equation*} 
    Moreover, the Lipschitz continuity of $\bbf$ and the discrete inverse inequality \eqref{eq_dis_trace_inverse} imply
    \begin{equation*}
        \norm{\bbf_h(z_h^j)-\calI_h\bbf(u^j)}^2 + \sum_{F\in\calF_h^\circ} h_F \norm{\bbf_h(z_h^j)-\calI_h\bbf(u^j)}_F^2  \leq C h^{2p}. 
    \end{equation*}
    It follows with \eqref{eq_error_L2_dual} that
    \begin{equation*}
        |(\calC_h(z_h^j)
             -\calC_h^{\rm ex}(u^j),\calR_{dis}\varphi_h)|
        \leq Ch^p a_h(\calR_{dis}\varphi_h,\calR_{dis}\varphi_h)^{1/2} \leq C h^p \norm{\varphi_h}_{\calL_{dis}}.
    \end{equation*}
    Then, the trace inequality and the temporal regularity of $\bbf(u)$ imply
    \begin{align*}
        &\norm{ \bbf(u^{n+1})-B^k\bbf(u^{n+1}) }^2
        +\sum_{F\in\calF_h^\circ}h_F\norm{ \bbf(u^{n+1})-B^k\bbf(u^{n+1}) }_F^2
        \\
        &\quad \leq C\left(\norm{ \bbf(u^{n+1})-B^k\bbf(u^{n+1}) }^2
        +h^2\norm{\nabla ( \bbf(u^{n+1})-B^k\bbf(u^{n+1})) }^2\right)
        \leq C\dt^{2k}.
    \end{align*}
    Therefore, the Cauchy--Schwarz inequality gives
    \begin{align*}
        \left|(\calC_h^{\rm ex}(u^{n+1})-B^k\calC_h^{\rm ex}(u^{n+1}),\calR_{dis}\varphi_h)\right| \leq C\dt^k\dgnorm{\calR_{dis}\varphi_h}
        \leq C\dt^k\norm{\varphi_h}_{\calL_{dis}}.
    \end{align*}
    Next, we apply the Lipschitz continuity of $\bbf$, the discrete inverse and trace inequalities \eqref{eq_dis_trace_inverse} and \eqref{eq_error_L2_dual} to find
    \begin{align*}
        |(\calC_h(z_h^j)-\calC_h(u_h^j),\calR_{dis}\varphi_h)| \leq C\norm{z_h^j-u_h^j}\dgnorm{\calR_{dis}\varphi_h} \leq C\norm{e_h^j}\norm{\varphi_h}_{\calL_{dis}}.
    \end{align*}
    Therefore, the triangle inequality implies
    \begin{align*}
        E_4^{n+1} \leq C\left(\epsilon_{h,\dt}
          +\sum_{j=1}^k\norm{e_h^{n+1-j}}\right)
          \norm{\varphi_h}_{\calL_{dis}}.
    \end{align*}

    Combining estimates for $E_i^{n+1}$, $i=1,...,5$, we arrive at
    \begin{equation}\label{eq_error_residual_bound}
        \sum_{i=1}^5 E_i^{n+1}\leq C\left(\epsilon_{h,\dt} + \sum_{j=1}^k\norm{e_h^{n+1-j}}\right) \norm{\varphi_h}_{\calL_{dis}}.
    \end{equation}

    \paragraph*{Step 2: error control for $e_h^{n+1}$.} 
    We pick $\varphi_h = e_h^{n+1} - \eta^k e_h^n$ in \eqref{eq_error_equation_weighted}. The discrete relative gaps \eqref{eq_dis_relative_gap} imply that $z_h^{n+1}+\eta^k(u_h^n-z_h^n)\in X_h$. Therefore, \eqref{eq_VI_L2} gives
    \begin{equation}
        (\xi_h^{n+1},e_h^{n+1}-\eta^k e_h^n) \geq 0.
    \end{equation}

    We follow the same argument in the proof of Lemma \ref{lemmma_L2_stability} to define $\calG_{\calR,e}^n \eqq\sum_{i,j=0}^{k-1}g_{ij}^k (\calR_{dis}e_h^{n-i},e_h^{n-j})$ and $E_e^n\eqq\calG_{\calR,e}^n+\frac{\eta^k\dt}{2}\norm{e_h^n}_{\calL_{dis}}^2$. 
    Then, we proceed as in \eqref{eq_G_stability_L2_heat} and
    \eqref{eq_error_equation_weighted} to obtain
    \begin{equation*}
        \frac{E_e^{n+1}-E_e^n}{\dt} +(1-\eta^k)\norm{e_h^{n+1}}_{\calL_{dis}}^2
         +\frac{\eta^k}{2}\norm{e_h^{n+1}-e_h^n}_{\calL_{dis}}^2\leq
        C\left(\epsilon_{h,\dt} +\sum_{j=1}^k\norm{e_h^{n+1-j}}\right)
          \norm{e_h^{n+1}-\eta^k e_h^n}_{\calL_{dis}}.
    \end{equation*}
    Since
    $e_h^{n+1}-\eta^k e_h^n
    =(1-\eta^k)e_h^{n+1}
      +\eta^k(e_h^{n+1}-e_h^n)$,
    Young's inequality implies that there is a constant $c_{\eta}>0$ such that
    \begin{equation}
        E_e^{n+1}-E_e^n +c_\eta\dt \norm{e_h^{n+1}}_{\calL_{dis}}^2 \leq C\dt\left( \epsilon_{h,\dt}^2 +\sum_{j=1}^k \norm{e_h^{n+1-j}}^2\right).
    \end{equation}
    Fixing $0<\gamma<c_\eta$, we define
    \begin{equation*}
        \hat E_e^n\eqq
        \begin{cases}
            \norm{e_h^n}^2, & 0\leq n<k-1,\\
            E_e^n+\gamma\dt\norm{e_h^n}_{\calL_{dis}}^2,
            & k-1\leq n\leq N.
        \end{cases}
    \end{equation*}
    The positive definiteness of $(g_{ij}^k)_{i,j=0}^{k-1}$ and the identity $\calL_{dis}=\frac{\alpha_k}{\dt}(I-\calR_{dis})$ imply
    \begin{equation*}
        \norm{e_h^n}^2
        =\norm{e_h^n}_{\calR_{dis}}^2
        +\frac{\dt}{\alpha_k}\norm{e_h^n}_{\calL_{dis}}^2
        \leq C\hat E_e^n
        \qquad\forall n=0,...,N.
    \end{equation*}
    Consequently, we obtain
    \begin{equation}\label{eq_error_energy_step}
        \hat E_e^{n+1}-\hat E_e^n
        +(c_\eta-\gamma)\dt\norm{e_h^{n+1}}_{\calL_{dis}}^2
        \leq C\dt\left(\epsilon_{h,\dt}^2
        +\sum_{j=1}^k\hat E_e^{n+1-j}\right).
    \end{equation}
    The assumption on the starting values \eqref{eq_error_starting_values}, Lemma \ref{lemma_opt_candidate} and the triangle inequality imply
    \begin{equation*}
        \sum_{j=0}^{k-1}\hat E_e^j
        \leq C\epsilon_{h,\dt}^2.
    \end{equation*}
    Summing \eqref{eq_error_energy_step} over the time steps and applying the discrete Gronwall inequality, we obtain
    \begin{equation}\label{eq_error_reference_bound}
        \max_{n\in\calN_k}\hat E_e^{n+1}
        +\dt\sum_{n\in\calN_k}
        \norm{e_h^{n+1}}_{\calL_{dis}}^2
        \leq C_T\epsilon_{h,\dt}^2.
    \end{equation}

    \paragraph*{Step 3: error with respect to the exact solution.}
    We recall that \eqref{eq_extended_weighted_norms} implies
    \begin{align*}
        \norm{u^n-u_h^n}_{\calR_{dis}}^2 & \leq \norm{(I-P_h)u^n}^2
          +2 \norm{P_h u^n - z_h^n }_{\calR_{dis}}^2
          +2 \norm{ z_h^n - u_h^n }_{\calR_{dis}}^2,\\
          \norm{u^n-u_h^n}_{\calL_{dis}}^2 & \leq 2 \norm{P_h u^n -z_h^n}_{\calL_{dis}}^2 + 2 \norm{ z_h^n -u_h^n}_{\calL_{dis}}^2.
    \end{align*}
    It remains to bound $\norm{P_hu^n-z_h^n}_{\calR_{dis}}$ and $\norm{P_hu^n-z_h^n}_{\calL_{dis}}$. We recall the definition of $z_h^n$ from Lemma \ref{lemma_opt_candidate} to find $P_hu^n-z_h^n=\theta(P_hu^n-m)$ with $\theta\leq Ch^p$. This with \eqref{eq_seminorm_equiv_parabolic_scaling} and \eqref{eq_contraction_R_dis} implies
    \begin{equation*}
        \norm{P_hu^n-z_h^n}_{\calR_{dis}} +\norm{P_hu^n-z_h^n}_{\calL_{dis}} \leq Ch^p,
    \end{equation*}
    which completes the proof for weighted norms.

    For the estimate on $\max_{n\in\calN_k} \norm{u(t^{n+1})-u_h^{n+1}}^2$, we recall that \eqref{eq_rescaling_operator} implies $\norm{e_h^{n+1}}^2\leq C\hat{E}_e^{n+1}$.
    Therefore, the triangle inequality, Lemma \ref{lemma_opt_candidate} and \eqref{eq_error_reference_bound} lead to
    \begin{equation*}
        \norm{u(t^{n+1})-u_h^{n+1}}^2
        \leq 2\norm{u(t^{n+1})-z_h^{n+1}}^2+2\norm{e_h^{n+1}}^2
        \leq C_T(h^{2p}+\dt^{2k}),
    \end{equation*}
    which completes the proof.

\end{proof}

We close this section by a remark concerning the convergence without Assumption \ref{assumption_relative_gap}.

\begin{remark}[Convergence without relative gaps]\label{rmk_convergence_without_relative_gap}
    We notice that Assumption \ref{assumption_relative_gap} can be dropped at the price of a possibly reduced temporal convergence rate. More precisely,
    under the remaining assumptions of Theorem \ref{thm_error_estimate},
    for sufficiently small $h$ and $\dt$, we can prove that
    \begin{equation*}
         \max_{n\in\calN_k}
        \norm{u(t^{n+1})-u_h^{n+1}}^2 + 
        \max_{n\in\calN_k}
        \norm{u(t^{n+1})-u_h^{n+1}}_{\calR_{dis}}^2
        +\sum_{n\in\calN_k}\dt
        \norm{u(t^{n+1})-u_h^{n+1}}_{\calL_{dis}}^2\leq C_T\bigl(h^{2p}+\dt^{\min\{4,2k\}}\bigr).
    \end{equation*}
    
    Since the relative gaps \eqref{eq_relative_gap} hold true for $k=1,2$, we only consider the case $k\geq 3$ here, with an additional assumption that
    $M\eqq\norm{\partial_{tt}u}_{L^\infty(\Dom\times(0,T))}<\infty$. The key idea is to relax the exact solution by
    \begin{equation*}
        u^\epsilon \eqq (1-\epsilon) u + \epsilon m,
    \end{equation*}
    with $\epsilon\in(0,1)$ to be determined later.
    Recalling that $\rho\eqq\min\{m-a,b-m\}>0$, we have
    \begin{equation*}
        \overline{u^\epsilon}=m,\qquad a+\epsilon\rho\leq u^\epsilon\leq b-\epsilon\rho.
    \end{equation*}
    We further introduce its $L^2$-projection $z_h^n\eqq P_hu^\epsilon(t^n)$.
    It remains to choose $\epsilon$ sufficiently small to retain the expected approximation properties of $z_h^n$, yet sufficiently large to ensure the discrete relative gaps \eqref{eq_dis_relative_gap}.
    
    To this end, we define auxiliary time $s_n\eqq t^n+\dt/(1-\eta^k)$ and notice that $t^{n+1}=\eta^k t^n+(1-\eta^k)s_n$.
    For either $w=u^\epsilon-a$ or $w=b-u^\epsilon$, we have $w\geq\epsilon\rho$ and $\norm{\partial_{tt}w}_{L^\infty(\Dom\times(0,T))}\leq M$.
    Therefore, whenever $s_n\leq T$, the Taylor expansion of $w$ at $t^{n+1}=\eta^k t^n+(1-\eta^k)s_n$ implies
    \begin{align*}
        w^{n+1}-\eta^k w^n \geq (1-\eta^k)w(s_n)-\frac{\eta^k M}{2(1-\eta^k)}\dt^2 \geq (1-\eta^k)\epsilon\rho-\frac{\eta^k M}{2(1-\eta^k)}\dt^2.
    \end{align*}
    On the other hand, recalling the definition of $C_3$ in the proof of Lemma \ref{lemma_opt_candidate}, we have
    \begin{equation*}
        \max_{i\in\calV}|(I-P_h)u^\epsilon(\xcoord_i,t)|\leq (1-\epsilon)C_3h^p\leq C_3h^p.
    \end{equation*}
    Consequently, choosing
    \begin{equation*}
        \epsilon\eqq\frac{(1+\eta^k)C_3h^p}{(1-\eta^k)\rho}+\frac{\eta^k M\dt^2}{2(1-\eta^k)^2\rho},
    \end{equation*}
    for sufficiently small $h$ and $\dt$, we have $\epsilon\in(0,1)$, $z_h^n\in X_h$ for all $n=0,...,N$, and the discrete relative gaps \eqref{eq_dis_relative_gap} for all $n\in\calN_k$ such that $s_n\leq T$.

    Since $\epsilon=O(h^p+\dt^2)$ is independent of time, we have
    \begin{equation*}
        \norm{u^n-z_h^n}+\norm{u^n-z_h^n}_{L^\infty(\Dom)}+\dgnorm{u^n-z_h^n}_*\leq C(h^p+\dt^2),
    \end{equation*}
    and $D_{\dt}^k (P_h u^{n+1}-z_h^{n+1}) = \epsilon P_h D_{\dt}^k u^{n+1}$. Therefore, we follow the proof of Theorem \ref{thm_error_estimate} to obtain \eqref{eq_error_residual_bound} for all $n\in\calN_k$ and
    \eqref{eq_error_reference_bound} restricted to the time steps with $s_n\leq T$, with
    $\epsilon_{h,\dt}$ replaced by
    $\delta_{h,\dt}\eqq h^p+\dt^{\min\{2,k\}}$.

    It remains to control the error for the case $s_n>T$. There are at most $\lceil\eta^k/(1-\eta^k)\rceil$ time steps
    with $s_n>T$. For these steps, we test
    \eqref{eq_error_equation_weighted} directly with $e_h^{n+1}$.
    Since $z_h^{n+1}\in X_h$, \eqref{eq_VI_L2} yields
    $(\xi_h^{n+1},e_h^{n+1})\geq0$.
    Using \eqref{eq_rescaling_operator}, \eqref{eq_error_residual_bound}
    and Young's inequality, we obtain
    \begin{equation*}
        \norm{e_h^{n+1}}^2
        +\dt\norm{e_h^{n+1}}_{\calL_{dis}}^2
        \leq C\left(
        \sum_{j=1}^k\norm{e_h^{n+1-j}}^2
        +\dt\,\delta_{h,\dt}^2\right).
    \end{equation*}
    Since the number of these time steps is bounded independently of $h$ and $\dt$, a finite induction yields the expected error estimate.
\end{remark}

\section{Numerical experiments}\label{sec:num_test}
In this section, we evaluate the performance of the proposed scheme \eqref{eq_scheme_prediction}-\eqref{eq_scheme_correction}. This section is organized as follows: in the first part, we numerically check the norm equivalence \eqref{eq_seminorm_equiv_parabolic_scaling} without the parabolic scaling $\dt=O(h^2)$ on commonly encountered solutions with limited regularity; in the second part, two smooth manufactured solutions are produced to check the accuracy of the proposed scheme; the nonlocal Allen--Cahn equation \cite{Rubinstein_Sternberg_1992} with polynomial and logarithmic free energies and random initial data on a rectangular domain is simulated in the third part; next, the same equation with random initial data is simulated in a complex domain; in the last part, we add a nonlinear and a nonconvex transport flux in the nonlocal Allen--Cahn equation to demonstrate the influence of the transport term.

Several numerical conventions and remarks are list as follows:

\paragraph*{Discrete energy.} The energy considered in this section is defined as $\calE_h (v_h) = \frac{\epsilon^2}{2}a_h(v_h,v_h) + \int_\Dom G_h(v_h)$ with $\epsilon>0$ to be specified below, as a more physically meaningful energy than the one considered in Lemma \ref{lemmma_H1_stability}. Moreover, energy curves in all numerical tests are plotted starting from $t^k$ instead of $t^0$, since starting values are not produced with the proposed BDF scheme.

\paragraph*{Diffusion, transport and reaction terms.} We consider the diffusion term $\calL v = -\epsilon^2 \Delta v$ with $\epsilon=5\times 10^{-2}$ by default. We use a rescaled version of the KPP flux \cite{Kurganov_Petrova_Popov_2007} with the two components interchanged, namely $\bbf(v)=\delta\pi^{-1}(\cos(\pi v),\sin(\pi v))$, with $\delta=1$ by default. 
The homogeneous boundary conditions are used without specification.
We consider two reaction terms.
The first, $g(v)=v(v^2-1)$, is the derivative of the quartic double-well potential $(v^2-1)^2/4$.
The second is the derivative of the symmetric logarithmic free energy from Flory--Huggins theory \cite{Flory_1942,Huggins_1942}, written in our normalization as $g(v)=\frac12(\log(1+v)-\log(1-v))-\chi v$, with $\chi>0$.
In this work, we consider $\chi=2,3,4$, which correspond to the stable equilibria around $\pm 0.9575$, $\pm 0.9949$ and $\pm 0.9993$, respectively. In addition, the values of $g'(v)$ at these stable equilibria are around $10.02$, $95.32$ and $737.73$, respectively, suggesting that the explicit treatment of the reaction term becomes increasingly restrictive as $\chi$ increases.

\paragraph*{Bound-preservation and mass-conservation in the correction step.} In Algorithm \ref{alg_BPMC}, $k_{\max} = 120$ is set (but practically never attained). We use physically admissible bounds $a=-1$ and $b=1$ in all tests unless otherwise specified. For the Flory--Huggins free energy, the exact solution is expected to remain strictly between $-1$ and $1$, although its distance to these bounds is generally unknown a priori. 
Therefore, in order to avoid evaluating the logarithmic terms at the singular points, we prescribe slightly stricter bounds $\Tilde{a}=-1+10^{-10}$ and $\Tilde{b}=1-10^{-10}$ in the correction step. 
Owing to the accumulation of the rounding error, the mass is preserved up to $O(10^{-13})$ in the worst case of our simulations. Bound-violation happens in all numerical tests presented in this section, and the bounds are restored by the correction step, hence we systematically decide to not display them, for the sake of brevity.

\paragraph{Applications.} The model problem \eqref{eq_model_pb} combines several features arising in phase-field descriptions of confined mixtures. \cite{Moerman_Hohenberg_VandenEijnden_Brujic_2018} used a mass-conserving nonlocal Allen--Cahn equation of the type studied in \cite{Rubinstein_Sternberg_1992} to describe the formation of layered emulsions in microfluidic droplets. The logarithmic Flory--Huggins potential retains the entropy-of-mixing terms of the thermodynamic free energy, and the polynomial free energy is considered as its approximation; their comparisons have shown differences in phase-separation dynamics and predicted interfacial properties \cite{Kim_Lee_2022,Inguva_Walker_Yew_Zhu_Haslam_Matar_2021}. A conservative transport flux allows one to study the effect of motion on phase evolution, as motivated by advective phase-field simulations in porous media, including application in micro-CT \cite{Frank_Liu_Alpak_Riviere_2018}. Complex boundaries and pore topology can strongly affect wetting, coarsening, and the resulting phase morphology \cite{Chakrabarti_1992,Shimizu_Tanaka_2017}.

\paragraph*{Scheme implementation.} The proposed scheme is implemented using the \texttt{deal.II} library \cite{deallii_2025}, hence the matrix assembly, preconditioned conjugate gradient solver for the prediction step with the relative tolerance $10^{-13}$, the PDAS solver for the correction scheme and the error measurement are made with \texttt{deal.II}'s default multi-thread setting, on a personal computer with CPU Intel(R) Core(TM) i7-14700, and all numerical tests are conducted with $24$ threads, with CPU usage around $85\%$ in all simulations. We use $C_{\sigma}=10$ as the penalty constant in the diffusion term. Quasi-uniform and graded simplicial meshes used in all tests are generated by Gmsh \cite{Geuzaine_Remacle_2009}.

\subsection{Numerical comparison of weighted and standard norms}
Although it is stated in \eqref{eq_seminorm_equiv_parabolic_scaling} that the norm equivalence between standard Sobolev (semi)norms and weighted norms holds theoretically if we have $\dt=O(h^2)$, it is also explained in Remark \ref{rmk_norm_equivalence} that such theoretical result may overestimate the effect of some eigenpairs. Therefore, we select several commonly observed solutions in parabolic problems to check the behavior of discrete (semi)norm equivalence.

We consider five functions in the domain $(-1,1)$, constructed as follows:
\begin{enumerate}
    \item Mollified shock: we consider a shock $v_{shock}(x)=\begin{cases}
        1 &\text{ if } x>0\\
        -1 &\text{ otherwise}
    \end{cases}$, which is mollified by $v_1=\rho_{0.05}\ast v_{shock}$, with $\rho_{0.05}(x) = \frac{1}{\sqrt{2\pi}0.05}\exp( -\frac{x^2}{2(0.05)^2})$. This is a representation of a sharp interface frequently occurred in phase-field simulation.
    \item Mollified shock with noise: this function $v_2$ is given by $v_1$ plus random perturbation of amplitude $0.3\max\{0, 1-\frac{|x|}{0.2} \}$. This function represents the case that transport is dominant and the diffusion is not well-resolved by the spatial discretization.
    \item High-frequency cosine: we define $v_3(x)=\cos(8\pi x)$ to represent the under-resolved smooth or oscillatory solutions.
    \item Barenblatt fronts. To test profiles of limited regularity, we use rescaled and translated versions of the self-similar solution of the porous medium equation \cite{Barenblatt_1952}, given by
    \begin{equation*}
        v_m^B(x)=10^{-\frac{2}{m-1}}t_0^{-\frac{1}{m+1}}\max \left\{ 0, 1-\left(10\sqrt{\frac{m-1}{2m(m+1)}} \frac{x}{t_0^{1/(m+1)}}-1\right)^2\right\}^{\frac{1}{m-1}},
    \end{equation*}
    with $t_0=0.01$. Here, we consider $v_4=v_2^B$ and $v_5=v_4^B$, which are in $H^{3/2-s}(-1,1)$ and $H^{5/6-s}(-1,1)$ with arbitrarily small $s>0$, respectively.
\end{enumerate}

\begin{figure}
    \centering
    \includegraphics[width=0.45\linewidth]{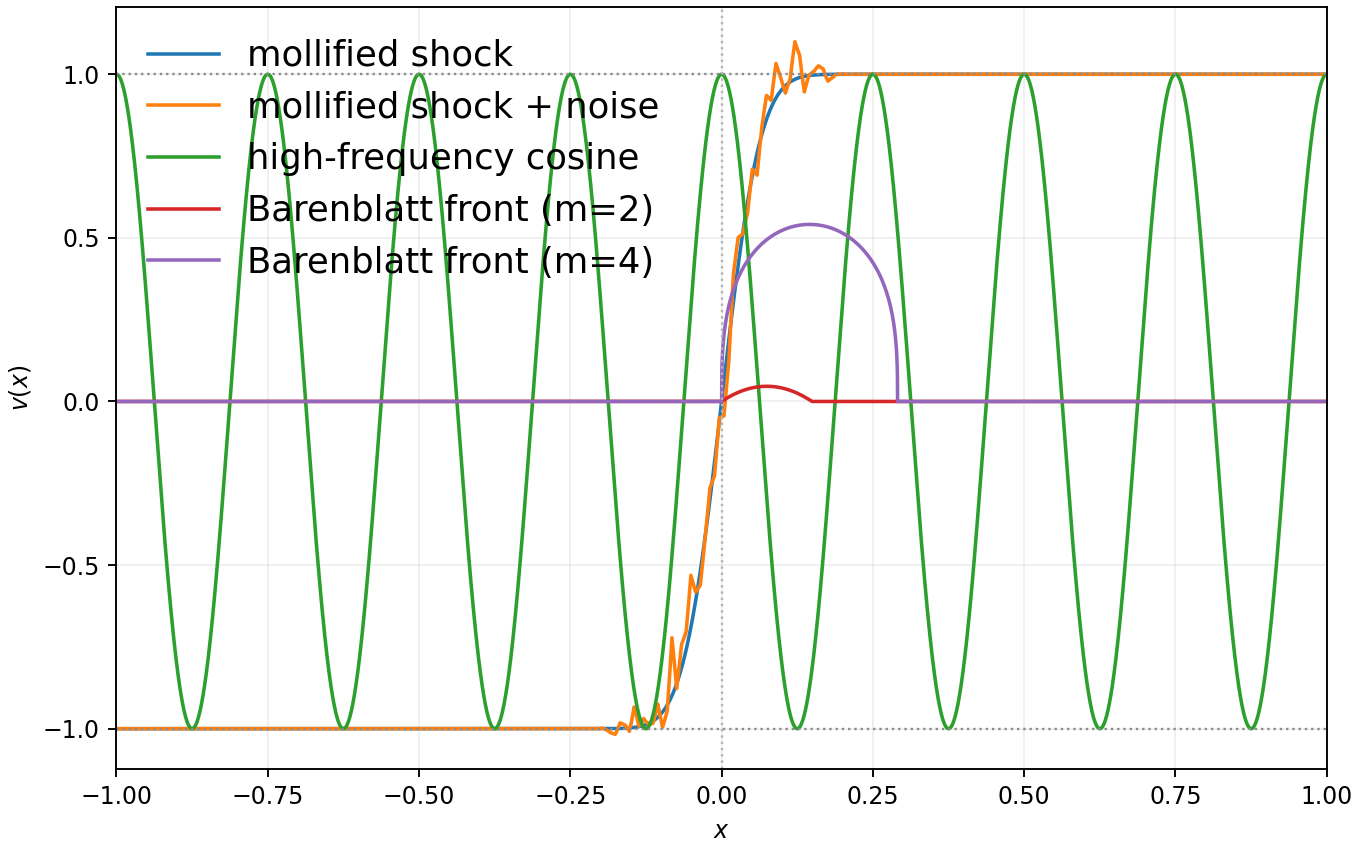}
    \includegraphics[width=0.45\linewidth]{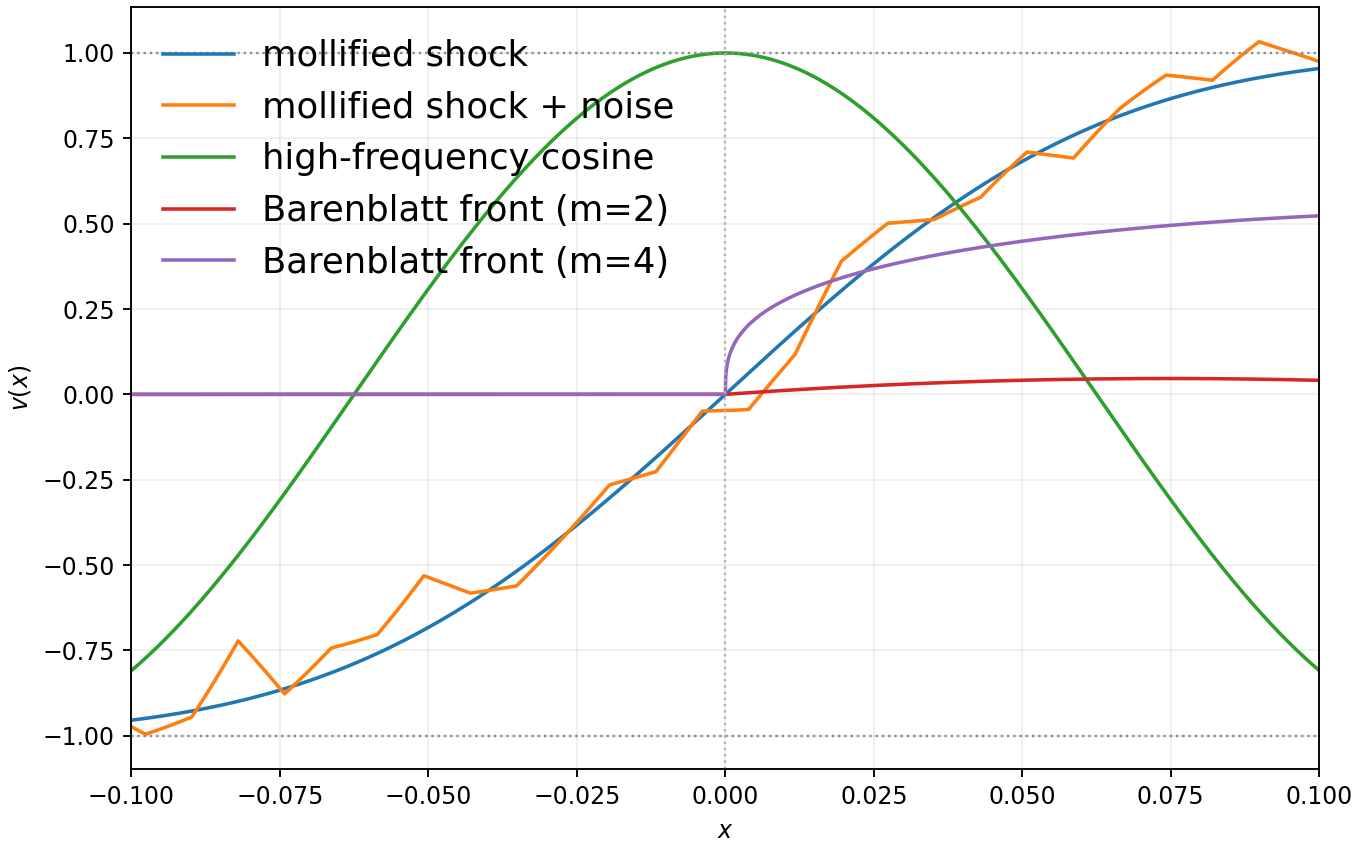}
    
    \includegraphics[width=0.45\linewidth]{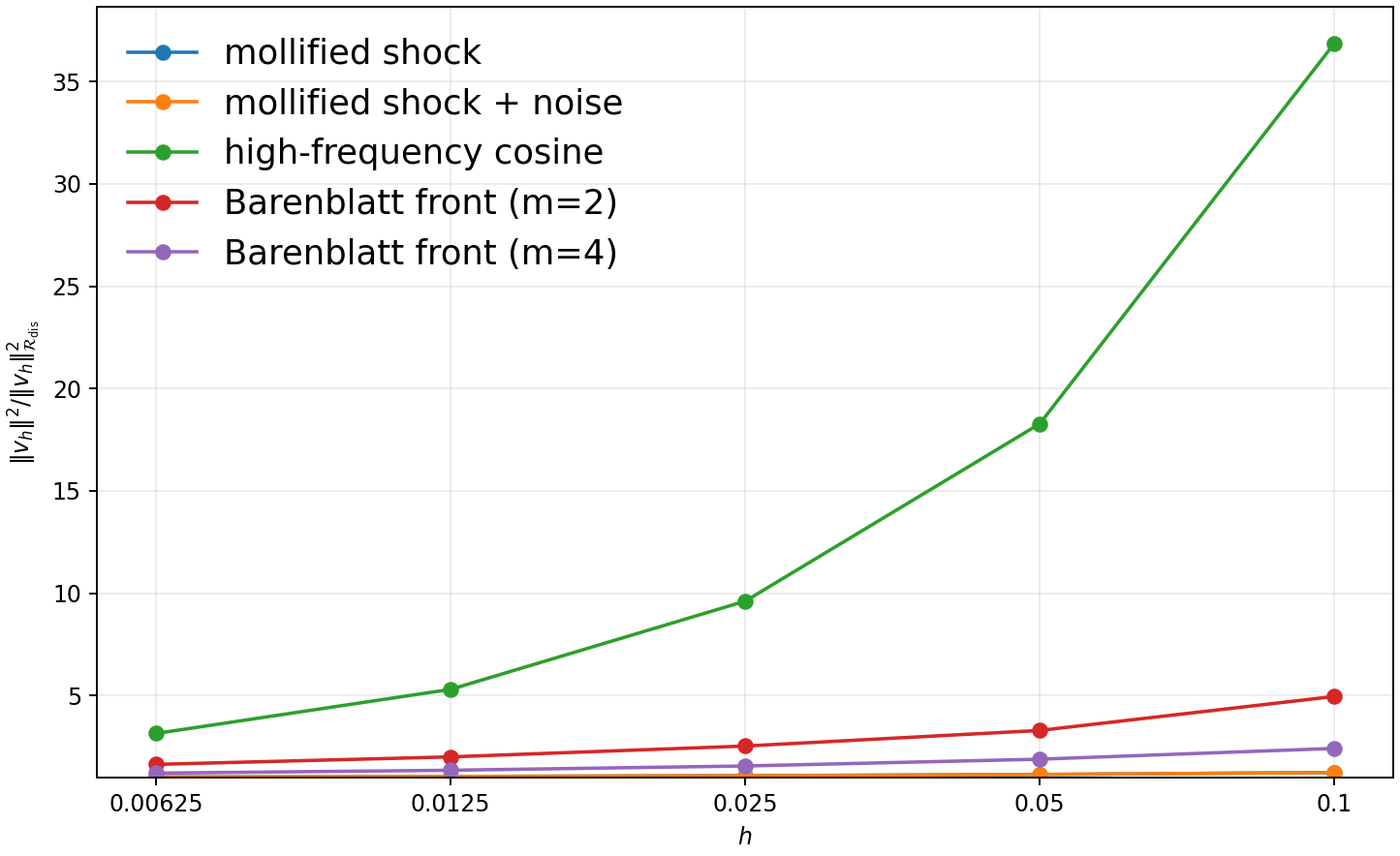}
    \includegraphics[width=0.45\linewidth]{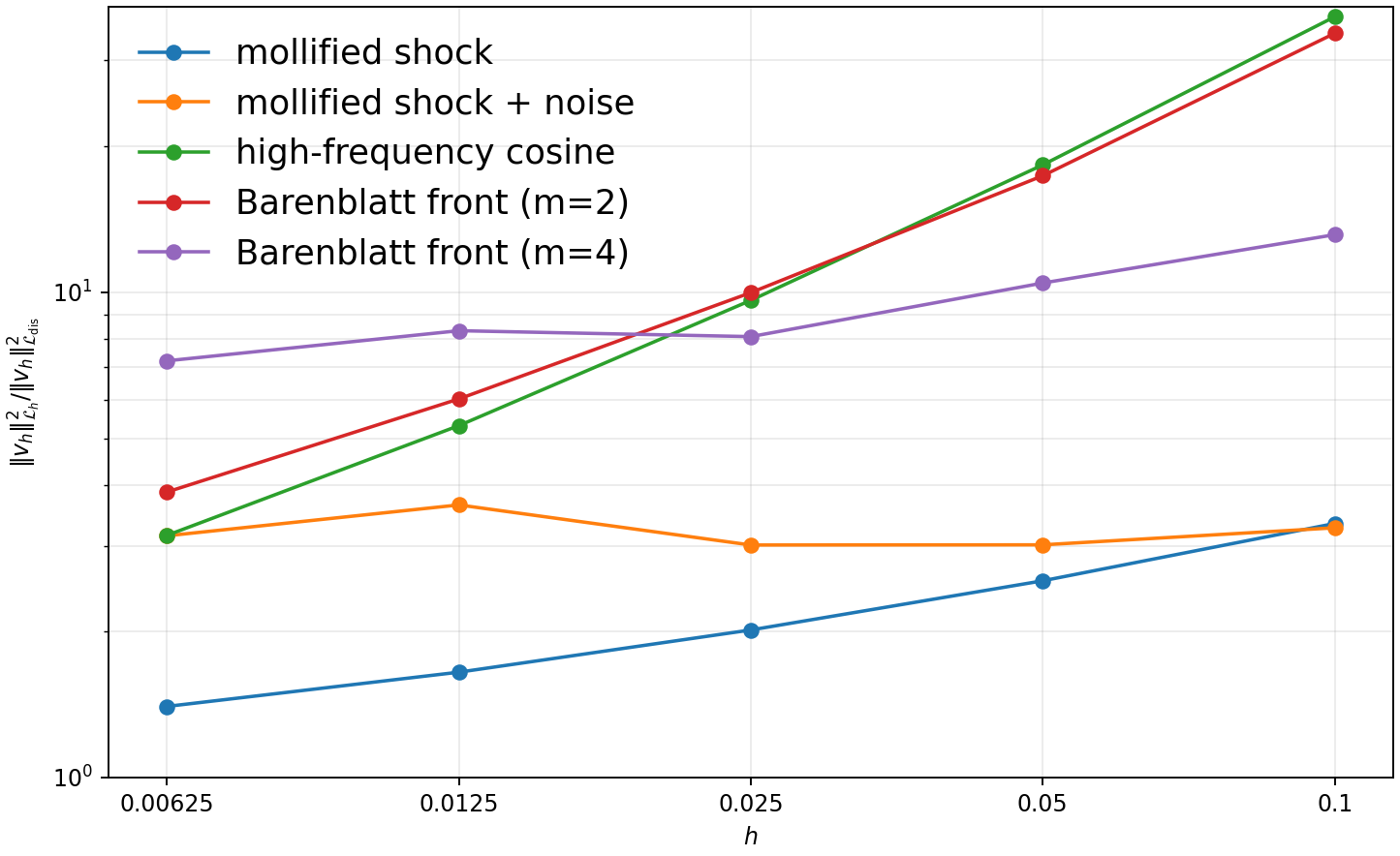}

    \includegraphics[width=0.45\linewidth]{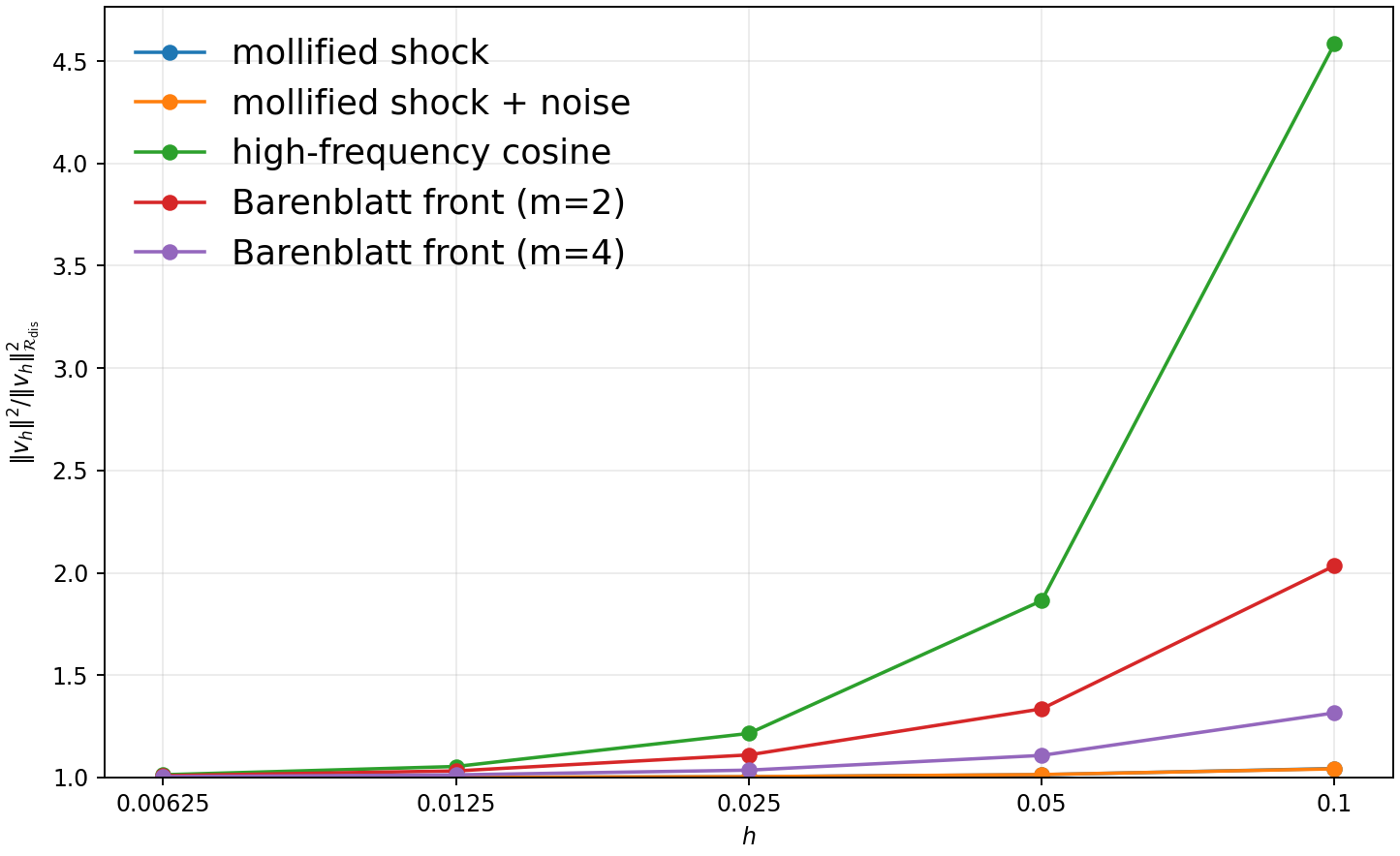}
    \includegraphics[width=0.45\linewidth]{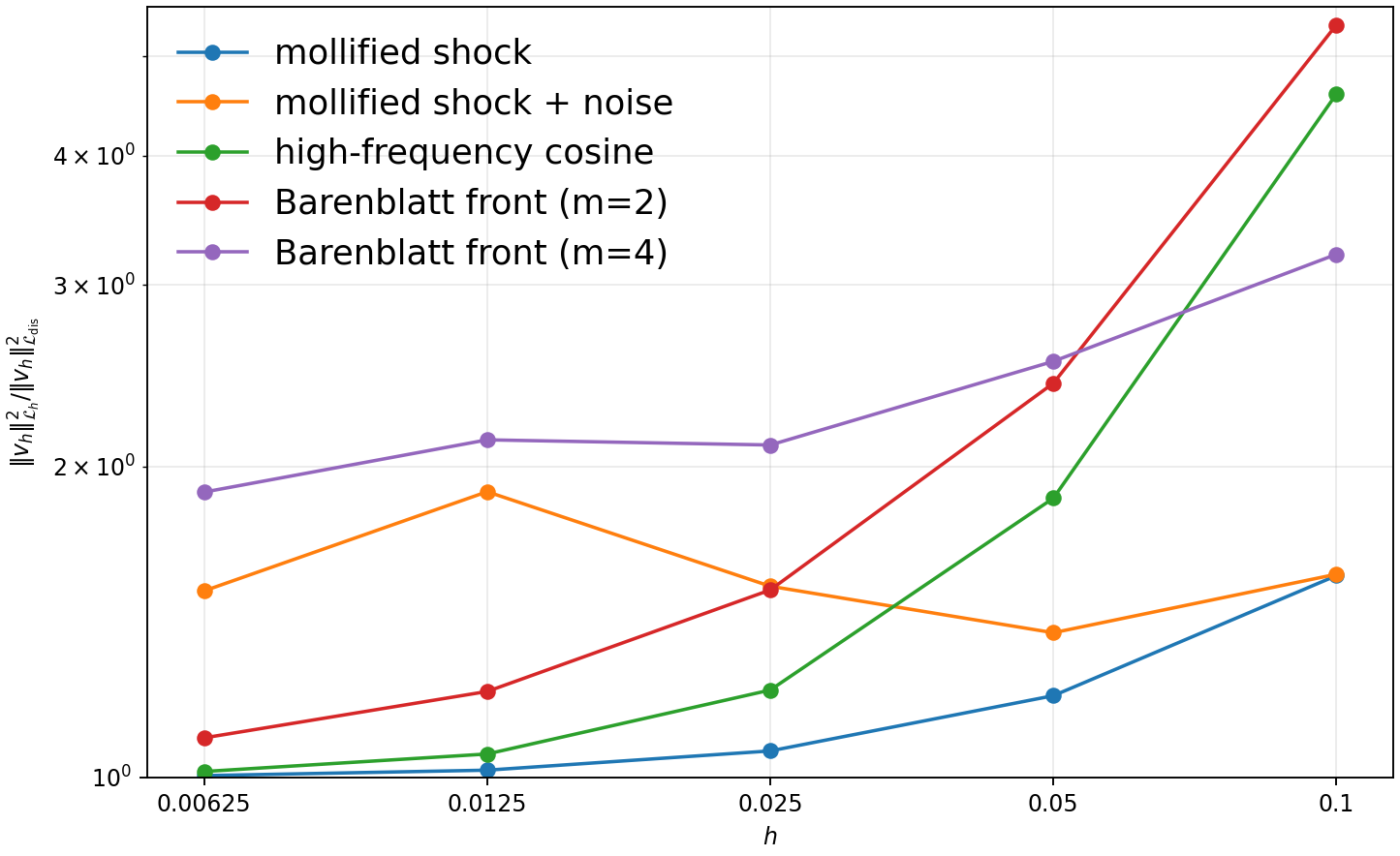}
    \caption{Numerical investigation of weighted and standard norms with $k=p+1=3$: top left: functions in $(-1,1)$; top right: functions in $(-10^{-1},10^{-1})$; middle left: ratio between standard and weighted $L^2$-norms with $\dt=h$; middle right: ratio between standard and weighted dG-seminorms with $\dt=h$; bottom left: ratio between standard and weighted $L^2$-norms with $\dt=h^2$; bottom right: ratio between standard and weighted dG-seminorms with $\dt=h^2$.}
    \label{fig:norm_equivalence}
\end{figure}

With above $v_i$, $i=1,...,5$, we define their discrete counterparts $v_h$ in $V_h^p$, by taking nodal interpolation. In Figure \ref{fig:norm_equivalence}, these representative functions are illustrated, and the quantities $\norm{v_h}^2/\norm{v_h}_{\calR_{dis}}^2$ and $\norm{v_h}_{\calL_h}^2/\norm{v_h}_{\calL_{dis}}^2$ are demonstrated, for various $h$, $h_F\eqq h$, and $k=p+1=3$. Other $p\in\{1,...,4\}$ and $k\in\{1,...,5\}$ are also tested, and similar behavior is observed, hence we omit for simplicity.

From Figure~\ref{fig:norm_equivalence}, we observe that: 1. for the representative functions considered here, the ratios between the standard and weighted (semi)norms remain moderate for both $\dt=h$ and $\dt=h^2$ over the tested range of mesh sizes;
2. the factor $1+\dt/h^2$ appears to overestimate the difference between these (semi)norms for several commonly encountered exact solutions; 3. smaller time steps lead to smaller ratios between standard and weighted (semi)norms.

\subsection{Accuracy test}
In this part, we consider the domain $(0,2 \pi)^2$, two smooth solutions 
\begin{equation}
    u_{move}(x,y,t)=\cos (2x+2y-\pi t),\qquad u_{fix}(x,y,t) = \cos(\frac{x}{2}) +\frac{1}{4} \sin( t )\sin^2(\frac{x}{2})  \Big( \cos(\frac{y}{2}) + \frac{1}{2}\cos(y) \Big),
\end{equation}
the polynomial reaction term is used, the boundary condition and source term are determined by the exact solutions, $\epsilon=\delta=1$, and the final time is $T=0.5$. Both solutions attain $-1$ and $1$ at any $t\geq 0$, while the first one has moving contact sets hence it violates the relative gaps \eqref{eq_relative_gap} with any $\eta^k>0$, and the second one has stationary contact sets and satisfies these gaps.

\begin{figure}[htbp]
    \centering
    \includegraphics[width=0.3\linewidth]{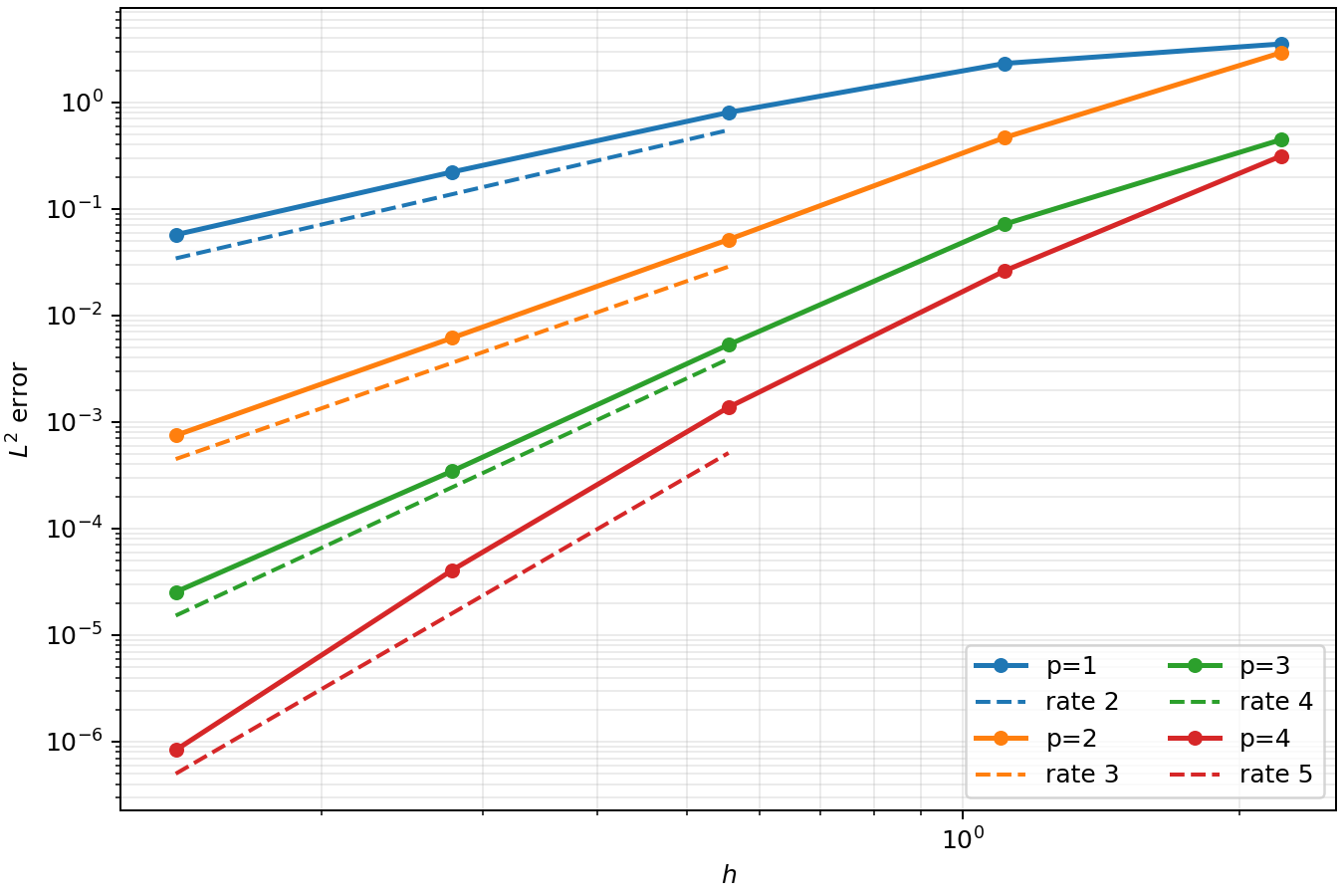}
    \includegraphics[width=0.3\linewidth]{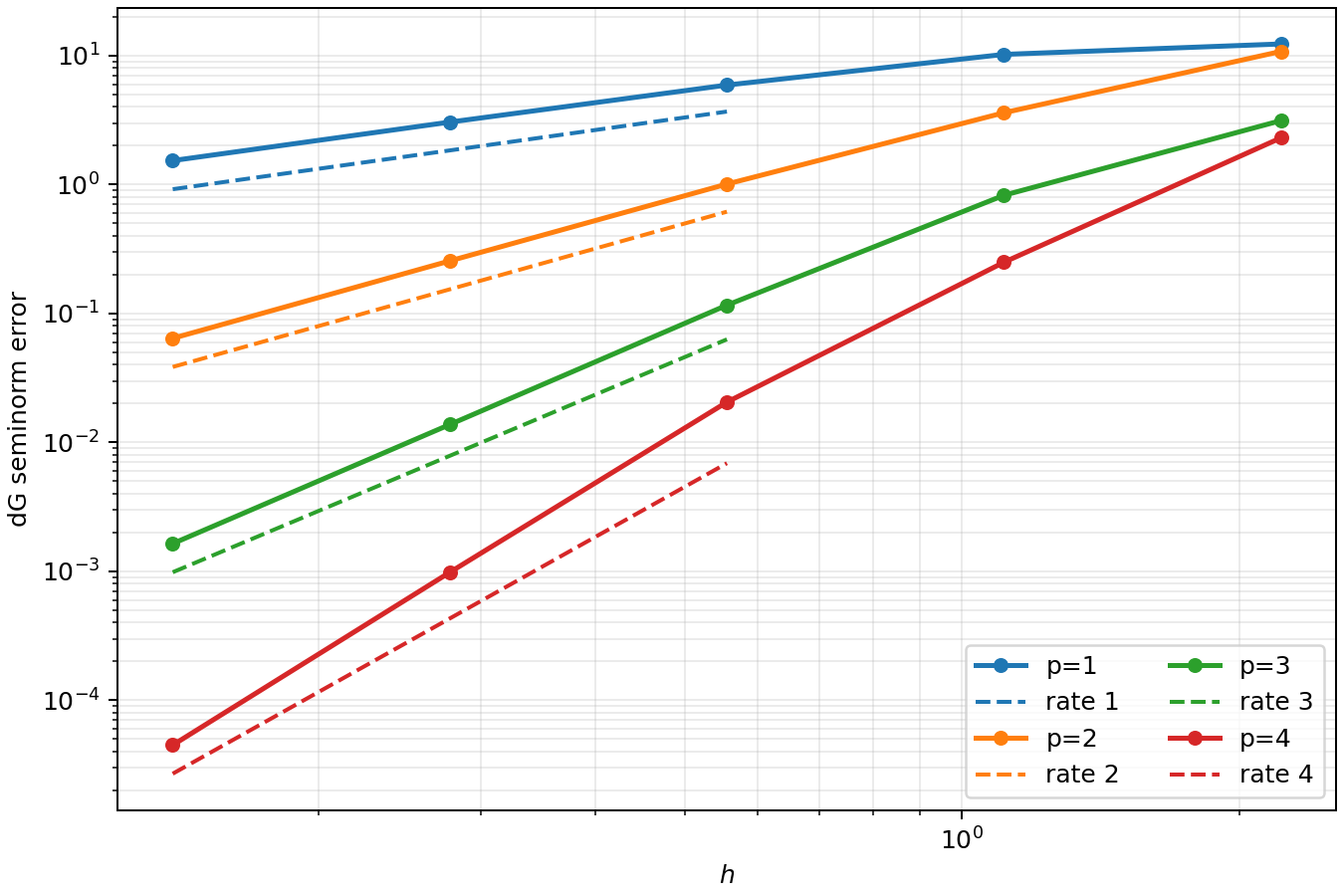}
    \includegraphics[width=0.3\linewidth,height=3.3cm]{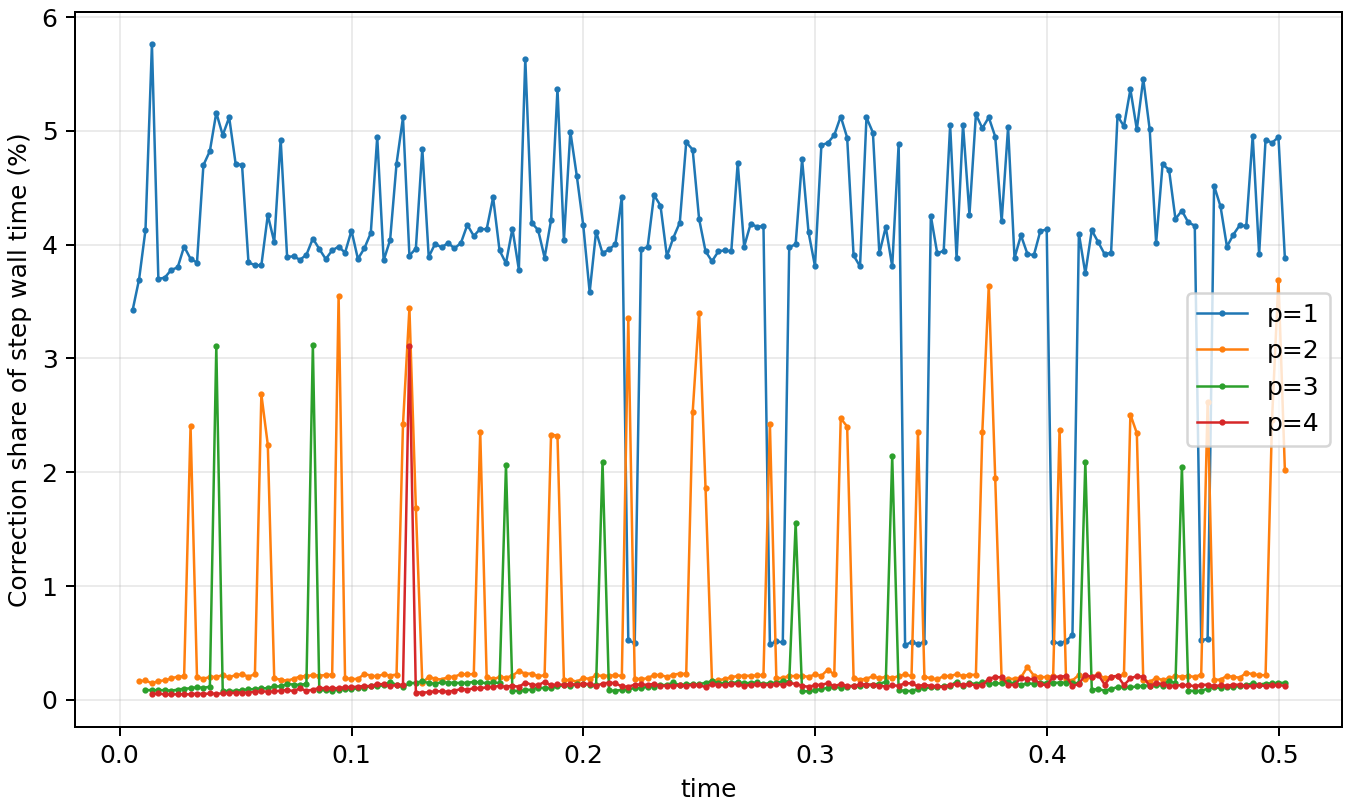}

    \includegraphics[width=0.3\linewidth]{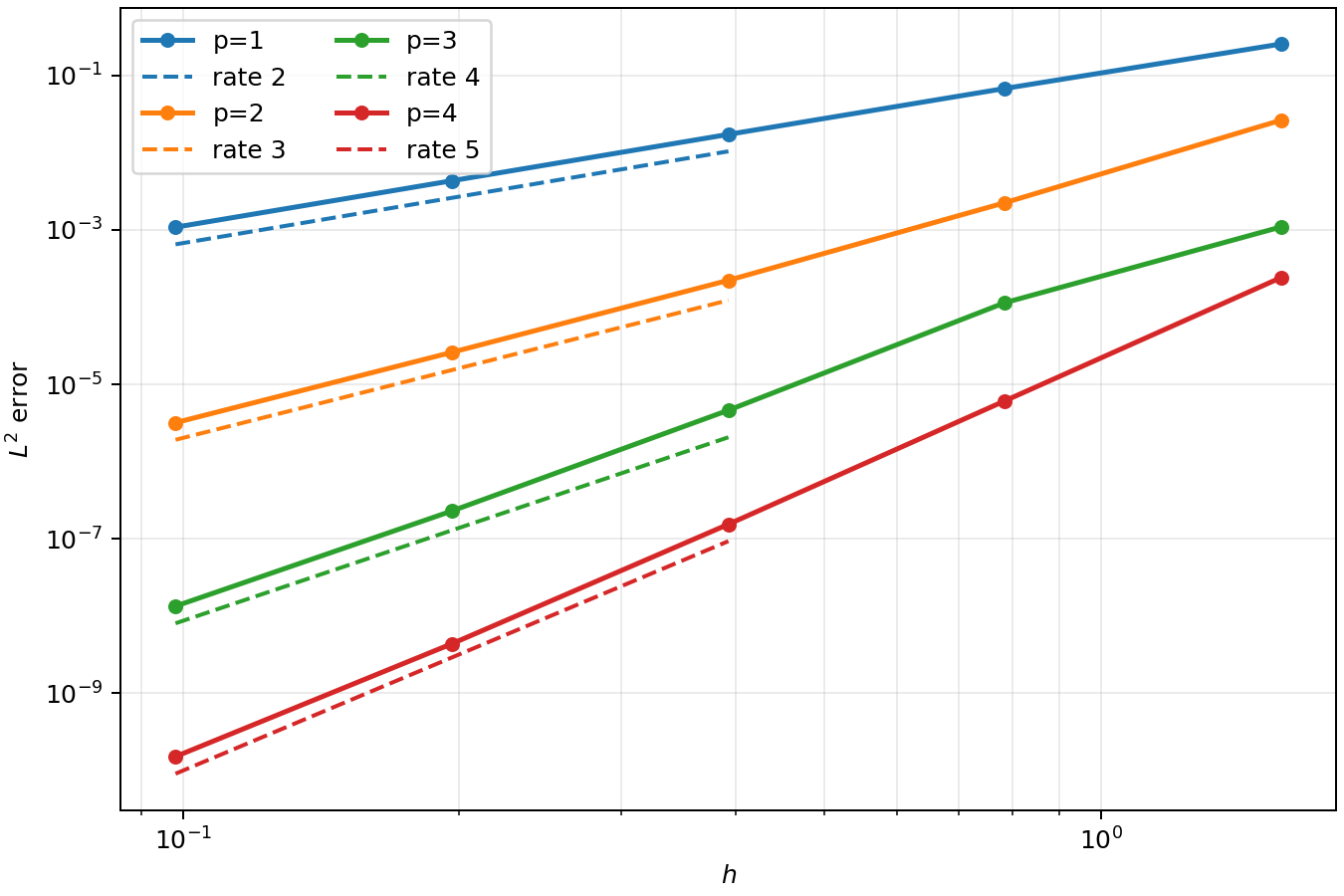}
    \includegraphics[width=0.3\linewidth]{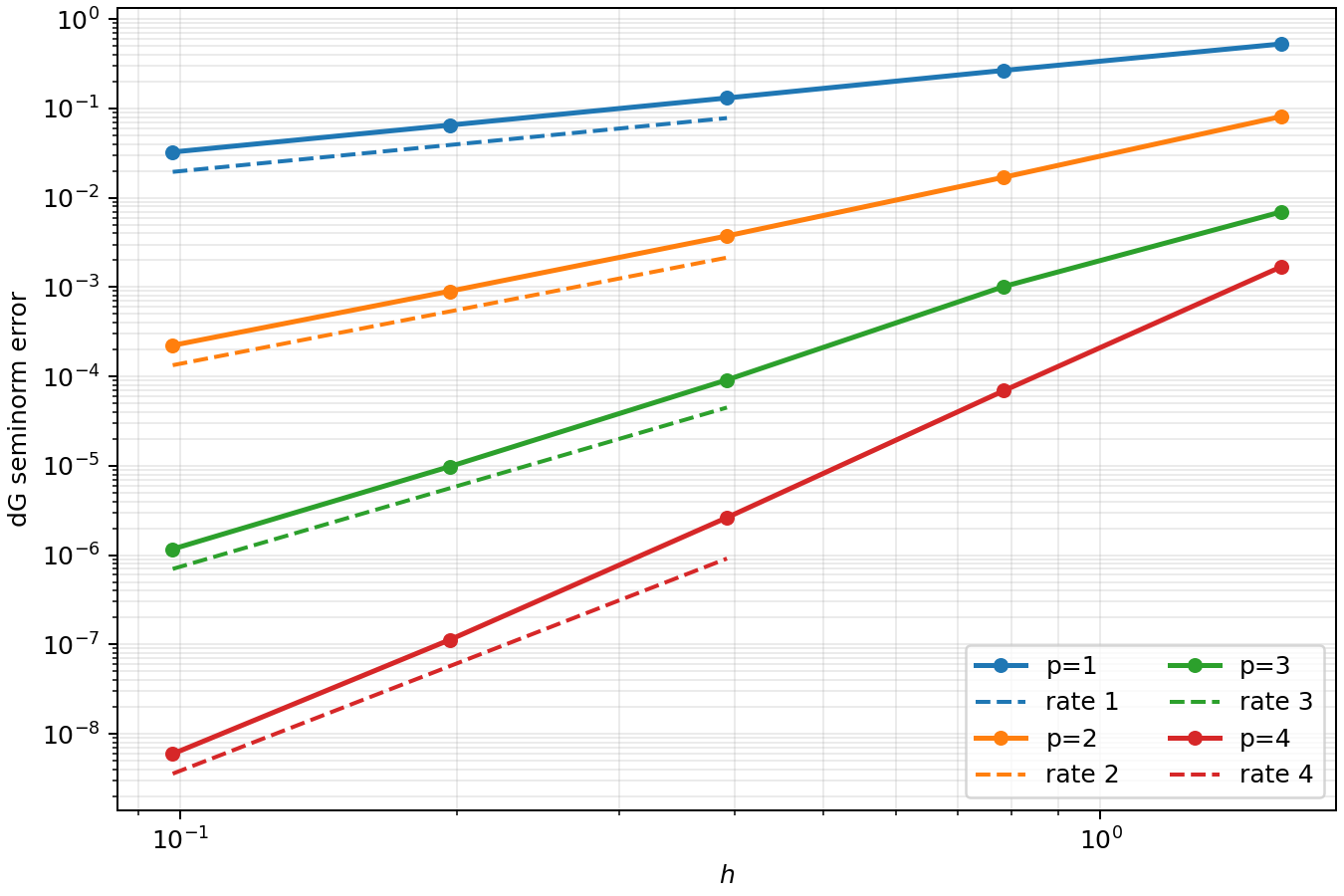}
    \includegraphics[width=0.3\linewidth,height=3.3cm]{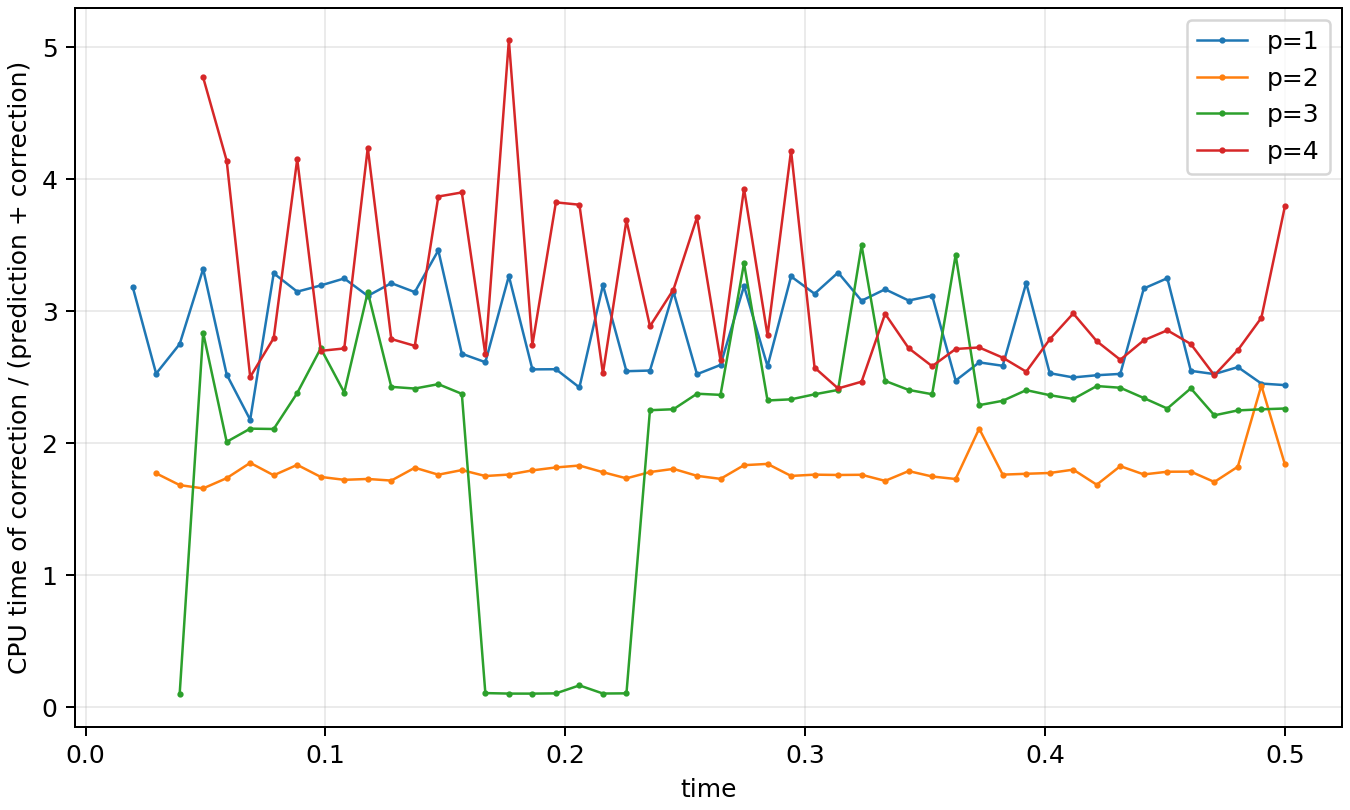}
    \caption{Convergence tests for smooth solutions, $k=p+1$.
    Top row: moving contact sets test for $u_{move}$ with $\dt=0.05h$.
    Bottom row: stationary contact sets test for $u_{fix}$ with $\dt=0.1h$.
    From left to right: $L^2$-error and dG-error at the final time, and the evolution of the relative computational cost of the correction step on the finest mesh.}
    \label{fig:accuracy}
\end{figure}

In Figure \ref{fig:accuracy}, we present the error in the $L^2$- and dG-(semi)norms at the first time node $t^n\geq T$, and the computational cost of the correction step.

We observe that the expected numerical optimal convergence rates are obtained for $k=p+1=2,...,5$ without the parabolic scaling $\dt=O(h^2)$; the computational cost of correction steps is uniformly less than $6\%$ of total computational time; the correction step is activated for all $p$ during the evolution; the correction cost is always positive, because even if the prediction step preserves the bounds, the correction step still has a bound-violation check which has $O(|\calV|)$ computational complexity. We also notice that the present accuracy test for $u_{move}$ goes beyond the theoretical results established in Theorem \ref{thm_error_estimate}, but the numerical scheme still converges with the optimal rates.

\subsection{Oil-water separation simulation}
Motivated by the confined emulsions studied by \cite{Moerman_Hohenberg_VandenEijnden_Brujic_2018}, we use \eqref{eq_model_pb} with $\bbf(v)=\boldsymbol{0}$ to simulate oil--water separation with both polynomial and logarithmic free energies. To simulate this phenomenon, we consider a square domain $(-1,1)^2$, the final time $T=10$, and the piecewise constant initial data generated as follows: we split the domain into $50^2$ small squares, and each square is randomly assigned $-0.9$ (close to water) or $0.9$ (close to oil).

\begin{figure}[htbp]
    \centering
    \begin{subfigure}{0.3\textwidth}
        \includegraphics[width=\linewidth]{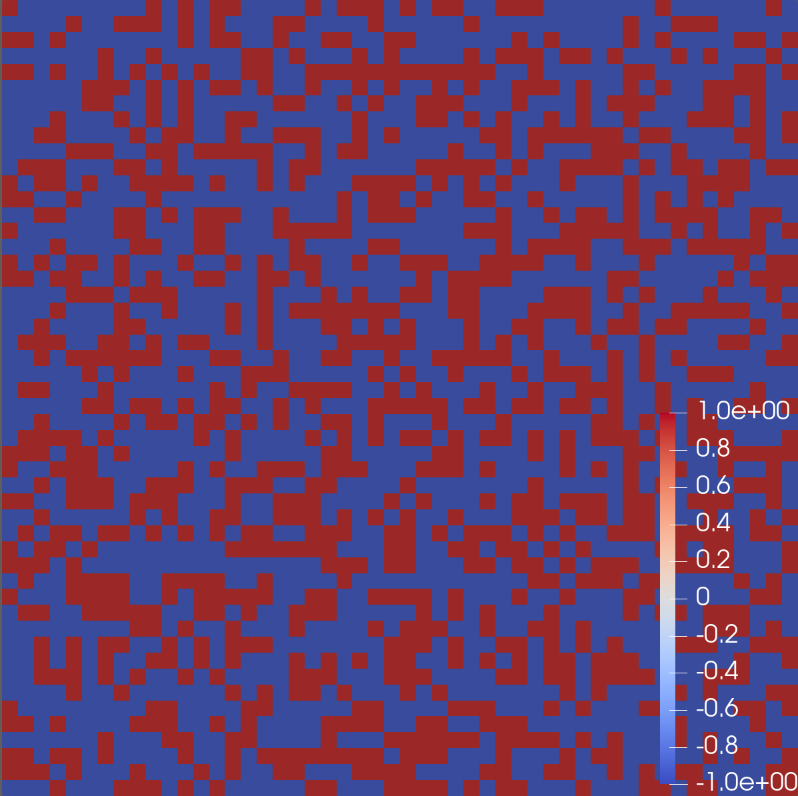}
        \caption{Initial condition.}
        \label{fig:random_IC_solution_a}
    \end{subfigure}
    \begin{subfigure}{0.3\textwidth}
        \includegraphics[width=\linewidth]{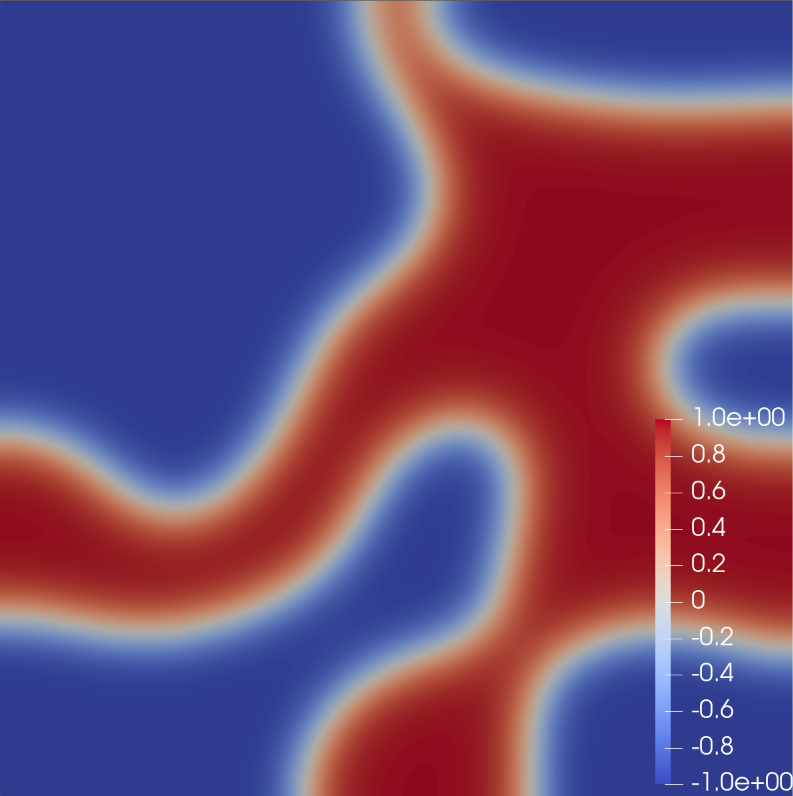}
        \caption{Poly. energy, $p=1$, $\dt=10^{-2}$.}
        \label{fig:random_IC_solution_b}
    \end{subfigure}
    \begin{subfigure}{0.3\textwidth}
        \includegraphics[width=\linewidth]{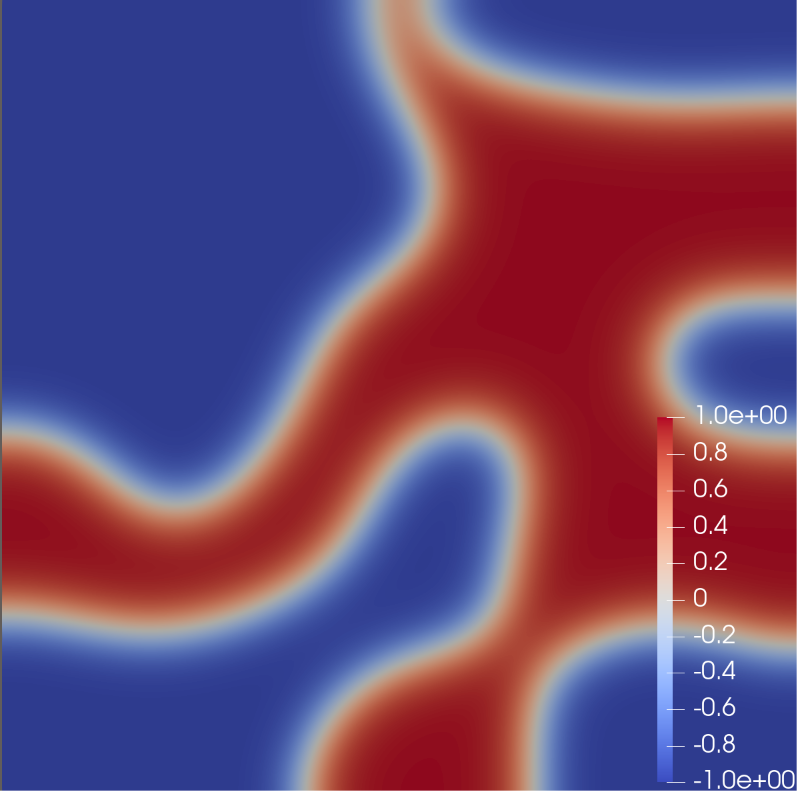}
        \caption{Poly. energy, $p=2$, $\dt=10^{-2}$.}
        \label{fig:random_IC_solution_c}
    \end{subfigure}

    \begin{subfigure}{0.3\textwidth}
        \includegraphics[width=\linewidth]{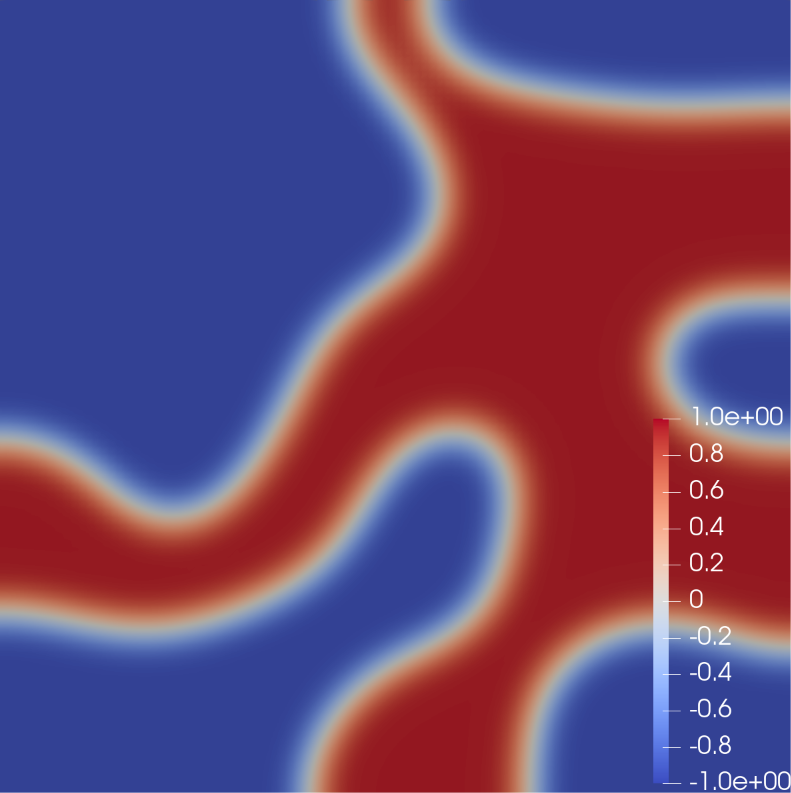}
        \caption{F--H energy, $\chi=2$, $p=1$, $\dt=10^{-2}$.}
        \label{fig:random_IC_solution_d}
    \end{subfigure}
    \begin{subfigure}{0.3\textwidth}
        \includegraphics[width=\linewidth]{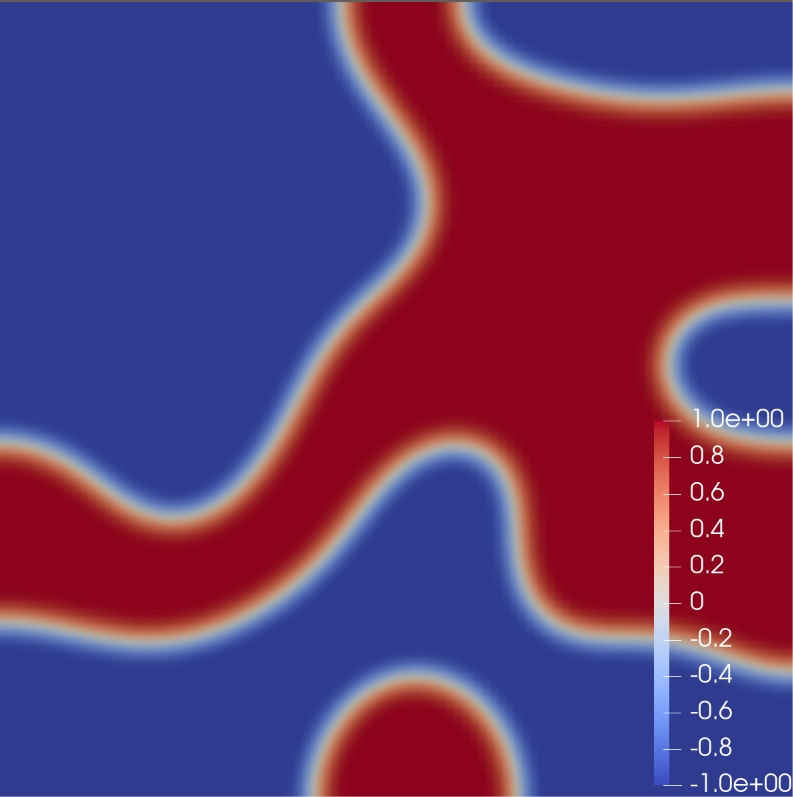}
        \caption{F--H energy, $\chi=3$, $p=1$, $\dt=10^{-2}$.}
        \label{fig:random_IC_solution_e}
    \end{subfigure}
    \begin{subfigure}{0.3\textwidth}
        \includegraphics[width=\linewidth]{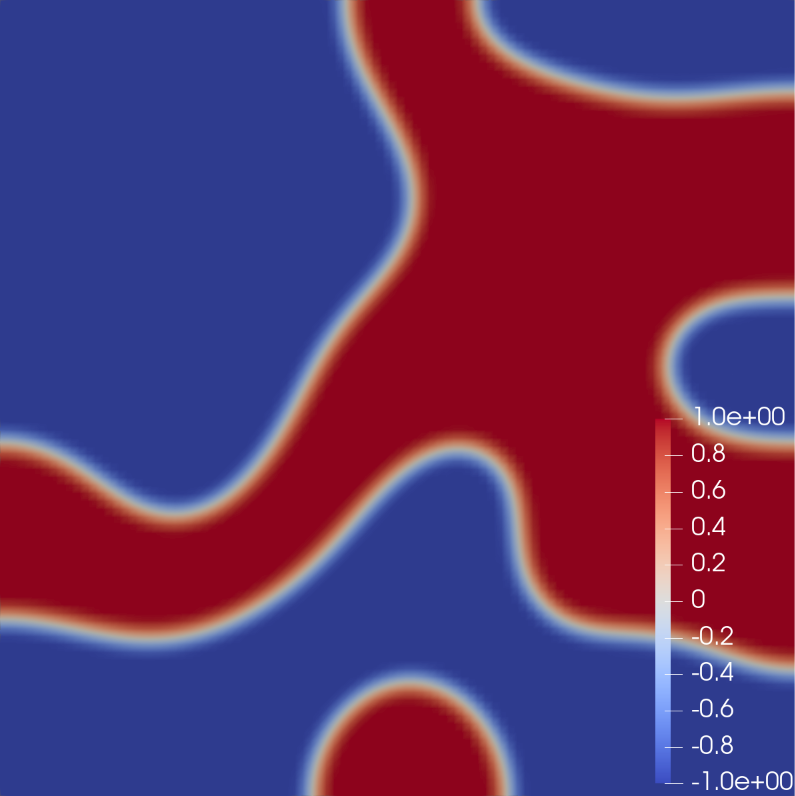}
        \caption{F--H energy, $\chi=4$, $p=1$, $\dt=10^{-3}$.}
        \label{fig:random_IC_solution_f}
    \end{subfigure}
    
    \caption{Numerical simulation of oil-water phase separation with random initial data for nonlocal Allen--Cahn equation, square domain, $k=p+1$, $N_x=100$ intervals in each spatial direction, polynomial and Flory--Huggins fee energies.}
    \label{fig:random_IC_solution}
\end{figure}

In Figure \ref{fig:random_IC_solution}, we illustrate the initial data and simulated solution at the final time with various parameters.

From Figure \ref{fig:random_IC_solution}, we have the following observations: the phase separation is well observed in all considered settings; $p=1$ and $p=2$ from Figures \ref{fig:random_IC_solution_b} and \ref{fig:random_IC_solution_c} produce a similar solution; $\chi=2,3,4$ from \ref{fig:random_IC_solution_d}, \ref{fig:random_IC_solution_e} and \ref{fig:random_IC_solution_f} shows that larger $\chi$ leads to stronger phase separation and sharper interfaces.

\begin{figure}[htbp]
    \centering
    \includegraphics[width=0.48\linewidth]{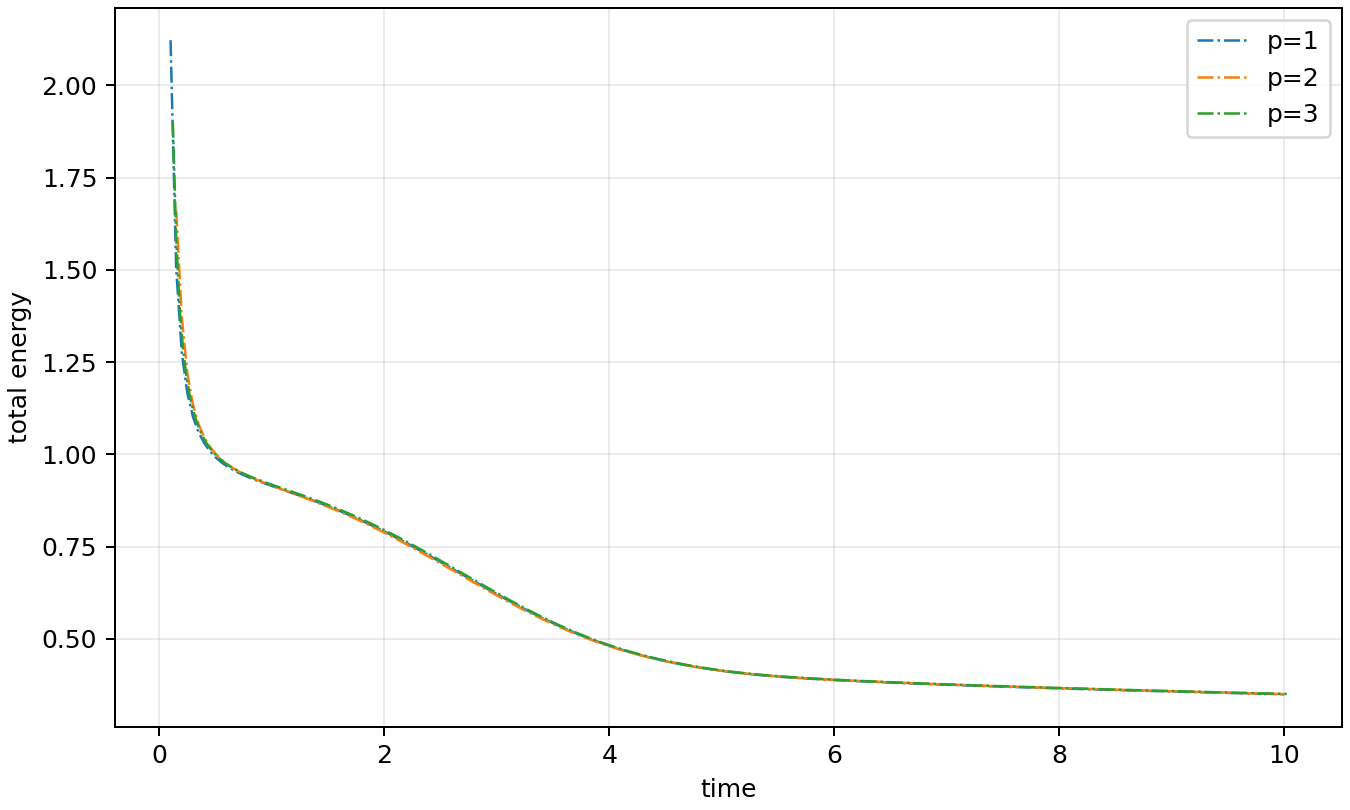}
    \includegraphics[width=0.48\linewidth]{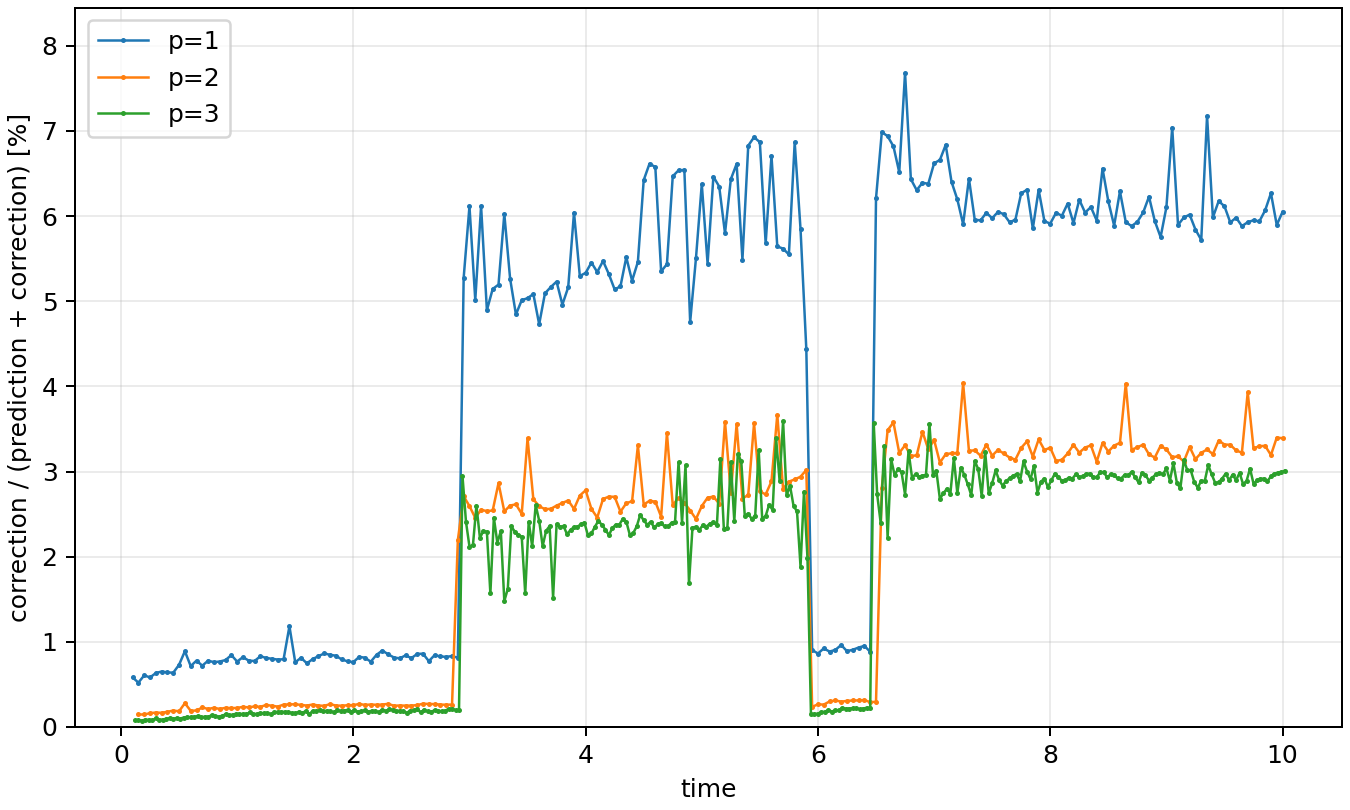}

    \includegraphics[width=0.48\linewidth]{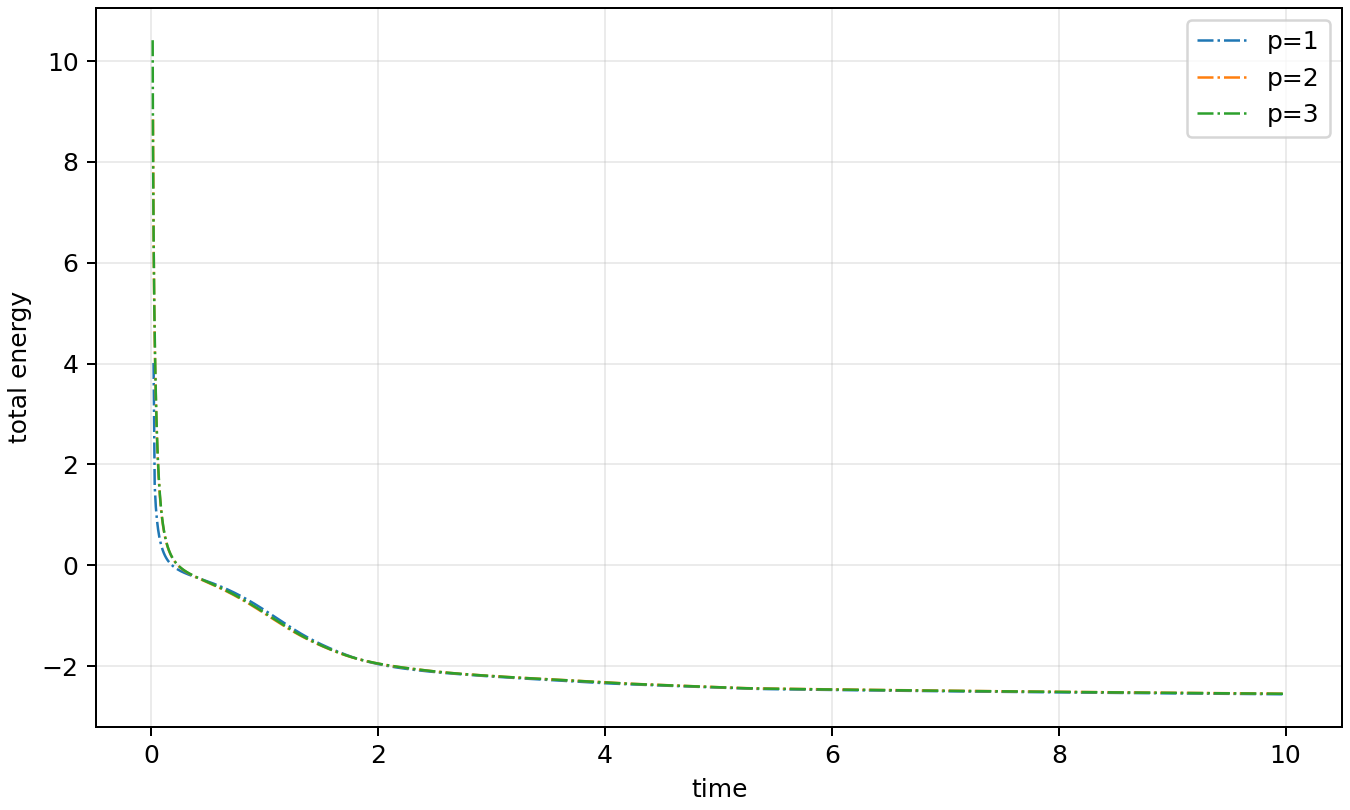}
    \includegraphics[width=0.48\linewidth]{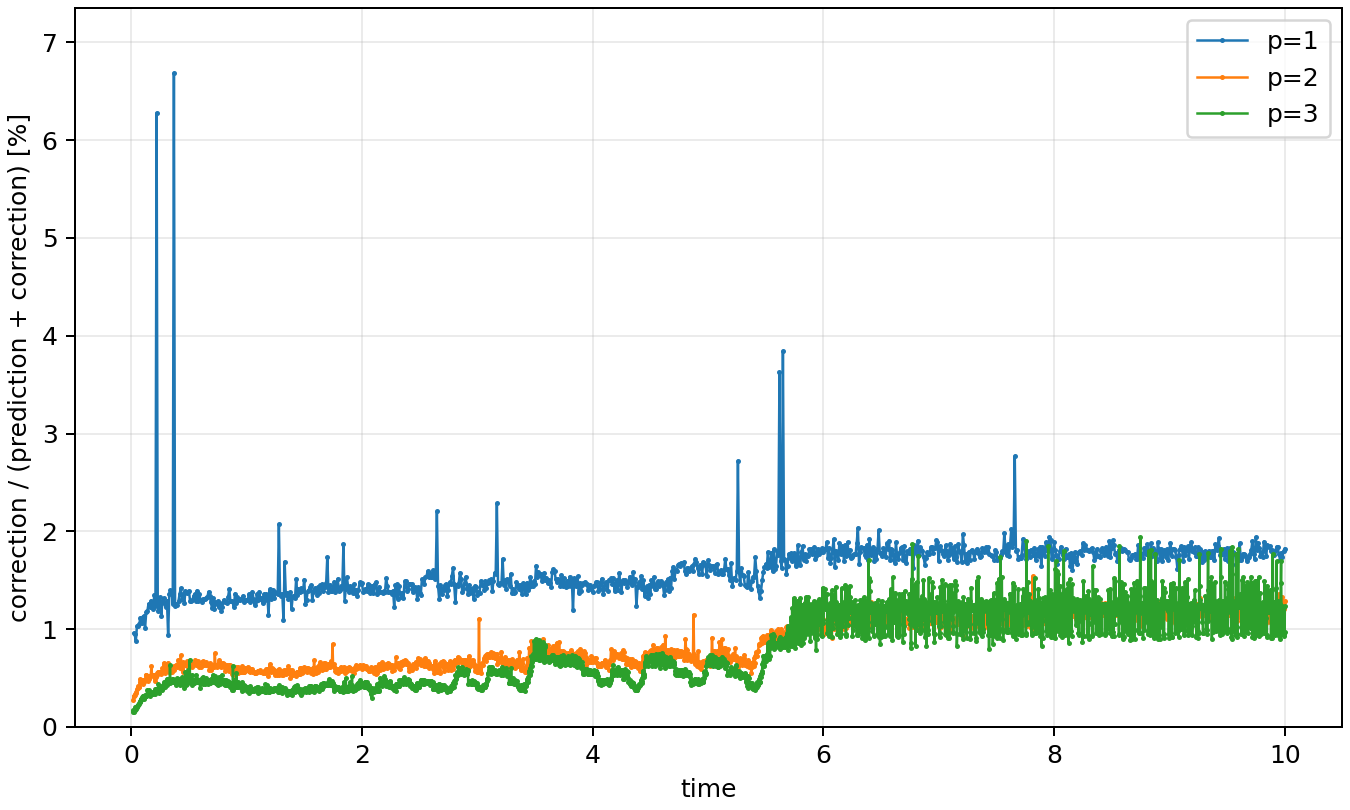}

    \includegraphics[width=0.48\linewidth]{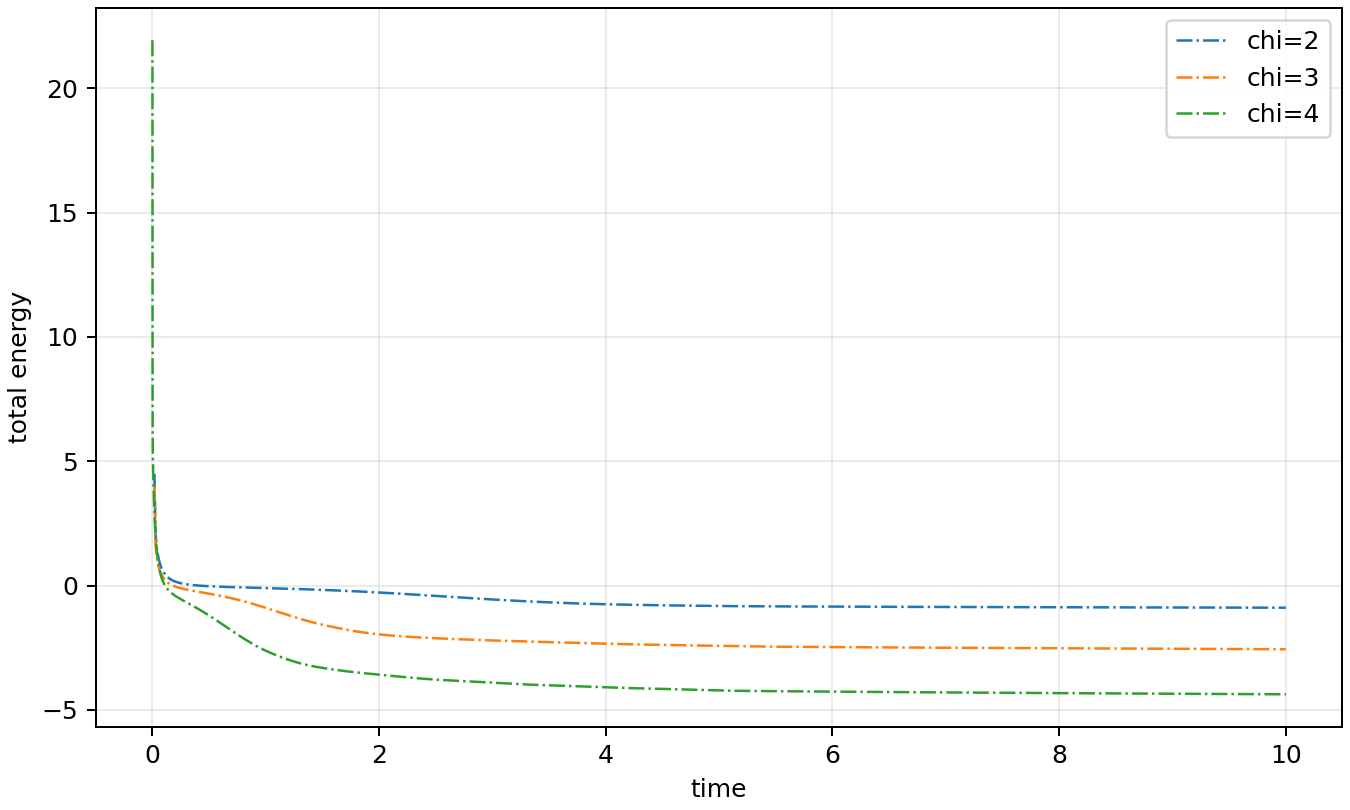}
    \includegraphics[width=0.48\linewidth]{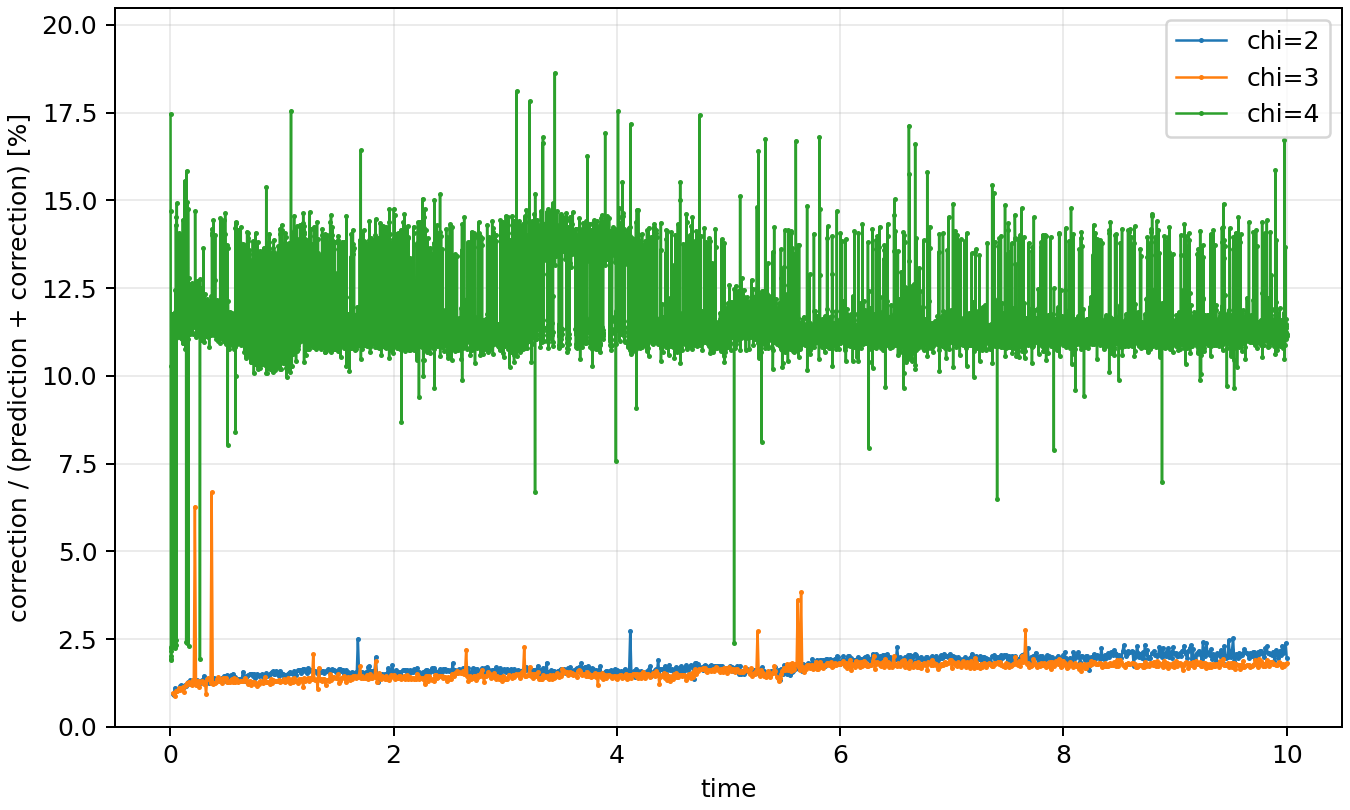}

    \includegraphics[width=0.48\linewidth]{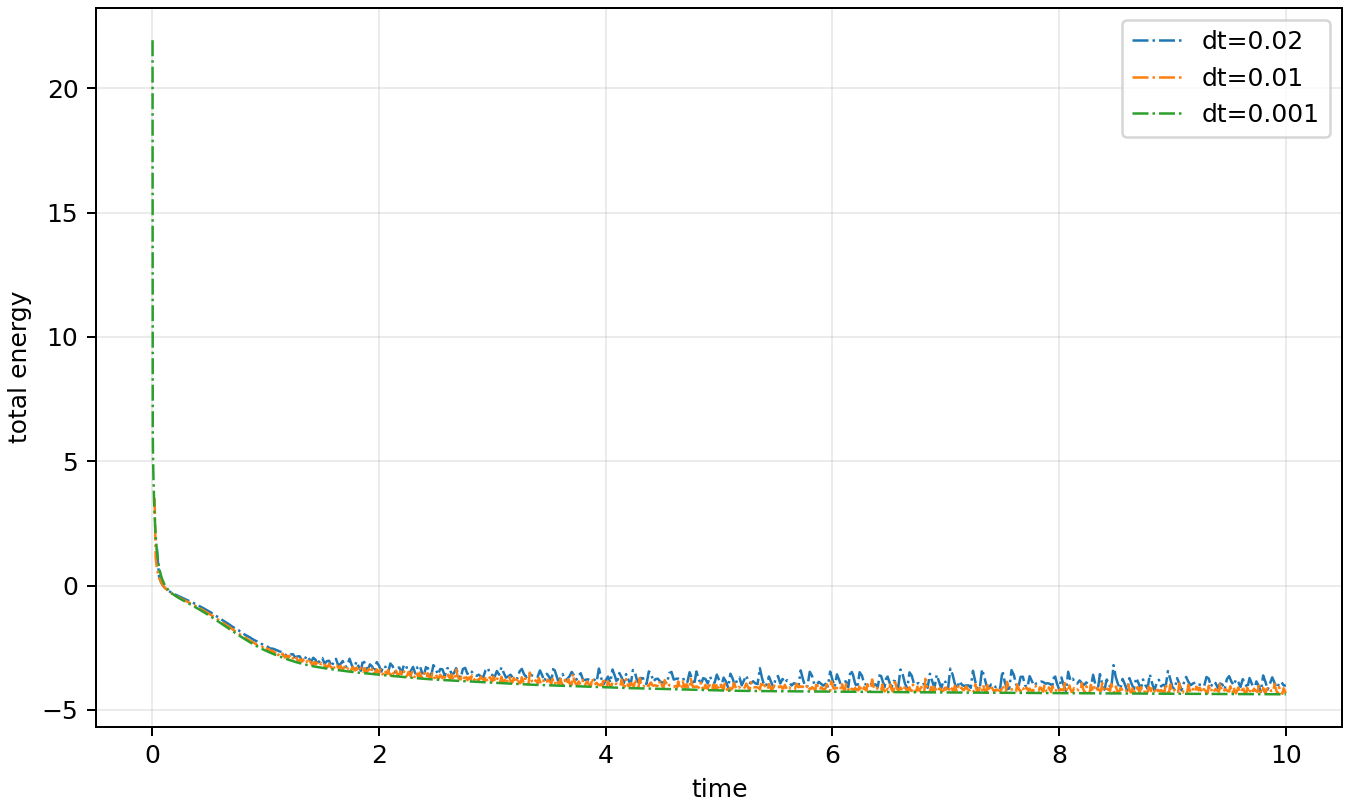}
    \includegraphics[width=0.48\linewidth]{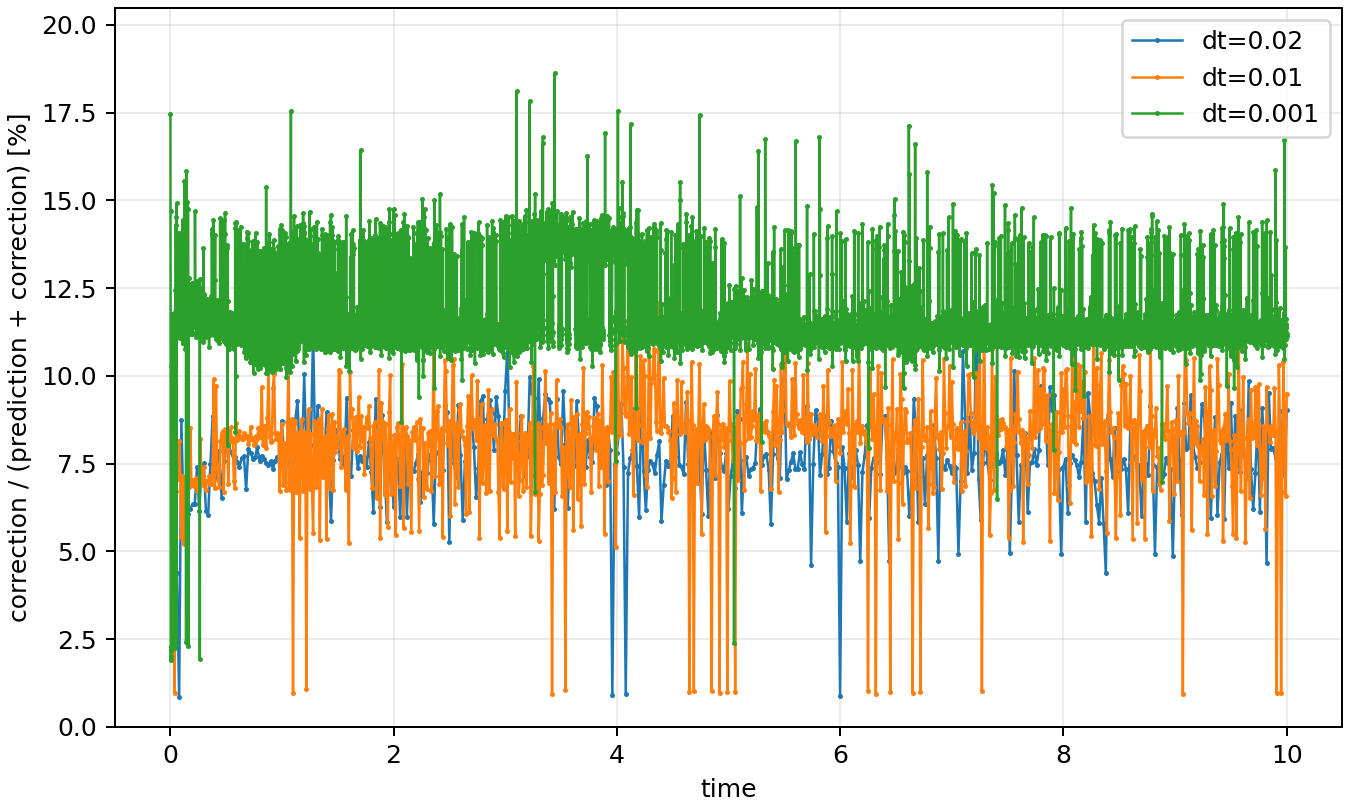}

    \caption{Numerical simulation of oil-water phase separation with random initial data for nonlocal Allen--Cahn equation, square domain, $k=p+1$, $100$ intervals in each spatial direction. From left to right: discrete energy; ratio of correction and total computational time. From top to bottom: Polynomial free energy; Flory--Huggins free energy with $\chi=3$; Flory--Huggins free energy with various $\chi$, $p=1$; Flory--Huggins free energy with $\chi=4$ and various $\dt$, $p=1$.}
    \label{fig:random_IC_evolution}
\end{figure}

Then, in Figure \ref{fig:random_IC_evolution}, we plot the discrete energy evolution and the correction time to demonstrate the reliability and efficiency of the proposed scheme, under various parameters. We consider $k=p+1$, $100$ intervals in each spatial direction. In the first row, the simulation is realized with polynomial free energy, and we consider $\dt=0.05,0.05,0.03$ for $p=1,2,3$, respectively; in the second row, we consider the Flory--Huggins free energy, and $\dt=0.01,0.005,0.003$ for $p=1,2,3$, respectively; in the third row, we fix $p=1$ and consider $\dt=0.01,0.01,0.001$ for $\chi=2,3,4$, respectively; in the last row, we fix $p=1$ and Flory--Huggins free energy with $\chi=4$.

From Figure \ref{fig:random_IC_evolution}, we observe that the discrete energy decays for reasonable $\dt$, and the correction cost remains small compared to the total computational cost. In addition, for the last row, we observe that large $\dt$ leads to oscillatory energy curves (for $\dt=0.02,0.01$), but these oscillatory curves are close to the monotone one ($\dt=0.001$).

\subsection{Oil-water separation simulation in a complex domain}
We continue the investigation of the previous part. In practical simulations, oil may hide in the porous medium, which naturally leads to the requirement of simulation in complex domains. In order to simulate this situation, we construct a complex domain following the same spirit of  \cite{Shimizu_Tanaka_2017}: 1. we simulate the nonlocal Allen--Cahn equation with logarithmic free energy, $\chi=3$, $N_x=100$, $p=1$, $\dt=0.01$, as considered in the previous part; 2. at time $T=2$, we save the numerical solution, and use the set $\Dom = \{\xcoord\in\Dom \ : \ u_h(\xcoord,T) < -0.5 \}$ as the six separated computational domains (hence six independent numerical simulations), where the domain boundary is determined by linear interpolation on the level set $\{u_h=-0.5\}$; 3. we use Gmsh to create meshes on this complex domain. We generate a mesh  with $16968$ cells, $\max_{K\in\calT_h} h_K / \min_{K\in\calT_h} h_K \approx 0.03509/0.001896 \approx 18.51 \gg 1$ (hence this mesh is strongly graded). The initial condition is considered as the one used in the previous part.

\begin{figure}
    \centering
    \begin{subfigure}{0.3\textwidth}
        \includegraphics[width=\linewidth]{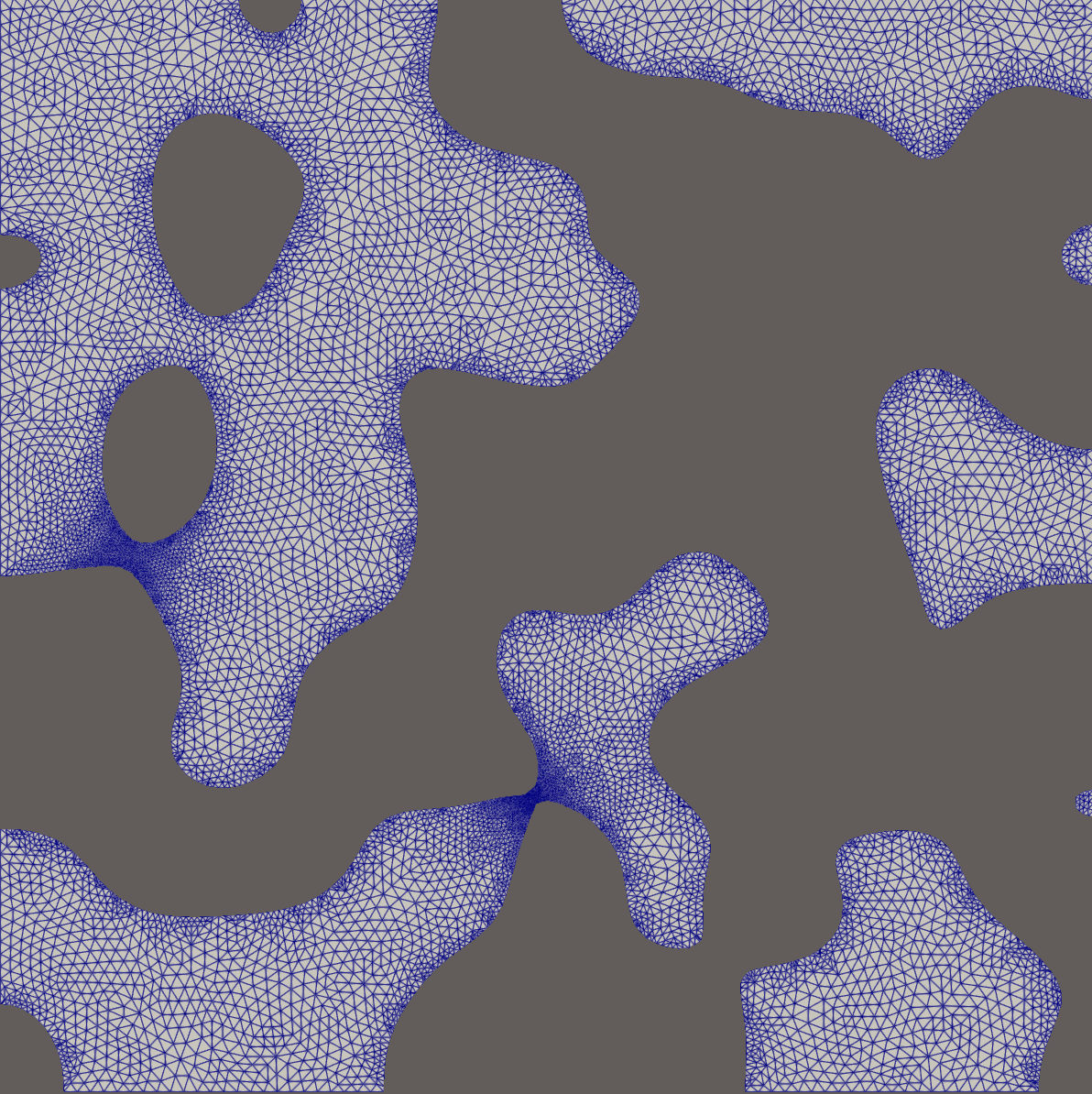}
        \caption{Mesh.}
    \end{subfigure}
    \begin{subfigure}{0.3\textwidth}
        \includegraphics[width=\linewidth]{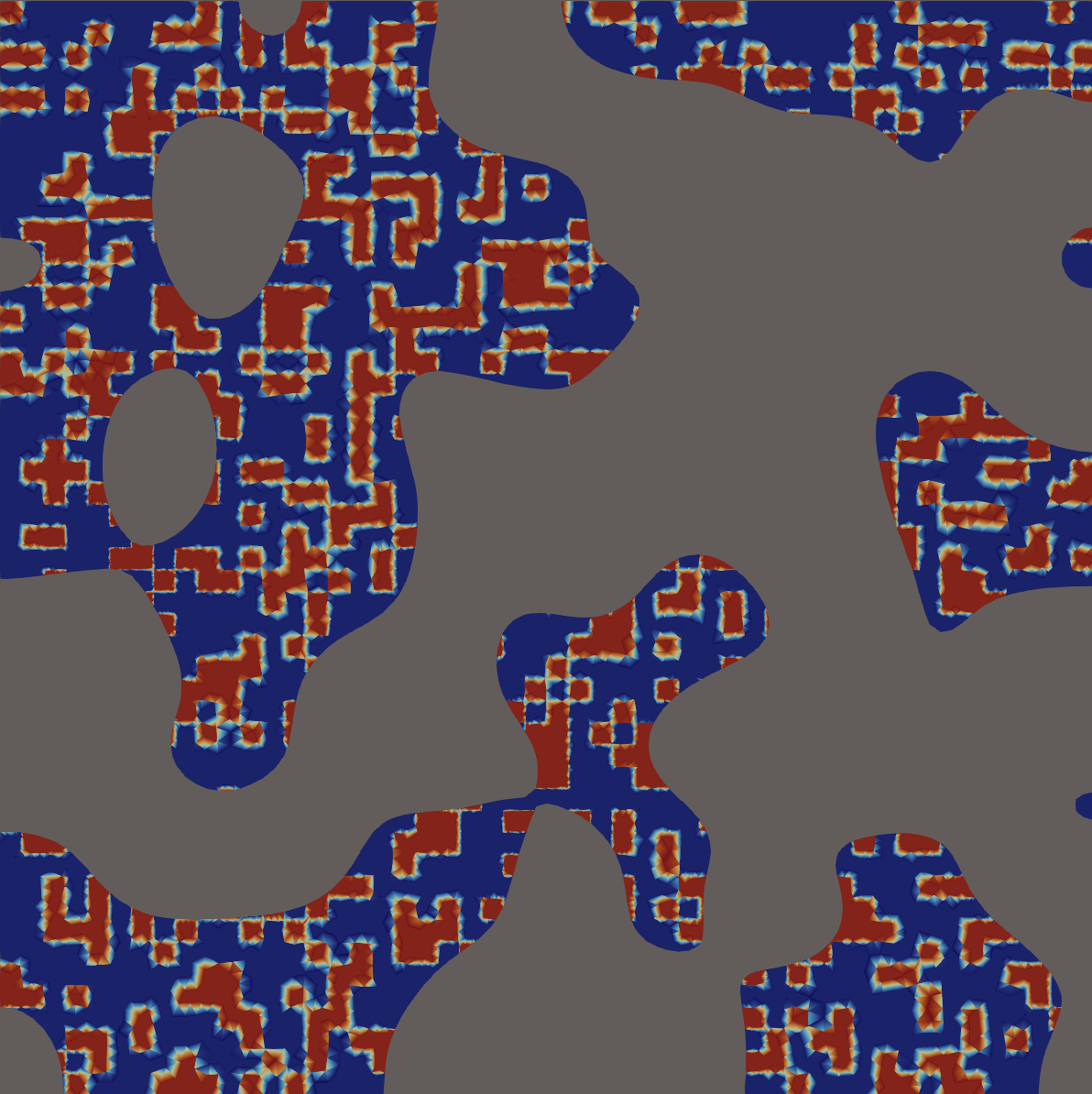}
        \caption{Initial condition.}
    \end{subfigure}
    \begin{subfigure}{0.3\textwidth}
        \includegraphics[width=\linewidth]{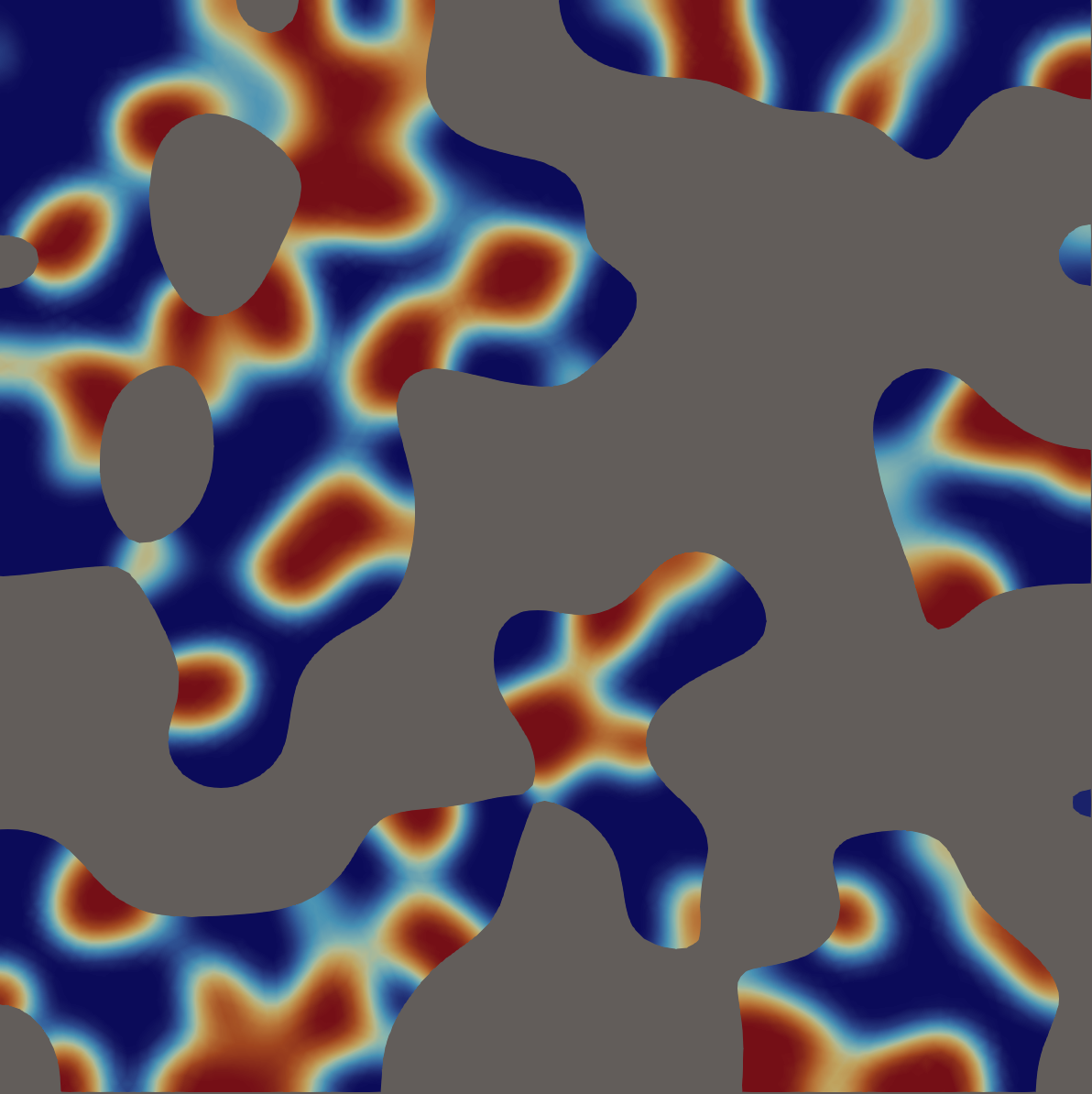}
        \caption{Numerical solution at $T=1$.}
    \end{subfigure}

    \begin{subfigure}{0.3\textwidth}
        \includegraphics[width=\linewidth]{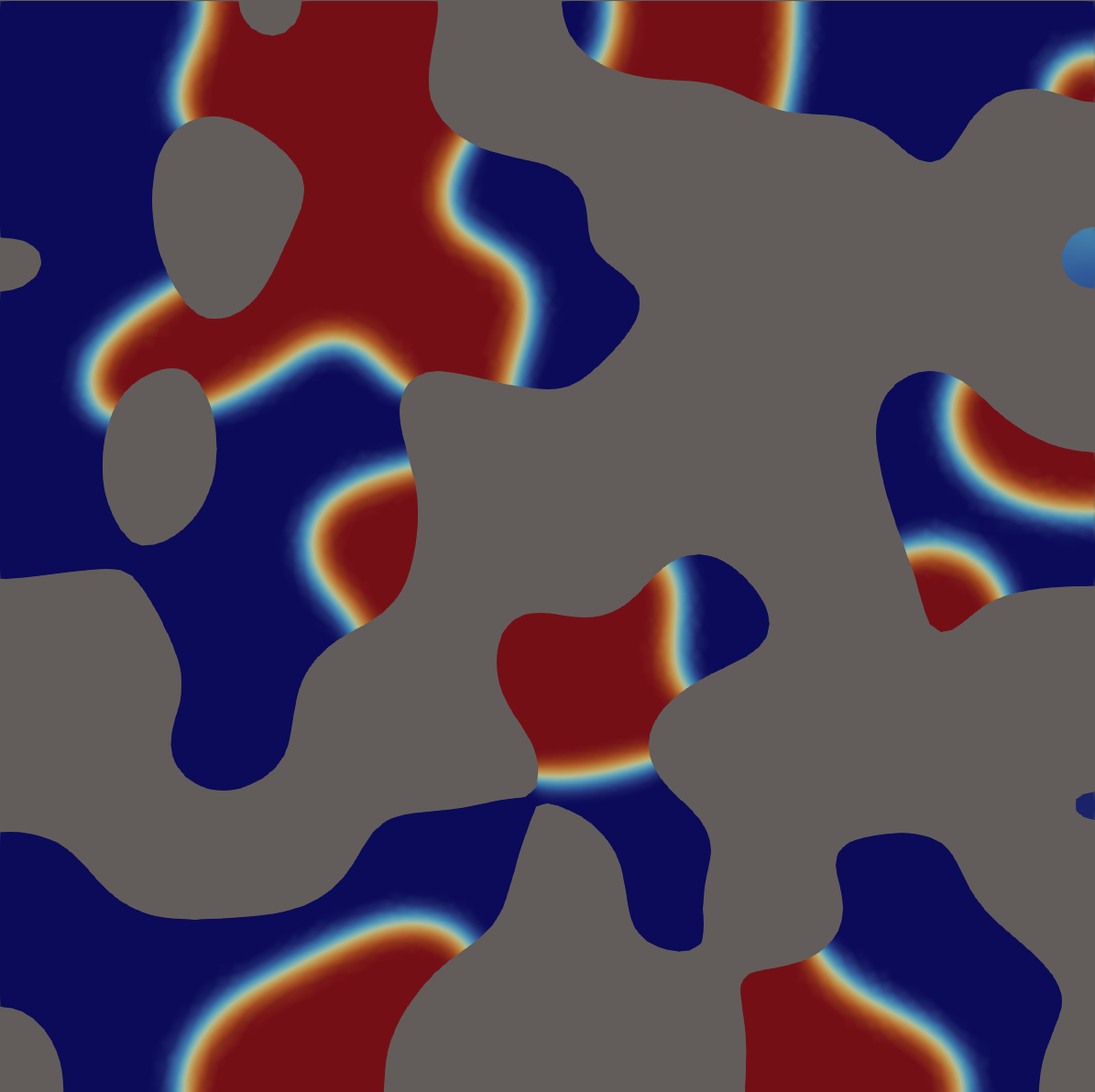}
        \caption{Numerical solution at $T=5$.}
    \end{subfigure}
    \begin{subfigure}{0.3\textwidth}
        \includegraphics[width=\linewidth,height=4.5cm]{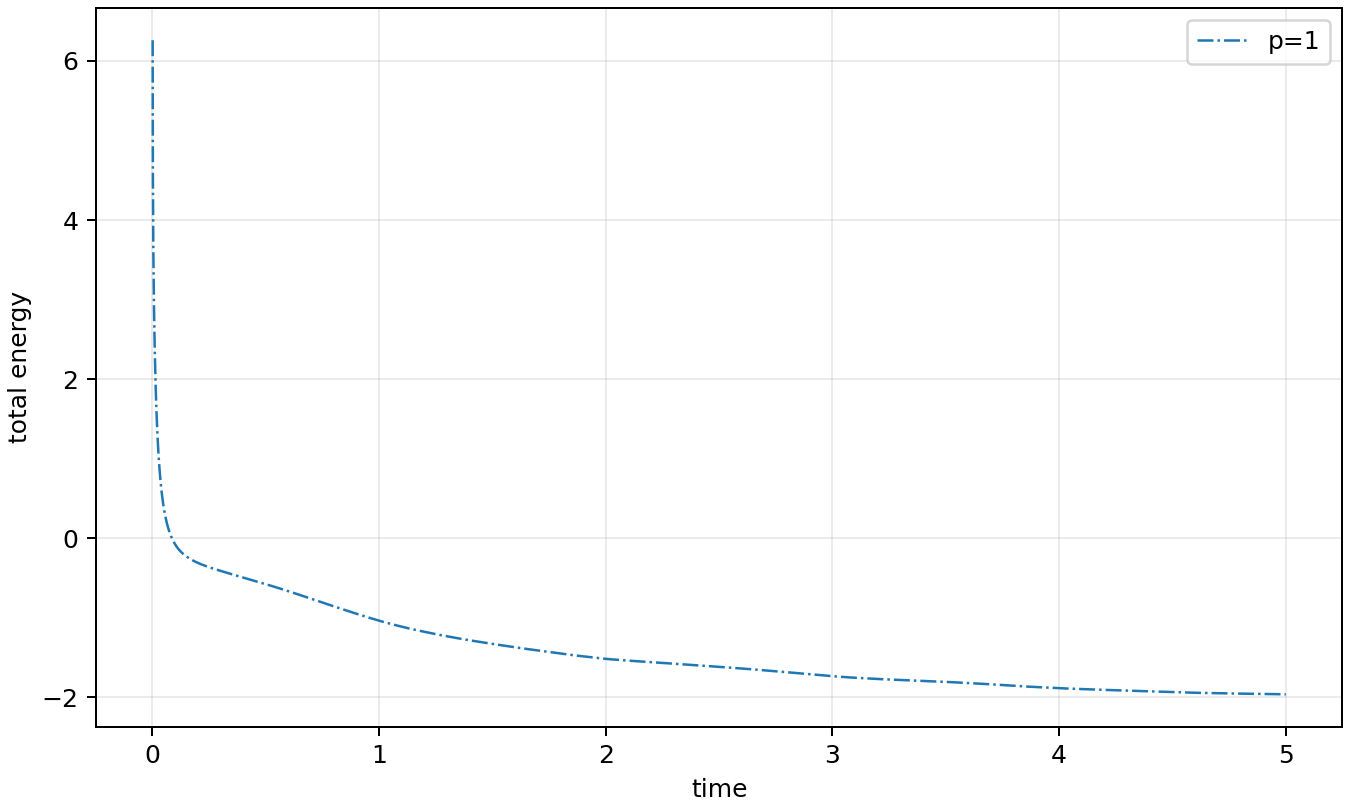}
        \caption{Energy evolution.}
    \end{subfigure}
    \begin{subfigure}{0.3\textwidth}
        \includegraphics[width=\linewidth,height=4.5cm]{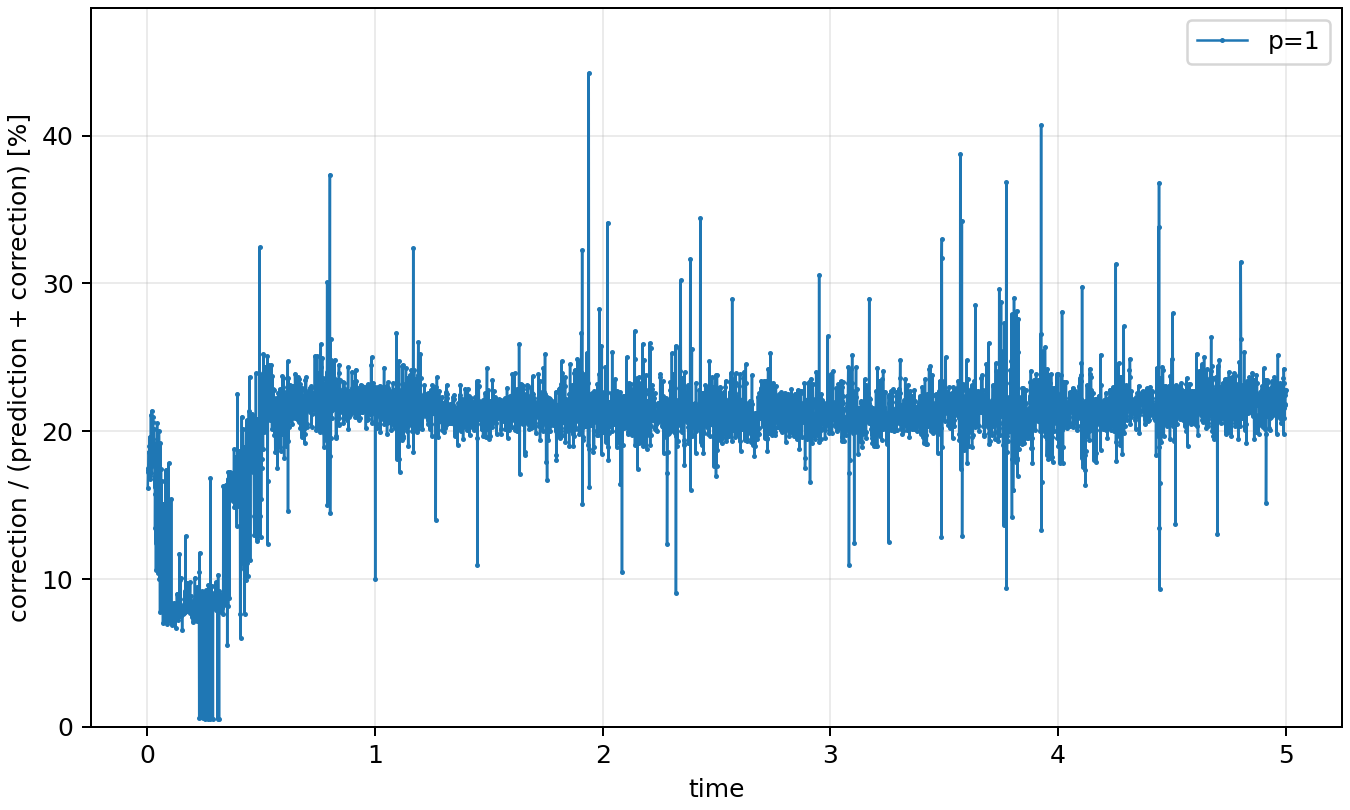}
        \caption{Evolution of correction ratio.}
    \end{subfigure}
    
    \caption{Numerical simulation of oil-water phase separation with random initial data for nonlocal Allen--Cahn equation, porous media domain, $k=p+1=2$, $\chi=4$, graded mesh with $16968$ cells, $\dt=10^{-4}$.}
    \label{fig:random_IC_porous}
\end{figure}

In Figure \ref{fig:random_IC_porous}, the initial mesh, initial condition, numerical solution at $T=1,5$, discrete energy evolution and correction cost are illustrated, for the nonlocal Allen--Cahn equation with logarithmic free energy, $\chi=4$, $k=p+1=2$ and $\dt=10^{-4}$.

We observe from Figure \ref{fig:random_IC_porous} that the phase separation is well simulated in this complex domain on a non-uniform mesh, the discrete energy decay is well observed, and the correction cost is around $20\%$ for the majority of time steps.

\subsection{Oil-water separation simulation with transport}
Transport of phase interfaces through connected pores is an important feature of two-phase flow in porous media \cite{Frank_Liu_Alpak_Riviere_2018}. Moreover, the topology of the pore space can substantially affect the evolution of phase-separated domains \cite{Shimizu_Tanaka_2017}. Motivated by these observations, we augment the model of the preceding section with the nonlinear flux \(\bbf(v)=\delta\pi^{-1}(\cos(\pi v),\sin(\pi v))\). This idealized flux allows us to examine the interaction of transport,
phase separation, and complex geometry while varying the transport speed through \(\delta\). Since \(\bbf'(v)=\delta(-\sin(\pi v),\cos(\pi v))\), the local transport direction depends on the phase variable. To resolve the resulting steep transition layers, we refine the previous mesh using Gmsh's `refine by splitting' option.

\begin{figure}
    \centering
    \begin{subfigure}{0.3\textwidth}
        \includegraphics[width=\linewidth]{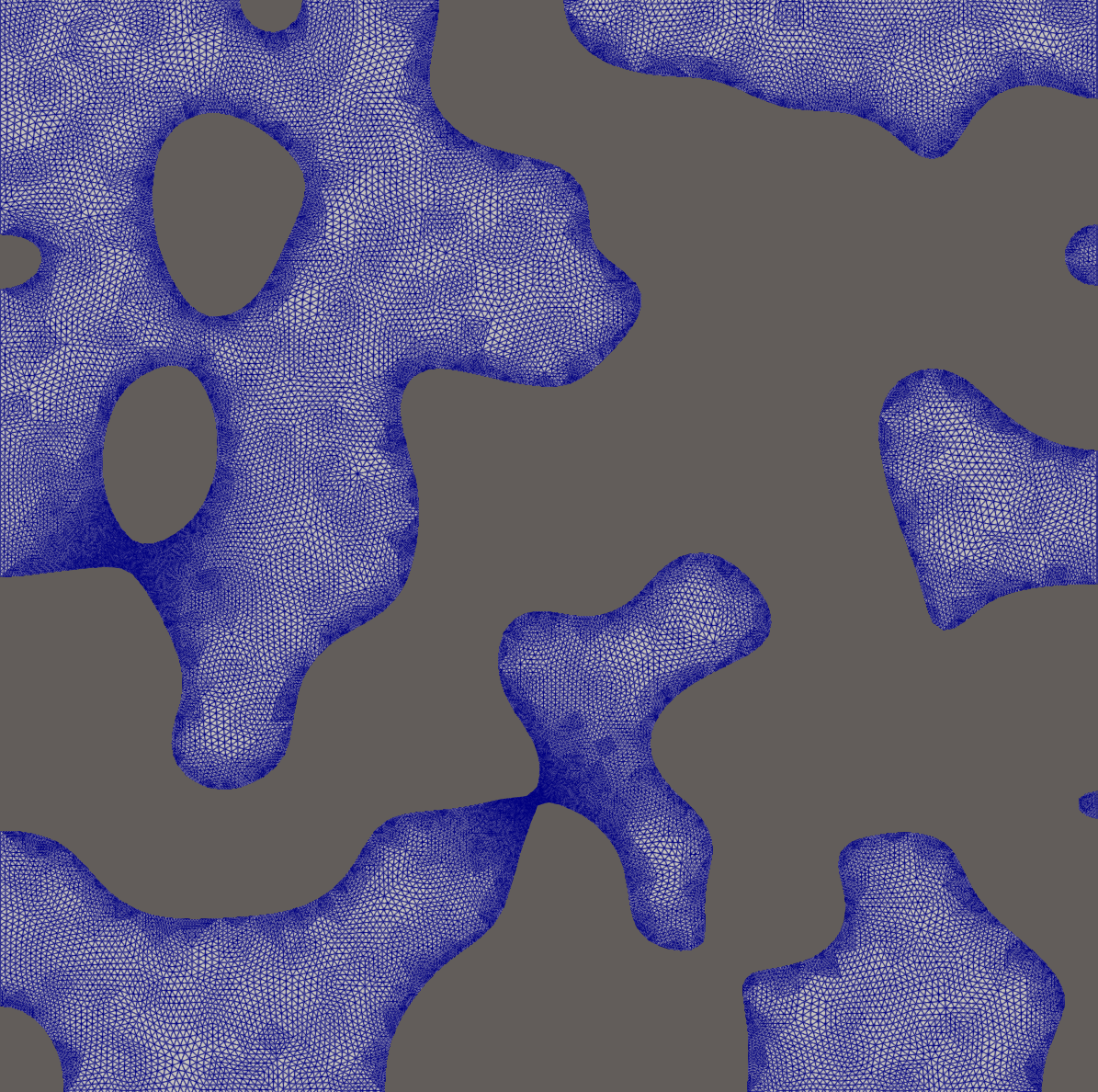}
        \caption{Mesh.}
    \end{subfigure}
    \begin{subfigure}{0.3\textwidth}
        \includegraphics[width=\linewidth]{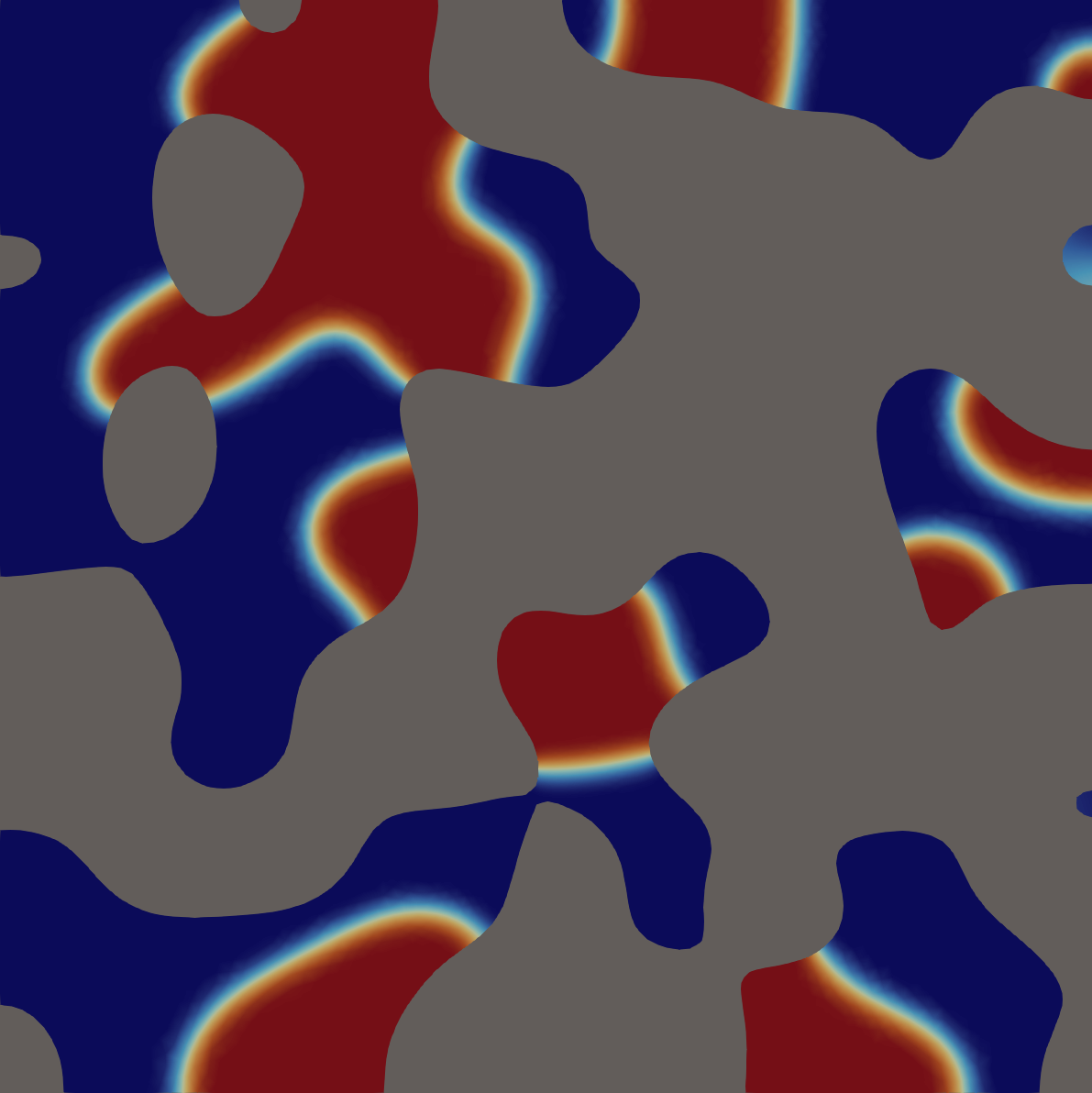}
        \caption{Numerical solution, $\delta=10^{-2}$.}
    \end{subfigure}
    \begin{subfigure}{0.3\textwidth}
        \includegraphics[width=\linewidth]{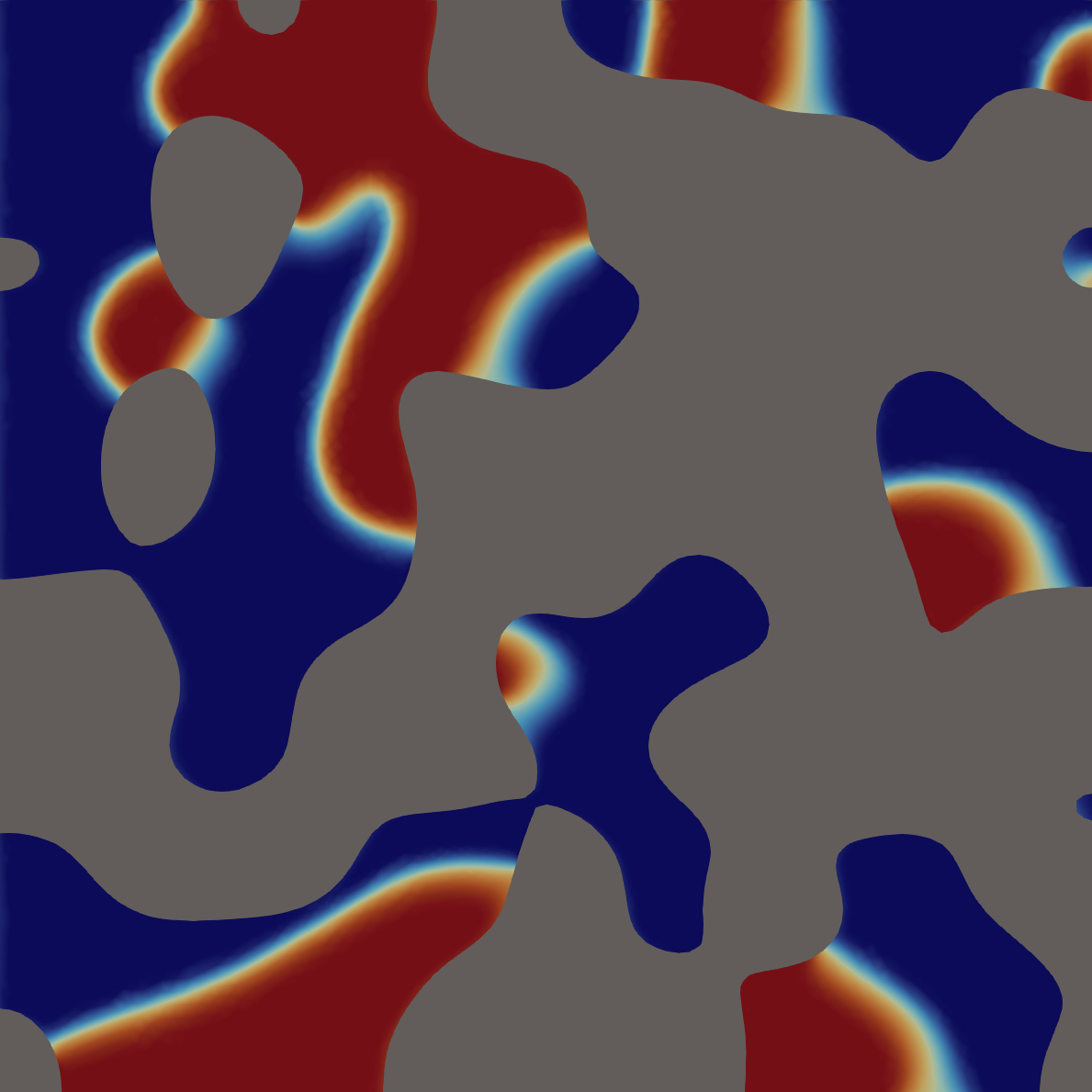}
        \caption{Numerical solution, $\delta=0.1$.}
    \end{subfigure}
    
    \begin{subfigure}{0.3\textwidth}
        \includegraphics[width=\linewidth]{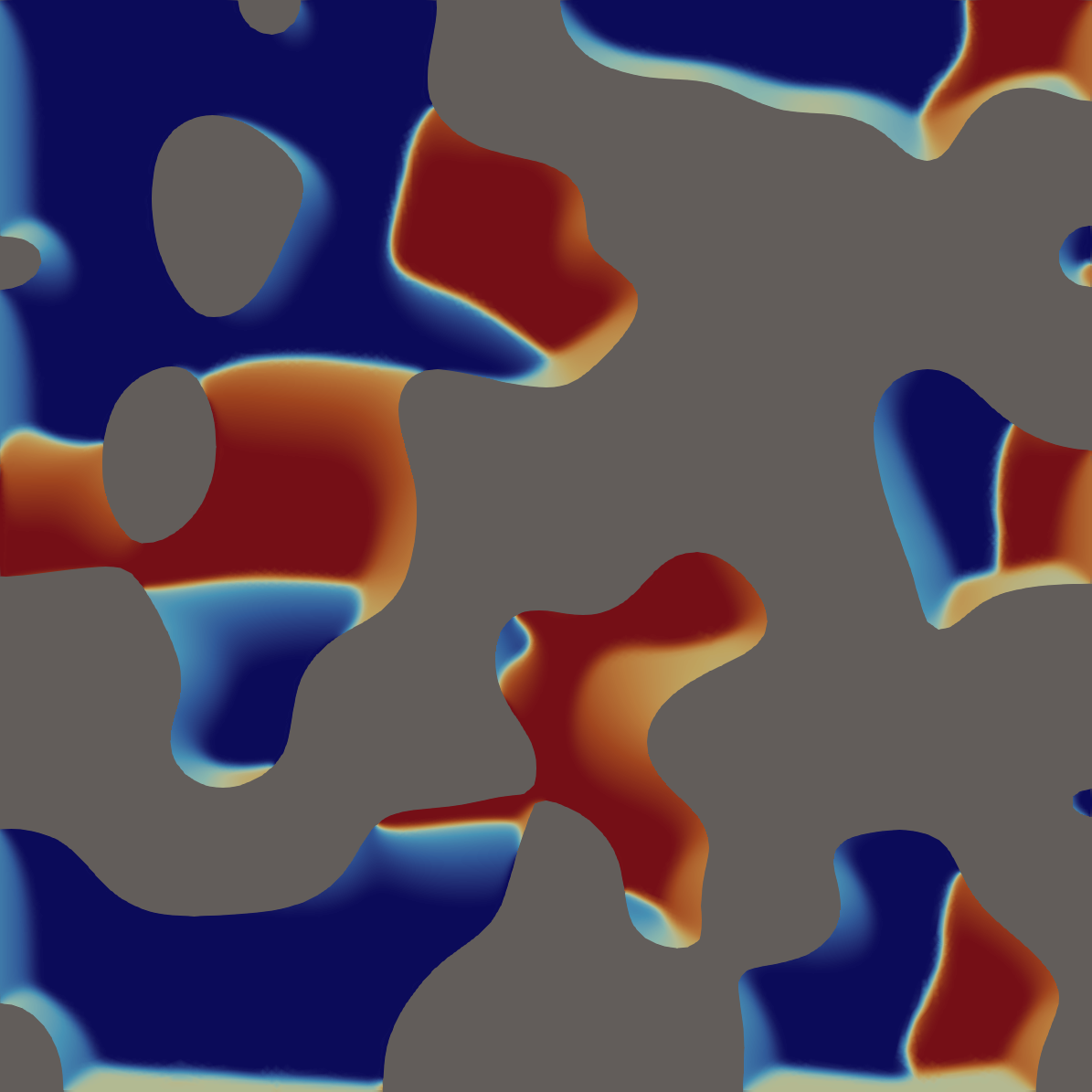}
        \caption{Numerical solution, $\delta=0.5$.}
    \end{subfigure}
    \begin{subfigure}{0.3\textwidth}
        \includegraphics[width=\linewidth]{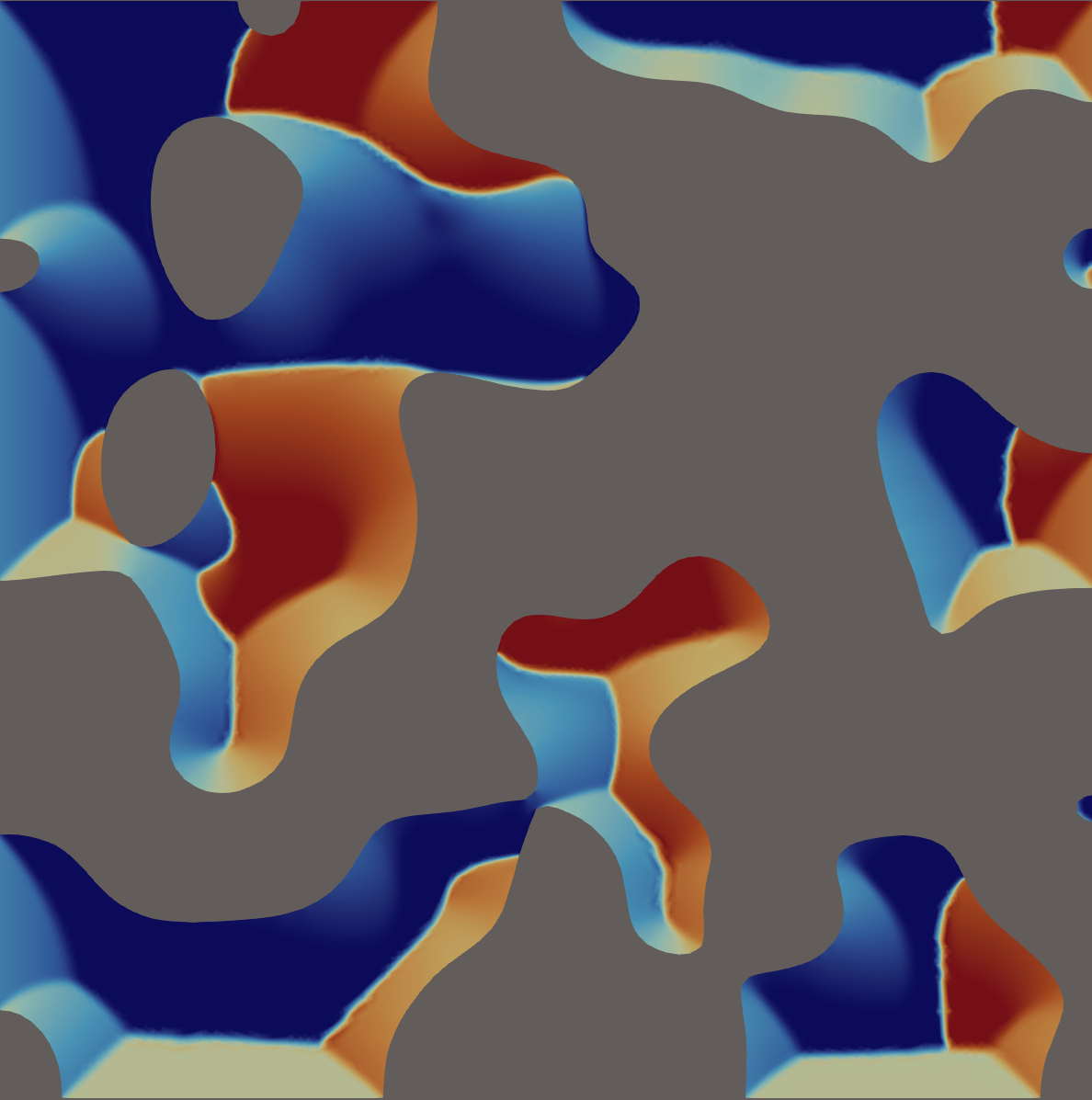}
        \caption{Numerical solution, $\delta=1$.}
    \end{subfigure}
    \begin{subfigure}{0.3\textwidth}
        \includegraphics[width=\linewidth,height=4.5cm]{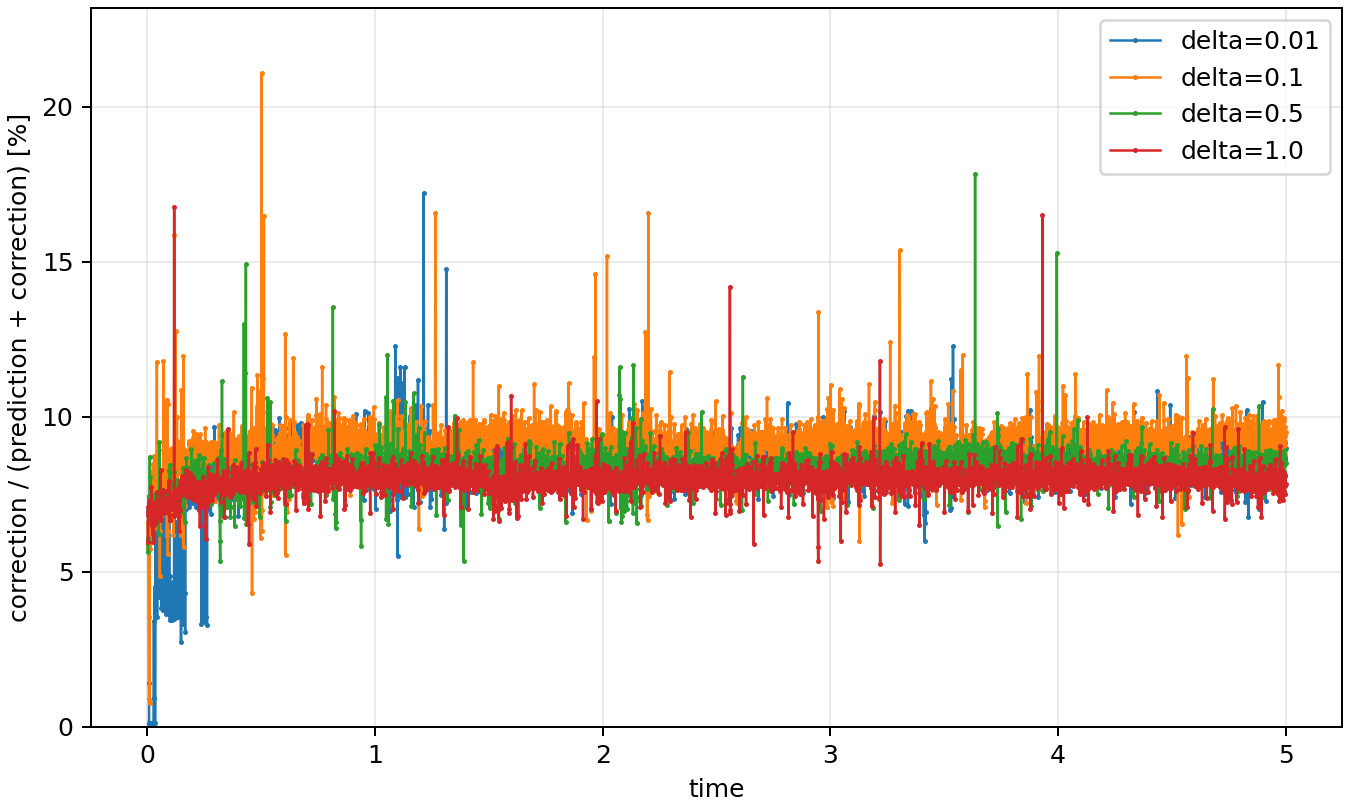}
        \caption{Correction ratio.}
    \end{subfigure}

    \caption{Numerical simulation of oil-water phase separation with random initial data and transport, porous media domain, $T=5$, $k=p+1=2$, $\chi=4$, $\bbf(u)=\delta \frac{1}{\pi}(\cos(\pi u),\sin(\pi u))$, $\delta\in\{1,5\times 10^{-1},10^{-1},10^{-2}\}$, graded mesh with $67872$ cells, $\dt=10^{-4}$. }
    \label{fig:random_IC_porous_transport}
\end{figure}

In Figure \ref{fig:random_IC_porous_transport}, we present the numerical solutions at the final time $T=5$ with the same discrete setting as in the previous part, except a new parameter $\delta\in\{0.01,0.1,0.5,1\}$.

From Figure \ref{fig:random_IC_porous_transport}, we observe that increasing $\delta$ leads to the more significant transport behavior, and expected shock-like and rarefaction behavior are well captured by the proposed scheme, for large $\delta$. Moreover, the correction time remains uniformly small for all tested $\delta$.

\section{Concluding remarks}\label{sec:conclusion}

In this work, we proposed and analyzed a nodally bound-preserving and mass-conservative prediction-correction scheme \eqref{eq_scheme_prediction}-\eqref{eq_scheme_correction} for semilinear parabolic problems, combining the BDF-IMEX time discretization of orders $k=1,...,5$ with the dG spatial discretization of arbitrary polynomial degree $p$.
We introduced a weighted reformulation \eqref{eq_scheme_weighted} of the scheme, which allows us to establish stability and error estimates without explicitly estimating the difference between predicted and corrected solutions.
Under suitable assumptions on the regularity of the exact solution and the relative gaps in Assumption \ref{assumption_relative_gap},  high-order error estimates are established in the standard $L^\infty(L^2)$-norm and a weighted $L^2(H^1)$-seminorm, without imposing any coupling between $h$ and $\dt$. 
Moreover, convergence without this relative gap assumption is also discussed.
Numerical experiments demonstrate the accuracy and efficiency of the proposed method, and suggest that the relative gap assumption in the error analysis may be relaxed.

Several interesting questions remain open, including the derivation of optimal error estimates in standard Sobolev norms without the relative-gap assumption or the parabolic scaling.
In future work, we also intend to investigate the a posteriori error analysis of the proposed method and extend the present analysis framework to discontinuous Galerkin methods in time.

\paragraph{Declarations.}
The authors used ChatGPT 6.3 Astra High for proofreading and reviewing the
code for the numerical experiments. The authors take full responsibility for the content of this work.

\bibliographystyle{abbrvnat} 
\bibliography{bib}

@article{Akrivis_Katsoprinakis_2016,
    author = {G. Akrivis and E. Katsoprinakis},
    title = {Backward difference formulae: new multipliers and stability properties for parabolic equations},
    journal = {Math. Comp.},
    volume = {85},
    pages = {2195--2216},
    year = {2016},
    optdoi = {10.1090/mcom3055},
    opturl = {https://doi.org/10.1090/mcom3055}
}

@article{Akrivis_Lubich_2015,
    author = {G. Akrivis and C. Lubich},
    title = {Fully implicit, linearly implicit and implicit--explicit backward difference formulae for quasi-linear parabolic equations},
    journal = {Numer. Math.},
    volume = {131},
    pages = {713--735},
    year = {2015},
    optdoi = {10.1007/s00211-015-0702-0},
    opturl = {https://doi.org/10.1007/s00211-015-0702-0}
}

@article{Allen_Cahn_1979,
    author = {S. M. Allen and J. W. Cahn},
    title = {A microscopic theory for antiphase boundary motion and its application to antiphase domain coarsening},
    journal = {Acta Metall.},
    volume = {27},
    pages = {1085--1095},
    year = {1979},
    optdoi = {10.1016/0001-6160(79)90196-2},
    opturl = {https://doi.org/10.1016/0001-6160(79)90196-2}
}

@article {Amiri_Barrenechea_Pryer_2025,
    AUTHOR = {Amiri, Abdolreza and Barrenechea, Gabriel R. and Pryer,
              Tristan},
     TITLE = {A nodally bound-preserving finite element method for
              time-dependent convection-diffusion equations},
   JOURNAL = {J. Comput. Appl. Math.},
  FJOURNAL = {Journal of Computational and Applied Mathematics},
    VOLUME = {470},
      YEAR = {2025},
     PAGES = {Paper No. 116691, 19},
      optissn = {0377-0427,1879-1778},
   MRCLASS = {65M60 (65K15)},
  MRNUMBER = {4894714},
       optdoi = {10.1016/j.cam.2025.116691},
       opturl = {https://doi.org/10.1016/j.cam.2025.116691},
}

@Article{deallii_2025,
  author  = {Daniel Arndt and Wolfgang Bangerth and Maximilian Bergbauer and Bruno Blais and Marc Fehling and Rene Gassm\"{o}ller
             and Timo Heister and Luca Heltai and Martin Kronbichler and Matthias Maier and Peter Munch and Sam Scheuerman
             and Bruno Turcksin and Siarhei Uzunbajakau and David Wells and Micha{\l} Wichrowski},
  title   = {The {deal.II} library, {Version} 9.7},
  journal = {J. Numer. Math.},
  year    = 2025,
  volume  = 33,
  number  = 4,
  pages   = {403--415},
  optdoi = {10.1515/jnma-2025-0115}
}

@article{Barenblatt_1952,
    author = {G. I. Barenblatt},
    title = {On some unsteady motions of a fluid and a gas in a porous medium},
    journal = {Prikl. Mat. Mekh.},
    volume = {16},
    pages = {67--78},
    year = {1952},
    note = {In Russian},
    opturl = {https://ndlsearch.ndl.go.jp/en/books/R100000136-I1573105974381800832}
}

@article {Barrenechea_Georgoulis_Pryer_Veeser_2024,
    AUTHOR = {Barrenechea, Gabriel R. and Georgoulis, Emmanuil H. and Pryer,
              Tristan and Veeser, Andreas},
     TITLE = {A nodally bound-preserving finite element method},
   JOURNAL = {IMA J. Numer. Anal.},
  FJOURNAL = {IMA Journal of Numerical Analysis},
    VOLUME = {44},
      YEAR = {2024},
    NUMBER = {4},
     PAGES = {2198--2219},
      optissn = {0272-4979,1464-3642},
   MRCLASS = {65N30 (65N12)},
  MRNUMBER = {4780834},
       optdoi = {10.1093/imanum/drad055},
       opturl = {https://doi.org/10.1093/imanum/drad055},
}

@article{Barrenechea_John_Knobloch_2024,
    AUTHOR = {Barrenechea, Gabriel R. and John, Volker and Knobloch, Petr},
     TITLE = {Finite element methods respecting the discrete maximum
              principle for convection-diffusion equations},
   JOURNAL = {SIAM Rev.},
  FJOURNAL = {SIAM Rev.},
    VOLUME = {66},
      YEAR = {2024},
    NUMBER = {1},
     PAGES = {3--88},
      optissn = {0036-1445,1095-7200},
   MRCLASS = {65M60 (65M12)},
  MRNUMBER = {4704682},
MRREVIEWER = {Abhinav\ Jha},
       optdoi = {10.1137/22M1488934},
       opturl = {https://doi.org/10.1137/22M1488934},
}

@article {Barrenechea_Lederer_Rupp_2026,
    AUTHOR = {Barrenechea, Gabriel R. and Lederer, Philip L. and Rupp,
              Andreas},
     TITLE = {A bound-preserving and conservative enriched {G}alerkin method
              for elliptic problems},
   JOURNAL = {SIAM J. Sci. Comput.},
  FJOURNAL = {SIAM Journal on Scientific Computing},
    VOLUME = {48},
      YEAR = {2026},
    NUMBER = {3},
     PAGES = {A1761--A1784},
      optissn = {1064-8275,1095-7197},
   MRCLASS = {65N30 (35B50 35J25 65N12 65N15)},
  MRNUMBER = {5088779},
       optdoi = {10.1137/25M1780493},
       opturl = {https://doi.org/10.1137/25M1780493},
}

@article{Barrenechea_Pryer_Trenam_2025,
    title = {A nodally bound-preserving discontinuous {G}alerkin method for the drift--diffusion equation},
    journal = {J. Comput. Appl. Math.},
    volume = {470},
    pages = {116670},
    year = {2025},
    optissn = {0377-0427},
    optdoi = {10.1016/j.cam.2025.116670},
    opturl = {https://www.sciencedirect.com/science/article/pii/S0377042725001840},
    author = {Gabriel R. Barrenechea and Tristan Pryer and Alex Trenam},
}

@article{Bai_Gui_Li_2025,
    author = {Genming Bai and Xinping Gui and Buyang Li},
    title = {Convergence of multistep projection methods for harmonic map heat flows into general surfaces},
    journal = {Numer. Math.},
    volume = {157},
    number = {2},
    pages = {629--661},
    year = {2025},
    optdoi = {10.1007/s00211-025-01464-9},
    opturl = {https://doi.org/10.1007/s00211-025-01464-9}
}

@article {Bertozzi_Pugh_1996,
    AUTHOR = {Bertozzi, A. L. and Pugh, M.},
     TITLE = {The lubrication approximation for thin viscous films:
              regularity and long-time behavior of weak solutions},
   JOURNAL = {Comm. Pure Appl. Math.},
  FJOURNAL = {Communications on Pure and Applied Mathematics},
    VOLUME = {49},
      YEAR = {1996},
    NUMBER = {2},
     PAGES = {85--123},
      optissn = {0010-3640,1097-0312},
   MRCLASS = {35K65 (35K55 76D08)},
  MRNUMBER = {1371925},
MRREVIEWER = {Peter\ L.\ Christiansen},
       optdoi = {10.1002/(sici)1097-0312(199602)49:2<85::aid-cpa1>3.0.co;2-2},
       opturl =
              {https://doi.org/10.1002/(sici)1097-0312(199602)49:2<85::aid-cpa1>3.0.co;2-2},
}

@article{Bothe_Fischer_Pierre_Rolland_2014,
    author = {D. Bothe and A. Fischer and M. Pierre and G. Rolland},
    title = {Global existence for diffusion--electromigration systems in space dimension three and higher},
    journal = {Nonlinear Anal.},
    volume = {99},
    pages = {152--166},
    year = {2014},
    optdoi = {10.1016/j.na.2013.12.015},
    opturl = {https://doi.org/10.1016/j.na.2013.12.015}
}

@article{Buffa_Ortner_2009,
    author = {A. Buffa and C. Ortner},
    title = {Compact embeddings of broken {Sobolev} spaces and applications},
    journal = {IMA J. Numer. Anal.},
    volume = {29},
    pages = {827--855},
    year = {2009},
    optdoi = {10.1093/imanum/drn038},
    opturl = {https://doi.org/10.1093/imanum/drn038}
}

@article{Chakrabarti_1992,
    author = {A. Chakrabarti},
    title = {Kinetics of domain growth and wetting in a model porous medium},
    journal = {Phys. Rev. Lett.},
    volume = {69},
    pages = {1548--1551},
    year = {1992},
    optdoi = {10.1103/PhysRevLett.69.1548},
    opturl = {https://doi.org/10.1103/PhysRevLett.69.1548}
}

@unpublished{Cheng_Fang_Shen_2026,
    author = {Qing Cheng and Zexiong Fang and Jie Shen},
    title = {Stability and error analysis of positivity- and mass-preserving schemes for a class of parabolic equations},
    year = {2026},
    note = {Submitted for publication}
}

@article{Cheng_Shen_2022,
  title   = {A new {L}agrange multiplier approach for constructing structure-preserving schemes, {II}. Bound Preserving},
  author  = {Qing Cheng and Jie Shen},
  journal = {SIAM J. Numer. Anal.},
  volume  = {60},
  number  = {3},
  pages   = {970--998},
  year    = {2022},
  optdoi = {10.1137/21M144877X}
}

@book {DiPietro_Ern_2012,
    AUTHOR = {Di Pietro, Daniele Antonio and Ern, Alexandre},
     TITLE = {Mathematical aspects of discontinuous {G}alerkin methods},
    SERIES = {Math\'ematiques \& Applications (Berlin)},
    VOLUME = {69},
 PUBLISHER = {Springer, Heidelberg},
      YEAR = {2012},
     PAGES = {xviii+384},
      optisbn = {978-3-642-22979-4},
   MRCLASS = {65-02 (35A35 35F15 35J25 35Q35 65M60 65N30)},
  MRNUMBER = {2882148},
MRREVIEWER = {R\'emi\ Vaillancourt},
       optdoi = {10.1007/978-3-642-22980-0},
       opturl = {https://doi.org/10.1007/978-3-642-22980-0},
}

@article{Eich_1993,
    author = {Edda Eich},
    title = {Convergence results for a coordinate projection method applied to mechanical systems with algebraic constraints},
    journal = {SIAM J. Numer. Anal.},
    volume = {30},
    number = {5},
    pages = {1467--1482},
    year = {1993},
    optdoi = {10.1137/0730076},
    opturl = {https://doi.org/10.1137/0730076}
}

@book{Ern_Guermond_2021,
    AUTHOR = {Ern, Alexandre and Guermond, Jean-Luc},
     TITLE = {Finite {E}lements {I}---{A}pproximation and {I}nterpolation},
    SERIES = {Texts in Applied Mathematics},
    VOLUME = {72},
 PUBLISHER = {Springer, Cham},
      YEAR = {2021},
     PAGES = {xii+325},
      optisbn = {978-3-030-56340-0; 978-3-030-56341-7},
   MRCLASS = {65-01},
  MRNUMBER = {4242224},
       optdoi = {10.1007/978-3-030-56341-7},
       opturl = {https://doi.org/10.1007/978-3-030-56341-7},
}

@article{Flory_1942,
    author = {P. J. Flory},
    title = {Thermodynamics of high polymer solutions},
    journal = {J. Chem. Phys.},
    volume = {10},
    pages = {51--61},
    year = {1942},
    optdoi = {10.1063/1.1723621},
    opturl = {https://doi.org/10.1063/1.1723621}
}

@article{Frank_Liu_Alpak_Riviere_2018,
    author = {F. Frank and C. Liu and F. O. Alpak and B. Rivi\'ere},
    title = {A finite volume/discontinuous {Galerkin} method for the advective {Cahn}--{Hilliard} equation with degenerate mobility on porous domains stemming from micro-{CT} imaging},
    journal = {Comput. Geosci.},
    volume = {22},
    pages = {543--563},
    year = {2018},
    optdoi = {10.1007/s10596-017-9709-1},
    opturl = {https://doi.org/10.1007/s10596-017-9709-1}
}

@article{Geuzaine_Remacle_2009,
    author = {C. Geuzaine and J.-F. Remacle},
    title = {{Gmsh}: {A} 3-{D} finite element mesh generator with built-in pre- and post-processing facilities},
    journal = {Internat. J. Numer. Methods Engrg.},
    volume = {79},
    pages = {1309--1331},
    year = {2009},
    optdoi = {10.1002/nme.2579},
    opturl = {https://doi.org/10.1002/nme.2579}
}

@article{Guermond_Popov_Tomas_2019,
    author = {J.-L. Guermond and B. Popov and I. Tomas},
    title = {Invariant domain preserving discretization-independent schemes and convex limiting for hyperbolic systems},
    journal = {Comput. Methods Appl. Mech. Engrg.},
    volume = {347},
    pages = {143--175},
    year = {2019},
    optdoi = {10.1016/j.cma.2018.11.036},
    opturl = {https://doi.org/10.1016/j.cma.2018.11.036}
}

@book {Hairer_Lubich_Wanner_2006,
    AUTHOR = {Hairer, Ernst and Lubich, Christian and Wanner, Gerhard},
     TITLE = {Geometric numerical integration---structure-preserving algorithms for ordinary differential
              equations},
    SERIES = {Springer Series in Computational Mathematics},
    VOLUME = {31},
   EDITION = {Second},
 PUBLISHER = {Springer-Verlag, Berlin},
      YEAR = {2006},
     PAGES = {xviii+644},
      optisbn = {3-540-30663-3; 978-3-540-30663-4},
   MRCLASS = {65-02 (37M15 65Lxx 65P10 70-08)},
  MRNUMBER = {2221614},
}

@article{Hintermuller_Ito_Kunisch_2002,
    author = {Hinterm\"{u}ller, M. and Ito, K. and Kunisch, K.},
    title = {The Primal-Dual Active Set Strategy as a Semismooth {N}ewton Method},
    journal = {SIAM J. Optim.},
    volume = {13},
    number = {3},
    pages = {865--888},
    year = {2002},
    optdoi = {10.1137/S1052623401383558},
    
    opturl = {https://doi.org/10.1137/S1052623401383558},
    opteprint = {https://doi.org/10.1137/S1052623401383558},
}

@article{Huggins_1942,
    author = {M. L. Huggins},
    title = {Theory of solutions of high polymers},
    journal = {J. Am. Chem. Soc.},
    volume = {64},
    pages = {1712--1719},
    year = {1942},
    optdoi = {10.1021/ja01259a068},
    opturl = {https://doi.org/10.1021/ja01259a068}
}

@article{Inguva_Walker_Yew_Zhu_Haslam_Matar_2021,
    author = {P. K. Inguva and P. J. Walker and H. W. Yew and K. Zhu and A. J. Haslam and O. K. Matar},
    title = {Continuum-scale modelling of polymer blends using the {Cahn}--{Hilliard} equation: transport and thermodynamics},
    journal = {Soft Matter},
    volume = {17},
    pages = {5645--5665},
    year = {2021},
    optdoi = {10.1039/D1SM00272D},
    opturl = {https://doi.org/10.1039/D1SM00272D}
}

@article{Keller_Segel_1970,
    author = {E. F. Keller and L. A. Segel},
    title = {Initiation of slime mold aggregation viewed as an instability},
    journal = {J. Theoret. Biol.},
    volume = {26},
    pages = {399--415},
    year = {1970},
    optdoi = {10.1016/0022-5193(70)90092-5},
    opturl = {https://doi.org/10.1016/0022-5193(70)90092-5}
}

@article{Kim_Lee_2022,
    author = {Y. Kim and D. Lee},
    title = {Numerical investigation into the dependence of the {Allen}--{Cahn} equation on the free energy},
    journal = {Adv. Comput. Math.},
    volume = {48},
    pages = {36},
    year = {2022},
    optdoi = {10.1007/s10444-022-09955-1},
    opturl = {https://doi.org/10.1007/s10444-022-09955-1},
    number = {3}
}

@article{Kirby_Shapero_2024,
    AUTHOR = {Kirby, Robert C. and Shapero, Daniel},
     TITLE = {High-order bounds-satisfying approximation of partial
              differential equations via finite element variational
              inequalities},
   JOURNAL = {Numer. Math.},
  FJOURNAL = {Numerische Mathematik},
    VOLUME = {156},
      YEAR = {2024},
    NUMBER = {3},
     PAGES = {927--947},
      optissn = {0029-599X,0945-3245},
   MRCLASS = {65N30 (41A29 65N12)},
  MRNUMBER = {4755186},
       optdoi = {10.1007/s00211-024-01405-y},
       opturl = {https://doi.org/10.1007/s00211-024-01405-y},
}

@misc{Kirby_Stephens_2026,
      title={Projective and monolithic bounds-constrained finite element approximation of time-dependent partial differential equations}, 
      author={Robert C. Kirby and John D. Stephens},
      year={2026},
      eprint={2609.01915},
      archivePrefix={arXiv},
      primaryClass={math.NA},
      opturl={https://arxiv.org/abs/2609.01915},
      howpublished = {arXiv:2609.01915}
}

@article{Kurganov_Petrova_Popov_2007,
    author = {A. Kurganov and G. Petrova and B. Popov},
    title = {Adaptive semidiscrete central-upwind schemes for nonconvex hyperbolic conservation laws},
    journal = {SIAM J. Sci. Comput.},
    volume = {29},
    pages = {2381--2401},
    year = {2007},
    optdoi = {10.1137/040614189},
    opturl = {https://doi.org/10.1137/040614189}
}

@article {Li_Yang_Zhou_2020,
    AUTHOR = {Li, Buyang and Yang, Jiang and Zhou, Zhi},
     TITLE = {Arbitrarily high-order exponential cut-off methods for
              preserving maximum principle of parabolic equations},
   JOURNAL = {SIAM J. Sci. Comput.},
  FJOURNAL = {SIAM Journal on Scientific Computing},
    VOLUME = {42},
      YEAR = {2020},
    NUMBER = {6},
     PAGES = {A3957--A3978},
      optissn = {1064-8275,1095-7197},
   MRCLASS = {65M70 (65M12 65M15)},
  MRNUMBER = {4186541},
MRREVIEWER = {Quoc\ Thong\ Le Gia},
       optdoi = {10.1137/20M1333456},
       opturl = {https://doi.org/10.1137/20M1333456},
}

@article{Liao_Kang_2024,
    author = {Liao, Hong-lin and Kang, Yuanyuan},
    title = {{$L^2$} norm error estimates of {BDF} methods up to fifth-order for the phase field crystal model},
    journal = {IMA Journal of Numerical Analysis},
    volume = {44},
    number = {4},
    pages = {2138-2164},
    year = {2024},
    optissn = {0272-4979},
    optdoi = {10.1093/imanum/drad047},
    opturl = {https://doi.org/10.1093/imanum/drad047},
    eprint = {https://academic.oup.com/imajna/article-pdf/44/4/2138/58633597/drad047.pdf},
}

@article{Moerman_Hohenberg_VandenEijnden_Brujic_2018,
    author = {P. G. Moerman and P. C. Hohenberg and E. Vanden-Eijnden and J. Brujic},
    title = {Emulsion patterns in the wake of a liquid--liquid phase separation front},
    journal = {Proc. Natl. Acad. Sci. USA},
    volume = {115},
    pages = {3599--3604},
    year = {2018},
    optdoi = {10.1073/pnas.1716330115},
    opturl = {https://doi.org/10.1073/pnas.1716330115}
}

@article{Nevanlinna_Odeh_1981,
  title   = {Multiplier Techniques for Linear Multistep Methods},
  author  = {Olavi Nevanlinna and  Farouk Odeh},
  journal = {Numer. Funct. Anal. Optim.},
  volume  = {3},
  number  = {4},
  pages   = {377--423},
  year    = {1981},
  optdoi = {10.1080/01630568108816097},
  opturl = {https://doi.org/10.1080/01630568108816097}
}

@misc{Quan_Wang_Wang_Xu_2026,
    author = {Chaoyu Quan and Huaijin Wang and Xuping Wang and Chuanju Xu},
    title = {Energy dissipation analysis of implicit-explicit linear multistep methods for gradient flows using general multipliers},
    year = {2026},
    optdoi = {10.48550/arXiv.2606.22290},
    opturl = {https://arxiv.org/abs/2606.22290},
    howpublished = {arXiv:2606.22290}
}

@article{Rubinstein_Sternberg_1992,
    author = {J. Rubinstein and P. Sternberg},
    title = {Nonlocal reaction--diffusion equations and nucleation},
    journal = {IMA J. Appl. Math.},
    volume = {48},
    pages = {249--264},
    year = {1992},
    optdoi = {10.1093/imamat/48.3.249},
    opturl = {https://doi.org/10.1093/imamat/48.3.249}
}

@misc{Shen_Wang_2026,
      title={A high-order nodally bound-preserving and mass-conservative method for linear fourth-order elliptic problems and its applications to nonlinear parabolic equations}, 
      author={Jie Shen and Zuodong Wang},
      year={2026},
      opteprint ={2605.23486},
      howpublished={arXiv:2605.23486},
      optarchiveprefix ={arXiv},
      optprimaryclass ={math.NA},
      opturl ={https://arxiv.org/abs/2605.23486}, 
}

@misc{Shen_Wang_2026_1,
    author = {Jie Shen and Zuodong Wang},
    title = {Two nodally bound-preserving and mass-conservative discontinuous {Galerkin} methods for reaction-diffusion problems},
    year = {2026},
    optdoi = {10.48550/arXiv.2611.13588},
    opturl = {https://arxiv.org/abs/2611.13588},
    howpublished = {arXiv:2611.13588}
}

@article{Shimizu_Tanaka_2017,
    author = {R. Shimizu and H. Tanaka},
    title = {Impact of complex topology of porous media on phase separation of binary mixtures},
    journal = {Sci. Adv.},
    volume = {3},
    pages = {eaap9570},
    year = {2017},
    optdoi = {10.1126/sciadv.aap9570},
    opturl = {https://doi.org/10.1126/sciadv.aap9570}
}

@article {Tong_Cai_2024,
    AUTHOR = {Tong, Fenghua and Cai, Yongyong},
     TITLE = {Positivity preserving and mass conservative projection method
              for the {P}oisson-{N}ernst-{P}lanck equation},
   JOURNAL = {SIAM J. Numer. Anal.},
  FJOURNAL = {SIAM Journal on Numerical Analysis},
    VOLUME = {62},
      YEAR = {2024},
    NUMBER = {4},
     PAGES = {2004--2024},
      optissn = {0036-1429,1095-7170},
   MRCLASS = {65M06 (35K51 35M31 65M15)},
  MRNUMBER = {4787899},
MRREVIEWER = {Ying\ Yang},
       optdoi = {10.1137/23M1581649},
       opturl = {https://doi.org/10.1137/23M1581649},
}

\end{document}